\documentclass[reqno]{amsart}
\usepackage{amscd,esint,mathtools,hyperref,comment,cite}
\usepackage[dvips]{graphics}
\usepackage{color,amsfonts,amssymb,amsmath,indentfirst,amsthm,mathrsfs}

\allowdisplaybreaks
\numberwithin{equation}{section}
\newenvironment{abs}{\textbf{Abstract}\mbox{ }}{ }
\newenvironment{key words}{\textbf{Keywords}\mbox{ }}{ }
\newtheorem*{theorem*}{Theorem A}
\newtheorem{theorem}{Theorem}[section]
\newtheorem{lemma}[theorem]{Lemma\hspace*{0.1em}}
\newtheorem{definition}[theorem]{Definition\hspace*{0.1em}}
\newtheorem{proposition}[theorem]{Proposition\hspace*{0.1em}}

\newtheorem{remark}[theorem]{Remark\hspace*{0.1em}}
\renewenvironment{proof}{{\textbf{Proof.}}}{\hspace*{0.1em}\hfill$\Box$}

\begin{document}
\title[Log sub-Laplacian]{Logarithmic sub-Laplacian on the Heisenberg group}
\author[J. Dou, G. Duan and Y. Han]{Jingbo Dou, Guoqiang Duan and Yazhou Han}

\address{Jingbo Dou, School of Mathematics and Statistics, Shaanxi Normal University, Xi'an, Shaanxi, 710119, P. R. China}
\email{jbdou@snnu.edu.cn}

\address{Guoqiang Duan, School of Mathematics and Statistics, Shaanxi Normal University, Xi'an, Shaanxi, 710119, P. R. China}
\email{guoqiangduan@snnu.edu.cn}

\address{Yazhou Han, Department of Mathematics, College of Science, China Jiliang University, Hangzhou, Zhejiang, 310018, P. R. China}
\email{yazhou\_han@msn.com}

\maketitle

\noindent
\begin{abs}
This work introduces the logarithmic sub-Laplacian and establishes the associated functional inequalities on the Heisenberg group $\mathbb{H}^{n}$ and the CR sphere $\mathbb{S}^{2n+1}$. We first introduce the logarithmic sub-Laplacian on $\mathbb{H}^{n}$ and establish its pointwise integral representation form, along with a characterization of its domain. Then, using the method of differentiation, we obtain a class of sharp logarithmic Sobolev inequalities involving logarithmic sub-Laplacian, which are equivalent, under the Cayley transform, to the logarithmic Sobolev inequalities on the CR sphere $\mathbb{S}^{2n+1}$ presented by Frank and Lieb. Furthermore, under the vanishing moment conditions, we obtain a rigidity result for the extremal function. Consequently, all extremal functions are classified in terms of a class of conformal transformations and the intertwining relations between the logarithmic sub-Laplacian on $\mathbb{H}^{n}$ and $\mathbb{S}^{2n+1}$. Finally, we establish a class of sharp logarithmic Hardy inequalities and investigate the spectrum of the relevant operator.
\end{abs}\\
\begin{key words}
Heisenberg group; logarithmic sub-Laplacian; sharp logarithmic Sobolev inequality; sharp logarithmic Hardy inequality; classification of extremal functions. 
\end{key words}\\
\textbf{Mathematics Subject Classification (2020):} 35R03, 35A23, 35R11.
\indent

\tableofcontents
\section{Introduction}\label{sec-Introduction}
The Heisenberg group $\mathbb{H}^{n}$ arises in several areas of mathematics and physics. For example, it appears in the study of the boundary of the unit ball or Siegel domain in $\mathbb{C}^{n+1}$ and in the description of $n$-dimensional quantum mechanical systems. Because of its rich geometric structure, the Heisenberg group has attracted considerable research interest. In particular, the Heisenberg group plays a role in CR geometry analogous to that of Euclidean space in conformal geometry. Indeed, Folland and Stein \cite{FS1974} constructed normal coordinates which show how the Heisenberg group closely approximates the pseudohermitian structure of a general orientable strictly pseudoconvex CR manifold (see \cite{F2025,F1989,S1993} and the references therein). Partial differential equations and harmonic analysis on the Heisenberg group have therefore been studied extensively.

In this paper, we study a new nonlocal operator (the logarithmic sub-Laplacian operator) and its corresponding logarithmic Sobolev inequality. Both are closely related to CR conformal geometry and L\'evy processes. For readability, we collect the relevant definitions, notation, and preliminary results in Section \ref{sec-Preliminaries}.

\subsection{Logarithmic Laplacian on \texorpdfstring{$\mathbb{R}^{n}$}{R\^{n}} }\label{subsec-log-laplace}
The fractional Laplacian $(-\Delta)^{s}$ on Euclidean space $\mathbb{R}^{n}$ is defined as
\begin{equation*}
(-\Delta)^{s}u(x)=c_{n,s}\lim_{\varepsilon\to 0}\int_{\mathbb{R}^{n}\setminus B_{\varepsilon}(x)}\frac{u(x)-u(y)}{|x-y|^{n+2s}}dy,\quad u\in C^{\infty}_{0}(\mathbb{R}^{n}),
\end{equation*}
where $0<s<1$, $c_{n,s}=\frac{s2^{2s}\Gamma(\frac{n+2s}{2})}{\pi^{\frac{n}{2}}\Gamma(1-s)}$. There has been extensive research concerning integral inequalities and the existence of solutions to equations involving the operator $(-\Delta)^{s}$ on Euclidean space; see, for example \cite{BV2016, CLM2020}. 

Recently, Chen and Weth \cite{CW2019} differentiated the fractional Laplacian $(-\Delta)^{s}$ with respect to the order parameter $s$ at $s=0^{+}$ and obtained the integral representation of the logarithmic Laplacian
\begin{equation*}
L_{\Delta}u(x)=c_{n}\int_{\mathbb{R}^{n}}\frac{u(x)1_{B_{1}(x)}(y)-u(y)}{|x-y|^{n}}dy+\rho_{n}u(x)
\end{equation*}
for any $u\in C^{\beta}_{0}(\mathbb{R}^{n})$ with some $\beta>0$, where
\begin{equation*}
c_{n}=\pi^{-\frac{n}{2}}\Gamma\big(\frac{n}{2}\big),\quad\rho_{n}=2\ln(2)+\psi\big(\frac{n}{2}\big)-\gamma,
\end{equation*}
$\Gamma$ denotes the Gamma function, $\psi=\frac{\Gamma'}{\Gamma}$ is the digamma function and $\gamma=-\Gamma'(1)$ is the Euler-Mascheroni constant. 

$L_{\Delta}$ is closely related to the logarithmic Sobolev inequality, which arises as an endpoint of fractional Sobolev and HLS inequalities. Meanwhile, the critical exponent of the kernel $|x|^{-n}$ has presented new challenges. These have led to numerous research results. 

Chen and Weth \cite{CW2019} investigated the Dirichlet eigenvalue problem and the relation between the first eigenvalues of $L_{\Delta}$ and $(-\Delta)^{s}$. Chen and V\'{e}ron \cite{CV2023} and Laptev and Weth \cite{LW2021} discussed the bounds and asymptotic behavior of eigenvalues. Furthermore, Chen \cite{C2026} performed higher-order Taylor expansions to derive the higher-order logarithmic Laplacian $L_{m}$. This extension not only reveals essential connections between $L_{\Delta}$ and $L_{m}$, but also provides a new analytical tool for studying nonlocal problems.

Jarohs et al. \cite{JSW2020,JSW2025} demonstrated that this operator serves as a tool to characterize the differentiability of the solution mapping to fractional Dirichlet problems. Notably, as $s\rightarrow 0$, $L_{\Delta}$ can be employed to study the asymptotic behavior of solutions to (non)linear equations involving the fractional Laplacian $(-\Delta)^{s}$, see \cite{AS2023,FJW2022,HS2022} for details.

For the critical semi-linear problem
\begin{equation}\label{eq-log-Yamabe-equation}
\begin{cases}
L_{\Delta}u=ku\ln u,&x\in\mathbb{R}^{n},\\
u(x)\geq 0,&x\in\mathbb{R}^{n},
\end{cases}
\end{equation}
where $k\in(0,+\infty)$. Chen and Zhou \cite{CZ2024} studied the critical case $k=\frac{4}{n}$ and classified all nonnegative solutions by the moving plane method. They proved that all nonnegative solutions must be of the form 
\begin{equation}\label{eq-classification-log-Yamabe}
u_{x_{0},t}(x)=\beta_{n} \Big(\frac{t}{t^{2}+|x-x_{0}|^{2}}\Big)^{\frac{n}{2}},\quad\text{ for any }t>0, x_{0}\in\mathbb{R}^{n},
\end{equation}
where $\beta_{n}=2^{\frac{n}{2}} e^{\frac{n}{2}\psi(\frac{n}{2})}>0$. The equation \eqref{eq-log-Yamabe-equation} is just the Euler-Lagrange equation of Beckner logarithmic Sobolev inequality \cite{B1992,B1997}. 

On bounded domains, the existence of a least-energy solution was proved in \cite{AS2023} for $k<0$ and in \cite{HS2022} for $0<k<\frac{4}{n}$, respectively. Arora et al. \cite{AGV2025} studied Br\'{e}zis-Nirenberg-type problems
\begin{equation*}
\begin{cases}
L_{\Delta}u=ku\ln u+f(x,u) & \text{ in }\Omega\subset\mathbb{R}^{n},\\
u(x)=0& \text{ in }\mathbb{R}^{n}\setminus\Omega,
\end{cases}
\end{equation*}
and obtained results on existence, nonexistence and uniqueness. 

Recently, Hern\'{a}ndez-Santamar\'{i}a et al. \cite{HSLS2025} derived a Hopf-type lemma for nonnegative weak solutions and established uniqueness for several nonlinear problems. They also employed the Kelvin transform to construct suitable barriers and investigated the optimal boundary regularity of solutions to Dirichlet problems involving $L_{\Delta}$.

On the sphere, Fern\'{a}ndez and Salda\~na \cite{FS2025} introduced a conformal logarithmic Laplacian and its integral representation, which is equivalent to $L_{\Delta}$ under stereographic projection. They also investigated its spectral properties, conformal invariance and related $Q$-curvature problems for this conformal operator and $L_{\Delta}$. In particular, the integral representation is closely related to Beckner logarithmic Sobolev inequality \cite{B1992,B1997}. By the classification result given in \cite{FKT2020}, they showed that every positive solution of \eqref{eq-log-Yamabe-equation} with $k=\frac{4}{n}$ is of the form \eqref{eq-classification-log-Yamabe}.

\subsection{Fractional CR sub-Laplace operator and related inequalities on \texorpdfstring{$\mathbb{H}^{n}$}{{H}\^{n}}}\label{ssec-frac-CR}
The fractional CR-covariant operators $\mathcal{P}_{s}^{\theta}$ of order $2s$, defined from scattering theory on a K\"ahler-Einstein manifold $\mathcal{X}$, are pseudodifferential operators whose principal symbol agrees with the pure fractional powers of the CR sub-Laplacian $(-\Delta_{b})^{s}$ on the boundary $\mathcal{M}=\partial\mathcal{X}$. For further details, see \cite{HPT2008} and the references therein.

In particular, on the CR sphere $\mathbb{S}^{2n+1}$, $\mathcal{P}_{s}^{\theta}$ are simply the intertwining operators $\mathcal{A}_{2s}$. Since $\mathbb{H}^{n}$ and $\mathbb{S}^{2n+1}$ are CR equivalent via Cayley transform $\mathcal{C}: \mathbb{H}^{n} \to \mathbb{S}^{2n+1}\setminus\{(0,\cdots,0,-1)\}$, $\mathbb{H}^{n}$ can also be regarded as the punctured boundary of the unit ball $B_{1}$ in $\mathbb{C}^{n+1}$ and $\mathcal{P}_{s}^{\theta}$ gives rise to the CR conformal fractional operator $\mathcal{L}_{s}$ on $\mathbb{H}^{n}$. Moreover, $\mathcal{A}_{2s}$ and $\mathcal{L}_{s}$ satisfy the following intertwining relation
\begin{equation*}
\mathcal{L}_{s}\big((2^{Q-1}J_{\mathcal{C}})^{\frac{Q-2s}{2Q}} (F\circ\mathcal{C})\big)=(2^{Q-1}J_{\mathcal{C}})^{\frac{Q+2s}{2Q}} (\mathcal{A}_{2s}F)\circ\mathcal{C}.
\end{equation*}
When $s=1$, $\mathcal{A}_{2}$ and $\mathcal{L}_{1}$ are the conformal sub-Laplacian on $\mathbb{S}^{2n+1}$ and $\mathbb{H}^{n}$, respectively. For more details, see \cite{BFM2013} and the references therein.

In particular, for $0<s<1$, Roncal and Thangavelu \cite{RT2016} provided the pointwise integral representation of the conformal fractional sub-Laplacian $\mathcal{L}_{s}$ on $\mathbb{H}^{n}$ as
\begin{equation}\label{NON-HOM-SFR}
\mathcal{L}_{s}u(\xi)=C_{Q,s}\int_{\mathbb{H}^{n}}\frac{u(\xi)-u(\eta)}{|\eta^{-1}\circ\xi|^{Q+2s}}d\eta,\quad\forall u\in C_{0}^{\infty}(\mathbb{H}^{n}),
\end{equation}
where $C_{Q,s}=\frac{2^{n+1+3s}\Gamma^{2}(\frac{n+s+1}{2})}{\pi^{n+1}|\Gamma(-s)|}$ (we correct the constant here).

There is a rich theory of the conformal operators $\mathcal{P}_{s}^{\theta}$, $\mathcal{A}_{2s}$ and $\mathcal{L}_{s}$. To explain our motivation, we present only results on the Sobolev and HLS inequalities on $\mathbb{H}^{n}$ and $\mathbb{S}^{2n+1}$ (model spaces for CR manifolds), which play an important role in subelliptic theory, the study of singular integral operators, and geometric analysis on CR manifolds. 

Folland and Stein \cite{FS1974} established the following HLS inequality
\begin{equation}\label{eq-HLS-Hn-roughly}
\Big|\int_{\mathbb{H}^{n}}\int_{\mathbb{H}^{n}}\frac{\overline{f(\xi)}g(\eta)}{|\eta^{-1}\circ\xi|^{Q-2s}}d\eta d\xi\Big|\leq D(n,s,p)\|f\|_{L^{q}(\mathbb{H}^{n})}\|g\|_{L^p(\mathbb{H}^{n})},
\end{equation}
where $0<2s<Q$, $p,q>1$ and $\frac{1}{q}+\frac{1}{p}+\frac{Q-2s}Q=2$. Since rearrangement inequalities do not work efficiently on the Heisenberg group, determining the sharp constant and extremal functions of \eqref{eq-HLS-Hn-roughly} remained difficult.

In 2012, Frank and Lieb \cite{FL2012} studied the conformal case $p=q=\frac{2Q}{Q+2s}$ of \eqref{eq-HLS-Hn-roughly}. They introduced a \textit{rearrangement free method} and classified the extremal functions, which yielded the sharp constant. Later, Han and Zhang \cite{HZ2020} established the sharp conformal Sobolev inequality for $\mathcal{A}_{2s}$ and $\mathcal{L}_s$. (The specific forms are presented in \eqref{eq-Sobolev-sphere} and \eqref{eq-HLS-Ls-1}.) In fact, HLS inequality and Sobolev inequality are equivalent to each other by using the Green function of $\mathcal{A}_{2s}$ and $\mathcal{L}_s$ and making a duality argument. When $s=1$, the sharp conformal Sobolev inequality given in \cite{HZ2020} is the sharp Sobolev inequality established by Jerison and Lee \cite{JL1988}. There, based on the idea introduced by Obata \cite{O1971}, they classified the extremal functions and computed the sharp constant of the sharp Sobolev inequality (see \cite{JL1988}). Recently, Catino, Li, Monticelli, and Roncoroni \cite{CLMR2025} used the Jerison-Lee differential identity and new pointwise and integral estimates to obtain an unconditional classification in dimension $n=1$, together with a higher-dimensional classification under an additional decay assumption $f(\xi)\leq {C}/\big(1+|\xi|^{\frac{Q-2}{2}}\big)$.

From \cite{BFM2013,FL2012,HZ2020}, the fractional Sobolev inequality of the dual of HLS inequality \eqref{eq-HLS-Hn-roughly} states as
\begin{equation}\label{eq-HLS-Ls-1}
\langle\mathcal{L}_{s}f,f\rangle\geq\frac{\Gamma^{2}(\frac{n+1+s}{2})}{\Gamma^{2}(\frac{n+1-s}{2})}(2^{Q-1}\omega_{2n+1})^{\frac{s}{n+1}}
\Big(\int_{\mathbb{H}^{n}}|f(\xi)|^{\frac{2(n+1)}{n+1-s}}d\xi\Big)^{\frac{n+1-s}{n+1}}
\end{equation} for $f\in C^{\infty}_0(\mathbb{H}^{n})$.

Han and Zhang \cite{HZ2020} established the sharp fractional Sobolev inequality
\begin{equation}\label{eq-Sobolev-sphere}
\int_{\mathbb{S}^{2n+1}}f\mathcal{A}_{2s}fdS\geq\frac{\Gamma^{2}(\frac{n+1+s}{2})}{\Gamma^{2}(\frac{n+1-s}{2})}\omega_{2n+1}^{\frac{s}{n+1}}\Big(\int_{\mathbb{S}^{2n+1}}|f|^{\frac{2Q}{Q-2s}}dS\Big)^{\frac{Q-2s}{Q}} 
\end{equation}for any $f\in C^{\infty}(\mathbb{S}^{2n+1})$, 
where $\omega_{2n+1}=\frac{2\pi^{n+1}}{n!}$ denotes the measure of the unit sphere $\mathbb{S}^{2n+1}$. Moreover, they showed that every smooth extremal function of \eqref{eq-Sobolev-sphere} must be of the form
\begin{equation*}
f(\zeta)=c|1-\overline{\zeta_{0}}\cdot\zeta|^{\frac{(2s-Q)}{2}}
\end{equation*}
for some $c\in\mathbb{R}$ and some $\zeta_{0}\in\mathbb{C}^{n+1}$ with $|\zeta_{0}|<1$.

By Cayley transform, we can verify that the fractional Sobolev inequality \eqref{eq-HLS-Ls-1} is equivalent to \eqref{eq-Sobolev-sphere}, and find that $\mathcal{S}_{s,n}:=2^{\frac{2n+1}{n+1}s}\frac{\Gamma^{2}(\frac{n+1+s}{2})}{\Gamma^{2}(\frac{n+1-s}{2})}\omega_{2n+1}^{\frac{s}{n+1}}$ is the best constant of inequality \eqref{eq-HLS-Ls-1} and its extremal functions must be of the form $f=c\lambda^{\frac{Q-2s}{2}}\varphi_{s}(\delta_{\lambda}(\eta_{0}^{-1}\circ\xi))$, where
\begin{equation}\label{eq-extremal-HLS}
\varphi_{s}(z,t)=\Big(\big(1+\frac{1}{4}|z|^{2}\big)^{2}+t^{2}\Big)^{\frac{2s-Q}{4}}.
\end{equation}

Following the strategy used by Chang-Yang and Onofri, Branson et al. \cite{BFM2013} established the following Beckner-Onofri inequality
\begin{equation}\label{eq-Onofri-1}
\frac{1}{2(n+1)!} \fint_{\mathbb{S}^{2n+1}} F\mathcal{A}_{Q}^{\prime} F +\fint_{\mathbb{S}^{2n+1}}F-\log \fint_{\mathbb{S}^{2n+1}} e^{F} \geq 0
\end{equation}
and classified all extremal functions, where $\mathcal{A}_{Q}^{\prime}$ is the conditional intertwining operator of order $Q$ defined on CR-pluriharmonic functions. In fact, \eqref{eq-Onofri-1} can be derived by differentiating the conformal Sobolev inequality \eqref{eq-Sobolev-sphere} above at the endpoint $s=\frac{Q}{2}$. Frank and Lieb \cite{FL2012} also differentiated the conformal HLS inequality at the endpoint $s=\frac{Q}{2}$ and obtained the dual form of \eqref{eq-Onofri-1}.

On the other hand, differentiating at the other endpoint $s=0$, Frank and Lieb \cite{FL2012} obtained the following logarithmic Sobolev inequality
\begin{equation}\label{log-Sobolev-1}
\iint_{\mathbb{S}^{2n+1}\times\mathbb{S}^{2n+1}}\frac{|F(\zeta)-F(\zeta')|^{2}}{|1-\zeta\cdot\overline{\zeta'}|^{\frac{Q}{2}}}d\zeta d\zeta'\geq\frac{2\pi^{n+1}}{\Gamma(\frac{n+1}{2})\Gamma(\frac{n+3}{2})}\int_{\mathbb{S}^{2n+1}} F^{2}\ln F^{2}d\zeta
\end{equation}
with $\|F\|_{L^{2}(\mathbb{S}^{2n+1})}^{2}=|\mathbb{S}^{2n+1}|$. The constant $\frac{2\pi^{n+1}}{\Gamma(\frac{n+1}{2})\Gamma(\frac{n+3}{2})}$ is sharp and equality is attained by
\begin{equation}\label{extremal func}
F(\zeta)=c|1-\zeta\cdot\overline{\zeta'}|^{-\frac{Q}{2}}
\end{equation}
for some $c\in\mathbb{C}$ and some $\zeta,\zeta'\in \mathbb{C}^{n+1}$ with $|\zeta'|<1$.

A natural question: \textbf{What is the dual form of logarithmic Sobolev inequality \eqref{log-Sobolev-1}?} In other words, differentiating \eqref{eq-Sobolev-sphere} and \eqref{eq-HLS-Ls-1}, the Sobolev inequalities with fractional sub-Laplacians $\mathcal{A}_{2s}$ and $\mathcal{L}_{s}$, at the endpoint $s=0$, what can be obtained? This is one of the motivations of this work. We will extend the logarithmic Laplacian on $\mathbb{R}^{n}$ to the Heisenberg group and investigate its properties, as well as establish some sharp functional inequalities. 

 Meanwhile, there is another question worth studying: \textbf{Do all extremal functions have the form given in \eqref{extremal func}?} Frank and Lieb \cite{FL2012} have only given the sufficient condition for extremal functions of \eqref{log-Sobolev-1}. In this work, we will establish the uniqueness of the extremal functions \eqref{extremal func} and give a positive answer.

\subsection{Main results}\label{ssec-main-results}
Recalling the integral representation for $\mathcal{L}_{s}$ in \eqref{NON-HOM-SFR},
we define
\begin{equation}\label{def-Dlog-1}
\frac{d}{ds}\Big|_{s=0}\mathcal{L}_{s}u(\xi):=\lim_{s\to 0^{+}}\frac{\mathcal{L}_{s}u(\xi)-u(\xi)}{s},\quad\forall u\in C_{0}^{\infty}(\mathbb{H}^{n}),
\end{equation} 
Here, we used the fact
 $
\displaystyle\lim_{s\to 0^{+}}\mathcal{L}_{s}u(\xi)=u(\xi)$ (see Lemma \ref{3LEM-LIM-S1} below).

We state our main results as follows.
\begin{theorem}[]\label{thm-log-subla}
For any $u\in C_{0}^{\infty}(\mathbb{H}^{n})$, we have
\begin{align*}
&\frac{d}{ds}\Big|_{s=0}\mathcal{L}_{s}u(\xi)=C_{Q}\int_{\mathbb{H}^{n}}\frac{u(\xi)\mathbf{1}_{B_{H}(\xi,1)}(\eta)-u(\eta)}{|\eta^{-1}\circ\xi|^{Q}}d\eta+\Psi_{Q}u(\xi)\\
=&C_{Q}\Big(\int_{B_{H}(\xi,1)}\frac{u(\xi)-u(\eta)}{|\eta^{-1}\circ\xi|^{Q}}d\eta-\int_{\mathbb{H}^{n}\setminus B_{H}(\xi,1)}\frac{u(\eta)}{|\eta^{-1}\circ\xi|^{Q}}d\eta\Big)+\Psi_{Q}u(\xi),
\end{align*}
where
\begin{equation*}
C_{Q}=\frac{2^{n+1}\Gamma^{2}(\frac{n+1}{2})}{\pi^{n+1}},\quad\Psi_{Q}=3\ln(2)+\psi\big(\frac{n+1}{2}\big)-\gamma, 
\end{equation*}
$\psi=\frac{\Gamma'}{\Gamma}$ is the digamma function and $\gamma=-\Gamma'(1)$ is the Euler-Mascheroni constant. Moreover,

$(i).$ For any bounded open subset $\Omega\subset\mathbb{H}^{n}$ such that $\xi\in\Omega$, 
\begin{align*}
\frac{d}{ds}\Big|_{s=0}\mathcal{L}_{s}u(\xi)=&C_{Q}\Big(\int_{\Omega}\frac{u(\xi)-u(\eta)}{|\eta^{-1}\circ\xi|^{Q}}d\eta-\int_{\mathbb{H}^{n}\setminus\Omega}\frac{u(\eta)}{|\eta^{-1}\circ\xi|^{Q}}d\eta\Big)\\
&+[\Phi_{\Omega}(\xi)+\Psi_{Q}]u(\xi),\quad\forall u\in C_{0}^{\infty}(\mathbb{H}^{n}),
\end{align*}
where 
\begin{equation*}
\Phi_{\Omega}(\xi):=C_{Q}\Big(\int_{B_{H}(\xi,1)\backslash\Omega}\frac{1}{|\eta^{-1}\circ\xi|^{Q}}d\eta-\int_{\Omega\backslash B_{H}(\xi,1)}\frac{1}{|\eta^{-1}\circ\xi|^{Q}}d\eta\Big).
\end{equation*}

$(ii).$ $\frac{d}{ds}\big|_{s=0}\mathcal{L}_{s}u$ is continuous on $\mathbb{H}^{n}$ and $\frac{d}{ds}\big|_{s=0}\mathcal{L}_{s}u\in L^{p}(\mathbb{H}^{n})$ with $1<p\leq\infty$. Moreover,
\begin{equation*}
\lim_{s\rightarrow 0^{+}}\frac{\mathcal{L}_{s}u-u}{s}=\frac{d}{ds}\Big|_{s=0}\mathcal{L}_{s}u,\quad\text{ in }L^{p}(\mathbb{H}^{n});
\end{equation*}

$(iii).$ The group Fourier transform of $\frac{d}{ds}\big|_{s=0}\mathcal{L}_{s}u(\xi)$ is
\begin{equation}\label{LOG-FOURIER}
\sum_{k=0}^{\infty}\Big[\ln(|\lambda|(2k+n))-\ln\big(\frac{2k+n}{2}\big)+\psi\Big(k+\frac{n+1}{2}\Big)\Big]\hat{u}(\lambda)P_{k}(\lambda),
\end{equation}
where $P_{k}(\lambda)$ are the (finite-dimensional) orthogonal projections corresponding to the Hermite functions in $L^{2}(\mathbb{R}^{n})$ (the specific definition is given in subsection \ref{subsec-group-F}).
\end{theorem}

\begin{remark}\label{1REM-NAME-LOG}
From \eqref{LOG-FOURIER}, we observe that the leading part of $\frac{d}{ds}\big|_{s=0}\mathcal{L}_{s}u(\xi)$ corresponds to the spectral multiplier
\begin{equation*}
\ln(|\lambda|(2k+n)),\quad k\in\mathbb{N},
\end{equation*}
which means that the leading part is the operator $\ln(-\Delta_{H})$. Therefore, we call $\frac{d}{ds}\big|_{s=0}\mathcal{L}_{s}u$ \textbf{the logarithmic sub-Laplacian} of $u$ and represent it as $\mathcal{L}_{\log}^{H}u$. Namely,
\begin{equation*}
\mathcal{L}_{\log}^{H}u(\xi):=\frac{d}{ds}\Big|_{s=0}\mathcal{L}_{s}u(\xi)=\lim_{s\to 0^{+}}\frac{\mathcal{L}_{s}u(\xi)-u(\xi)}{s},\quad\forall u\in C_{0}^{\infty}(\mathbb{H}^{n}).
\end{equation*}
\end{remark}

For any $u,v\in C_{0}^{\infty}(\Omega)$, we have
\begin{align*}
\langle\mathcal{L}_{\log}^{H}u,v\rangle=&\frac{C_{Q}}{2}\iint_{\substack{\mathbb{H}^{n}\times\mathbb{H}^{n}\\
|\eta^{-1}\circ\xi|\leq 1}}\frac{(u(\xi)-u(\eta))(v(\xi)-v(\eta))}{|\eta^{-1}\circ\xi|^{Q}}d\eta d\xi\\
&-C_{Q}\iint_{\substack{\mathbb{H}^{n}\times\mathbb{H}^{n}\\|\eta^{-1}\circ\xi|\geq 1}}\frac{v(\xi)u(\eta)}{|\eta^{-1}\circ\xi|^{Q}}d\eta d\xi+\Psi_{Q}\int_{\mathbb{H}^{n}}v(\xi)u(\xi)d\xi.
\end{align*}
Here and below, we always denote by $\langle \cdot,\cdot\rangle$ the $L^{2}$ inner product.

Let
\begin{equation*}
\omega(\xi):=\ln\Big(e+\big(1+\frac{1}{4}|z|^{2}\big)^{2}+t^{2}\Big)
\end{equation*}
 and
\begin{equation*}
\mathscr{Q}(u,v):= \frac{C_{Q}}{2}\iint_{\substack{\mathbb{H}^{n}\times\mathbb{H}^{n}\\ |\eta^{-1}\circ\xi|\leq 1}}\frac{(u(\xi)-u(\eta))(v(\xi)-v(\eta))}{|\eta^{-1}\circ\xi|^{Q}}d\eta d\xi.
\end{equation*}
Define
\begin{equation*}
H_{\log}(\mathbb{H}^{n}):=\Big\{u\in L^{2}_{\mathrm{loc}}(\mathbb{H}^{n}):\mathscr{Q}(u,u)+\int_{\mathbb{H}^{n}}\omega(\xi)|u(\xi)|^{2} d\xi<\infty\Big\},
\end{equation*}
equipped with the inner product
\begin{equation*}
\mathscr{Q}_{H}(u,v):= \mathscr{Q}(u,v) + \int_{\mathbb{H}^{n}} u(\xi) v(\xi) \omega(\xi)d\xi,
\end{equation*}
which induces the norm
\begin{equation*}
\|u\|_{\log}=\Big(\mathscr{Q}(u,u)+\int_{\mathbb{H}^{n}}|u(\xi)|^{2} \omega(\xi)d\xi\Big)^{\frac{1}{2}}.
\end{equation*}
Using standard approximation arguments, we have
\begin{proposition}[]\label{pro-Hlog-Hn}
$H_{\log}(\mathbb{H}^{n})$ is a Hilbert space and $H_{\log}(\mathbb{H}^{n})=\overline{C_{0}^{\infty}(\mathbb{H}^{n})}^{\|\cdot\|_{\log}}$. Moreover, $\mathcal{L}_{\log}^{H}$ is well defined in $H_{\log}(\mathbb{H}^{n})$.
\end{proposition}

Differentiating \eqref{eq-HLS-Ls-1} at $s= 0^{+}$ yields the following logarithmic Sobolev inequality (it can also be regarded as a Pitt-type inequality from the viewpoint of Fourier analysis).

\begin{theorem}[Logarithmic Sobolev inequality]\label{Thm-Log-Sobo}
For every $f\in H_{\log}(\mathbb{H}^{n})$, the following logarithmic Sobolev inequality holds
\begin{equation}\label{eq-Log-Sobo-ineq-1}
\langle\mathcal{L}_{\log}^{H}f,f\rangle\geq\frac{1}{n+1}\int_{\mathbb{H}^{n}}|f|^{2}\ln\Big(\frac{|f|^{2}}{\|f\|_{L^{2}(\mathbb{H}^{n})}^{2}}\Big)d\xi+B_{n}\|f\|_{L^{2}(\mathbb{H}^{n})}^{2}, 
\end{equation}
where $\frac{1}{n+1}$ and $B_{n}=2\psi(\frac{n+1}{2})+\frac{1}{n+1}\ln\omega_{2n+1}+(\ln(2))\frac{2n+1}{n+1}$ are optimal. Moreover, the equality holds if and only if 
\begin{equation}\label{extremal func log}
f(\xi)=C\varphi_{\lambda,\eta}(\xi):=C\lambda^{\frac{Q}{2}}\varphi_{0}(\delta_{\lambda}(\eta^{-1}\circ\xi)),
\end{equation}
for any $\lambda>0$, $\eta\in\mathbb{H}^{n}$ and $C\in \mathbb{R}$, where
\begin{equation*}
\varphi_{0}(z,t)=\big(\big(1+\frac{1}{4}|z|^{2}\big)^{2}+t^{2}\big)^{-\frac{Q}{4}}.
\end{equation*}
\end{theorem}

We will present the proof of Theorem \ref{Thm-Log-Sobo} in Section \ref{sec-log-Sobolev-Hn} and \ref{sec-log-sobolev-s2n1}. Our main strategy states as: In Section \ref{sec-log-Sobolev-Hn} we prove that \eqref{eq-Log-Sobo-ineq-1} holds for any $u\in C_{0}^{\infty}(\mathbb{H}^{n})$ by differentiating \eqref{eq-HLS-Ls-1} at $s= 0^{+}$ and that $\varphi_{\lambda,\eta}(\xi)$ is an extremal. Since $\varphi_{\lambda,\eta}(\xi)$ has non-compact support, we verify once again via a lengthy and elaborate calculation that the definition \eqref{def-Dlog-1} of $\mathcal{L}_{\log}^H$ is valid for $\varphi_{\lambda,\eta}(\xi)$. The uniqueness of $\varphi_{\lambda,\eta}(\xi)$ is presented in Section \ref{sec-log-sobolev-s2n1}. First, on $\mathbb{S}^{2n+1}$, we introduce the CR conformal logarithmic sub-Laplacian $\mathcal{A}_{\log}$ and the logarithmic Sobolev inequality (see \eqref{eq-LSI-sphere}), which is the equivalent form of \eqref{log-Sobolev-1}. Thus, it suffices to discuss the uniqueness on $\mathbb{S}^{2n+1}$. Secondly, under the vanishing moment conditions, we prove that every extremal $F\in H_{\log}(\mathbb{S}^{2n+1})$ of the logarithmic Sobolev inequality is a constant function by a lengthy and elaborate calculation. Finally, using a conformal transformation given by Frank and Lieb \cite{FL2012}, we complete the proof of the uniqueness of $\varphi_{\lambda,\eta}(\xi)$ and extremal functions \eqref{extremal func}.

\medskip

The Euler-Lagrange equation of the extremal functions of \eqref{eq-Log-Sobo-ineq-1} can be written as
\begin{equation}\label{eq-EL-logsob-1}
\mathcal{L}_{\log}^{H}f=\frac{1}{n+1}f\ln(|f|^{2})-\Big(\frac{1}{n+1}\ln\big(\|f\|_{L^{2}(\mathbb{H}^{n})}^{2}\big)-B_{n}\Big)f.
\end{equation}
A change of variables yields
\begin{equation*}
\|\varphi_{\lambda,\eta}(\xi)\|_{L^{2}(\mathbb{H}^{n})}^{2}=\|\varphi_{0}\|_{L^{2}(\mathbb{H}^{n})}^{2}=\frac{1}{2}\omega_{2n+1}
\end{equation*}
Substituting $\varphi_{\lambda,\eta}(\xi)$ into \eqref{eq-EL-logsob-1} yields
\begin{equation}\label{eq-EL-logsob-2}
\mathcal{L}_{\log}^{H}\varphi_{\lambda,\eta}=\frac{1}{n+1}\varphi_{\lambda,\eta}\ln\big(\varphi_{\lambda,\eta}^{2}\big)+\Big(\ln(4)+2\psi\big(\frac{n+1}{2}\big)\Big)\varphi_{\lambda,\eta},
\end{equation}
which can also be regarded as the following eigenvalue problem
\begin{equation}\label{eigenvalue problem-1}
\big(\mathcal{L}_{\log}^{H}-\frac{1}{n+1}\ln\big(\varphi_{\lambda,\eta}^{2} \big)\big)f=\Big(\ln(4)+2\psi\big(\frac{n+1}{2}\big)\Big)f
\end{equation}
with eigenfunction $f=C\varphi_{\lambda,\eta}$.

Let $\eta=(x^{\prime},y^{\prime},t^{\prime})$. Since $\varphi_{\lambda,\eta}(\xi)$ is a family of solutions obtained from $\varphi_{0}$ by symmetry, we linearize the equation \eqref{eq-EL-logsob-2} around $\varphi_{0}$ and find that
\begin{equation}\label{eq-linear-sol}
\begin{cases}
g_{j}=\frac{\partial}{\partial x^{\prime}_{j}}\varphi_{\lambda,\eta}(\xi)\big|_{\eta=0,\lambda=1},\quad j=1,\cdots,n,\\
g_{n+j}=\frac{\partial}{\partial y^{\prime}_{j}}\varphi_{\lambda,\eta}(\xi)\big|_{\eta=0,\lambda=1},\quad j=1,\cdots,n,\\
g_{2n+1}=\frac{\partial}{\partial t^{\prime}}\varphi_{\lambda,\eta}(\xi)\big|_{\eta=0,\lambda=1},\\
g_{2n+2}=\frac{\partial}{\partial\lambda}\varphi_{\lambda,\eta}(\xi)\big|_{\eta=0,\lambda=1}
\end{cases}
\end{equation}
are solutions of the linearized equation
\begin{equation}\label{eigenvalue problem-2}
\Big(\mathcal{L}_{\log}^{H}-\frac{1}{n+1}\ln(\varphi_{0}^{2}) \Big)f=\Big(\ln(4)+2\psi\big(\frac{n+1}{2}\big)+\frac{2}{n+1}\Big)f.
\end{equation}

As in the study of stability of Sobolev inequality on $\mathbb{R}^{n}$ (see e.g., \cite{BE1991,CFM2018, DSW2025, FG2020, FMP2013, FN2019, FZ2022}), the eigenvalue problems \eqref{eigenvalue problem-1} and \eqref{eigenvalue problem-2} are closely related to the stability of the logarithmic Sobolev inequality \eqref{eq-Log-Sobo-ineq-1}. Next, we will discuss the eigenvalue problem of the operator
\begin{equation}\label{operator with weighted}
\mathcal{L}_{\log}^{H} -\frac{1}{n+1}\ln(\varphi_{0}^{2}).
\end{equation}

First, by differentiating the sharp Hardy inequality, established by Roncal and Thangavelu \cite{RT2016} (see \eqref{eq-hardy-inequal-hn}), at $s=0^{+}$, we can obtain the following logarithmic Hardy inequality with the non-homogeneous weighted functions, which characterizes the first eigenvalue of \eqref{operator with weighted}.

\begin{theorem}[Logarithmic Hardy inequality]\label{thm-log-hardy}
For any $f\in H_{\log}(\mathbb{H}^{n})$, $\lambda>0$, it holds
\begin{align}\label{eq-log-hardy-ineq}
\langle\mathcal{L}_{\log}^{H}f,f\rangle\geq&\frac{1}{n+1}\int_{\mathbb{H}^{n}} |f(\xi)|^{2}\ln\Big[\Big(\big(\lambda+\frac{1}{4}|z|^{2}\big)^{2}+t^{2}\Big)^{-\frac{Q}{2}}\Big]d\xi\nonumber\\
&+\Big(\ln(4\lambda)+2\psi\big(\frac{n+1}{2}\big)\Big)\int_{\mathbb{H}^{n}}|f(\xi)|^{2}d\xi.
\end{align}
Moreover, equality holds if and only if $f=C\big((\lambda+\frac{1}{4}|z|^{2})^{2}+t^{2}\big)^{-\frac{Q}{4}}$ for some constant $C$.
 In particular, when $\lambda=1$, the sharp inequality \eqref{eq-log-hardy-ineq} suggests that the first eigenvalue of \eqref{operator with weighted} is $\ln(4)+2\psi(\frac{n+1}{2})$ and the corresponding eigenspace is spanned by $\varphi_{0}(\xi)$.
\end{theorem}

Furthermore, we can get all eigenvalues of \eqref{operator with weighted} as follows.

\begin{theorem}\label{thm-spectrum}
$(1).$ In $H_{\log}(\mathbb{H}^{n})$, the eigenvalues of the operator \eqref{operator with weighted} are given by
\begin{equation*}
\mu_{j,k}=\ln(4)+\psi\Big(\frac{n+1}{2}+j\Big)+\psi\Big(\frac{n+1}{2}+k\Big),\quad j,k=0,1,2,\cdots.
\end{equation*}
In particular, the first eigenvalue is $\ln(4)+2\psi(\frac{n+1}{2})$ and the second eigenvalue is $\ln(4)+2\psi(\frac{n+1}{2})+\frac{2}{n+1}$.

$(2).$ The eigenspace corresponding to the second eigenvalue is spanned by 
\begin{equation*}
\{g_{1}, g_{2},\cdots, g_{2n+2}\}.
\end{equation*}
\end{theorem}

By the way, we have studied the regularity for the logarithmic sub-Laplacian in \cite{DDH2026}. 

The paper is organized as follows. In Section \ref{sec-Preliminaries}, we present the notation, some known facts, the group Fourier transform, the conformally invariant fractional sub-Laplacian, and the intertwining operator on the CR sphere $\mathbb{S}^{2n+1}$. In Section \ref{sec-log-sub-Laplacian}, we prove Theorem \ref{thm-log-subla} and derive some properties of logarithmic sub-Laplacian. Section \ref{sec-log-Sobolev-Hn} and Section \ref{sec-log-sobolev-s2n1} are devoted to the proof of Theorem \ref{Thm-Log-Sobo}. Specifically, in Section \ref{sec-log-Sobolev-Hn}, we establish the logarithmic Sobolev inequality \eqref{eq-Log-Sobo-ineq-1} and prove that the functions given in \eqref{extremal func log} are extremal functions. In Section \ref{sec-log-sobolev-s2n1}, we investigate the logarithmic Sobolev inequality on $\mathbb{S}^{2n+1}$ and classify all extremal functions for the logarithmic Sobolev inequalities on $\mathbb{H}^{n}$ and $\mathbb{S}^{2n+1}$, respectively. Finally, we complete the proof of Theorem \ref{thm-log-hardy} in Section \ref{sec-log-hardy-inequality} and analyze the spectrum of \eqref{operator with weighted} in Section \ref{sec-spectrum-spectral}. 

\section{Preliminaries}\label{sec-Preliminaries}
We introduce some definitions and notation on the Heisenberg group $\mathbb{H}^{n}$. For further details, we refer to \cite{BCT2001,BLU2007,BFM2013,F1989,FS1974,RT2016,T1998} and the references therein.

\subsection{Notation and preliminary facts.}\label{ssec-Notation}
The Heisenberg group $\mathbb{H}^{n}$ consists of the set
\begin{equation*}
\mathbb{C}^{n}\times\mathbb{R}=\{(z,t):z=(z_{1},\cdots,z_{n})\in\mathbb{C}^{n},t\in\mathbb{R}\}
\end{equation*}
with the multiplication law
\begin{equation*}
(z,t)\circ(z',t')=\big(z+z',t+t'+\frac{1}{2}\mathrm{Im}(z\cdot\overline{z'})\big),
\end{equation*}
where $z\cdot\overline{z'}=\sum_{j=1}^{n}z_{j}\overline{z'_{j}}$, $z_{j}=x_{j}+\sqrt{-1}y_{j}$ and $\overline{z_{j}}=x_{j}-\sqrt{-1}y_{j}$.

The Lie algebra is spanned by the left-invariant vector fields
\begin{equation*}
T=\frac{\partial}{\partial t},\quad X_{j}=\frac{\partial}{\partial x_{j}}+\frac{1}{2}y_{j}\frac{\partial}{\partial t},\quad Y_{j}=\frac{\partial}{\partial y_{j}}-\frac{1}{2}x_{j}\frac{\partial}{\partial t},\quad j=1,2,\cdots,n.
\end{equation*}
Denote the horizontal gradient as
\begin{equation*}
\nabla_{H}=(X_{1},X_{2},\cdots,X_{n},Y_{1},Y_{2},\cdots,Y_{n})
\end{equation*}
and the sub-Laplacian as
\begin{equation*}
-\Delta_{H}:=-\nabla_{H}\cdot\nabla_{H}=-\sum_{j=1}^{n}\big(X_{j}^{2}+Y_{j}^{2}\big),
\end{equation*}
respectively.

For any $\lambda>0$, the dilation is defined as 
\begin{equation*}
\delta_{\lambda}(\xi)=(\lambda z,\lambda^{2}t)
\end{equation*}
and the corresponding homogeneous dimension is $Q=2n+2$. Then the infinitesimal generator of the dilation $\delta_{\lambda}$ is denoted by $E$, where
\begin{equation}\label{SVF-E}
E=\sum_{j=1}^{n}\Big(x_{j}\frac{\partial}{\partial x_{j}}+y_{j}\frac{\partial}{\partial y_{j}}\Big)+2t\frac{\partial}{\partial t}.
\end{equation}

For any points $\xi=(z,t)$ and $\eta=(z',t')$, the homogeneous norm $|\xi|$ is defined as
\begin{equation*}
|\xi|=(|z|^{4}+16t^{2})^{\frac{1}{4}},
\end{equation*}
and, correspondingly, the distance between $\xi$ and $\eta$ is
\begin{equation*}
|\eta^{-1}\circ\xi|=\Big(\big(\sum_{j=1}^{n}\big[(x_{j}-x'_{j})^{2}+(y_{j}-y'_{j})^{2}\big]\big)^{2}+16\big[t-t'+\frac{1}{2}\sum_{j=1}^{n}\big(x'_{j}y_{j}-x_{j}y'_{j}\big)\big]^{2}\Big)^{\frac{1}{4}},
\end{equation*}
where $\eta^{-1}=-\eta$ is the inverse of $\eta$. Moreover, by the result of \cite{C1981}, we have the following triangle inequality
\begin{equation}\label{TRIA-INEQ}
|\xi\circ\eta|\leq|\xi|+|\eta|.
\end{equation}

Write $B_{H}(\eta,R)=\big\{\xi\in\mathbb{H}^{n}:|\eta^{-1}\circ\xi|<R\big\}$ as the ball centered at $\eta$ with radius $R$ and $B_{H}(\eta,R)^{C}=\mathbb{H}^{n}\backslash B_{H}(\eta,R)$. In particular, if $\eta=0$, we write $B_{H}(0,R):=B_{H}(R)$.

Since $|\delta_{\lambda}(\xi)|=\lambda|\xi|$, $|B_{H}(R)|=|B_{H}(1)|R^{Q}$. By the integral
\begin{equation*}
\int_{|z|^{4}+16t^{2}<1}dzdt=\frac{1}{4}\int_{|z|^{4}+t^{2}<1}dzdt,
\end{equation*}
we have
\begin{equation*}
|B_{H}(1)|=\frac{1}{4}\cdot\frac{2\pi^{\frac{Q-2}{2}}\Gamma(\frac{1}{2})\Gamma(\frac{Q+2}{4})}{(Q-2)\Gamma(\frac{Q-2}{2})\Gamma(\frac{Q+4}{4})}
=\frac{\pi^{n+\frac{1}{2}}\Gamma(\frac{n}{2})}{4(n+1)\Gamma(n)\Gamma(\frac{n+1}{2})}
\end{equation*}
and
\begin{equation*}
|\partial B_{H}(1)|=Q|B_{H}(1)|=\frac{\pi^{n+\frac{1}{2}}\Gamma(\frac{n}{2})}{2\Gamma(n)\Gamma(\frac{n+1}{2})}.
\end{equation*}
The details can be found in \cite{CL2001,H2013,HZ2024,H2023}.

Let $1\leq p<\infty$ and denote by $L_{2s}^{p}(\mathbb{H}^{n})$ the function space consisting of $u:\mathbb{H}^{n}\rightarrow\mathbb{R}$ with the restriction
\begin{equation*}
\|u\|_{L_{2s}^{p}(\mathbb{H}^{n})}:=\Big(\int_{\mathbb{H}^{n}}\frac{|u(\xi)|^{p}}{1+|\xi|^{Q+2s}}d\xi\Big)^{\frac{1}{p}}<\infty.
\end{equation*}
Define the Sobolev space as
\begin{equation*}W^{s,2}(\mathbb{H}^{n})=\big\{u\in L^{2}(\mathbb{H}^{n}): \mathcal{L}_{s/2}u\in L^{2}(\mathbb{H}^{n})\big\}
\end{equation*}

\begin{definition}[Dini continuity]\label{2DEF-DINI-CON}
Let $\Omega\subset\mathbb{H}^{n}$ be a measurable subset and $u:\Omega\rightarrow\mathbb{R}$ be a measurable function. For each $\xi\in\Omega$, the modulus of continuity of $u$ is defined by
\begin{equation*}
\omega_{u,\Omega,\xi}(r):=\sup_{\substack{\eta\in\Omega\\
|\eta^{-1}\circ\xi|\leq r}}|u(\xi)-u(\eta)|,
\end{equation*}
and the uniform modulus of continuity 
\begin{equation*}
\omega_{u,\Omega}(r):=\sup_{\xi\in\Omega}\omega_{u,\Omega,\xi}(r).
\end{equation*}
A function $u$ is said to be Dini continuous at $\xi$ if $\omega_{u,\Omega,\xi}(r):(0,\infty)\rightarrow[0,\infty)$ satisfies
\begin{equation*}
\int_{0}^{1}\frac{\omega_{u,\Omega,\xi}(r)}{r}dr<+\infty.
\end{equation*}
Furthermore, $u$ is uniformly Dini continuous in $\Omega$ if $\omega_{u,\Omega}(r)$ satisfies
\begin{equation*}
\int_{0}^{1}\frac{\omega_{u,\Omega}(r)}{r}dr<\infty.
\end{equation*}
\end{definition}

\subsection{Group Fourier transformation}\label{subsec-group-F}\label{subsec-group-fourier}
For each $\lambda\in\mathbb{R}\setminus\{0\}$, an irreducible unitary representation $\pi_{\lambda}$ of $\mathbb{H}^{n}$ realized on $L^{2}(\mathbb{R}^{n})$ is defined as
\begin{equation*}
\pi_{\lambda}(\xi)\varphi(w)=\exp[i\lambda t]\exp\Big[i\lambda(x\cdot w+\frac{1}{2}x\cdot y)\Big]\varphi(w+y),\quad\forall\varphi\in L^{2}(\mathbb{R}^{n}).
\end{equation*}
The group Fourier transform of a function $f\in L^{1}(\mathbb{H}^{n})$ is the operator-valued function defined, for each $\lambda\in\mathbb{R}\backslash\{0\}$, by
\begin{equation*}
\hat{f}(\lambda):=\pi_{\lambda}(f)=\int_{\mathbb{H}^{n}}f(\xi)\pi_{\lambda}(\xi)d\xi.
\end{equation*} 
See \cite{BFM2013,F1989,RT2016,T1998} for more details.

If $f\in L^{1}\cap L^{2}(\mathbb{H}^{n})$, it can be shown that $\hat{f}(\lambda)$ is a Hilbert-Schmidt operator and the Plancherel theorem holds 
\begin{equation}\label{eq-fxi-2dxi}
\int_{\mathbb{H}^{n}}|f(\xi)|^{2}d\xi=\frac{1}{(2\pi)^{n+1}}\int_{-\infty}^{+\infty}\|\hat{f}(\lambda)\|_{\mathrm{HS}}^{2}|\lambda|^{n}d\lambda,
\end{equation}
where $\|\cdot\|_{\mathrm{HS}}$ is the Hilbert-Schmidt norm given by $\|T\|_{\mathrm{HS}}^{2}=\mathrm{tr}(T^{*}T)$ for a Hilbert-Schmidt operator $T$, with $T^{*}$ being the adjoint operator of $T$. By polarizing the Plancherel identity we get the Parseval formula 
\begin{equation*}
\int_{\mathbb{H}^{n}}f(\xi)\overline{g(\xi)}d\xi=\frac{1}{(2\pi)^{n+1}}\int_{-\infty}^{+\infty}\mathrm{tr}(\hat{f}(\lambda)\hat{g}(\lambda)^{*})|\lambda|^{n}d\lambda.
\end{equation*}

For $\lambda\in\mathbb{R}\backslash\{0\}$ and each $\alpha\in\mathbb{N}_{0}^{n}$, a family of Hermite functions is defined as
\begin{equation*}
\Phi_{\alpha}^{\lambda}(x)=|\lambda|^{\frac{n}{4}}\Phi_{\alpha}(\sqrt{|\lambda|}x),\quad x\in\mathbb{R}^{n},
\end{equation*}
where $\Phi_{\alpha}$ is the normalized Hermite function on $\mathbb{R}^{n}$, which is an eigenfunction of the Hermite operator $H=-\Delta+|x|^{2}$ with eigenvalue $(2|\alpha|+n)$. Since the system $\{\Phi_{\alpha}^{\lambda}(x)\}$ is an orthonormal basis for $L^{2}(\mathbb{R}^{n})$, we have
\begin{equation*}
\|\hat{f}(\lambda)\|_{\mathrm{HS}}^{2}=\sum_{\alpha}\|\hat{f}(\lambda)\Phi_{\alpha}^{\lambda}\|_{L^{2}}^{2}.
\end{equation*}

For any function $\varphi\in L^{2}(\mathbb{R}^{n})$, the expansion is
\begin{equation*}
\varphi(x)=\sum_{\alpha\in\mathbb{N}^{n}}\langle\varphi,\Phi_{\alpha}^{\lambda}\rangle\Phi_{\alpha}^{\lambda}(x)=\sum_{k=0}^{\infty} P_{k}(\lambda)\varphi
\end{equation*}
with
\begin{equation*}
P_{k}(\lambda)\varphi=\sum_{|\alpha|=k}\langle\varphi,\Phi_{\alpha}^{\lambda}\rangle\Phi_{\alpha}^{\lambda}.
\end{equation*}

Let $H(\lambda)=-\Delta+|\lambda|^{2}|x|^{2}$ denote the scaled Hermite operator and then
\begin{equation*}
H(\lambda)\Phi_{\alpha}^{\lambda}=|\lambda|(2|\alpha|+n)\Phi_{\alpha}^{\lambda}.
\end{equation*}
So,
\begin{equation*}
H(\lambda)=\sum_{k=0}^{\infty}|\lambda|(2k+n)P_{k}(\lambda).
\end{equation*}
Moreover,
\begin{equation*}
\widehat{-\Delta_{H}f}(\lambda)=\hat{f}(\lambda)H(\lambda),\quad\widehat{Tf}(\lambda)=-i\lambda\hat{f}(\lambda).
\end{equation*}

Let 
\begin{equation*}
f^{\lambda}(z)=\int_{-\infty}^{+\infty}f(z,t)\exp[i\lambda t]dt,
\end{equation*} 
and then $\hat{f}(\lambda)=\mathcal{W}_{\lambda}(f^{\lambda})$, where $\mathcal{W}_{\lambda}$ is the Weyl transformation defined as
\begin{equation*}
\mathcal{W}_{\lambda}(g)=\int_{\mathbb{C}^{n}}g(z)\pi_{\lambda}(z,0)dz.
\end{equation*}
Denote $\varphi_{k}^{\lambda}(z)$ the scaled Laguerre functions of type $(n-1)$, namely,
\begin{equation*}
\varphi_{k}^{\lambda}(z)=L_{k}^{n-1}\Big(\frac{1}{2}|\lambda||z|^{2}\Big)\exp\Big[-\frac{1}{4}|\lambda||z|^{2}\Big],
\end{equation*}
where $L_{k}^{n-1}$ are the Laguerre polynomials of type $(n-1)$, see \cite[Chapter 1.4]{T1998} for the definition and properties. In particular,
\begin{equation*}
\mathcal{W}_{\lambda}(\varphi_{k}^{\lambda})=(2\pi)^{n}|\lambda|^{-n}P_{k}(\lambda).
\end{equation*}
The convolution of $f$ with $g$ on $\mathbb{H}^{n}$ is defined by
\begin{equation*}
f*g(\xi)=\int_{\mathbb{H}^{n}}f(\xi\circ\eta^{-1})g(\eta)d\eta=\int_{\mathbb{H}^{n}}f((z,t)\circ(-z',-t'))g(z',t')dz'dt'.
\end{equation*}
Then,
\begin{equation*}
(f*g)^{\lambda}(z)=\int_{\mathbb{C}^{n}}f^{\lambda}(z-z')g^{\lambda}(z')\exp\Big[\frac{i\lambda}{2}\mathrm{Im}(z\cdot\overline{z'})\Big]dz':=f^{\lambda}*_{\lambda}g^{\lambda}(z),
\end{equation*}
where the convolution $f^{\lambda}*_{\lambda}g^{\lambda}(z)$ is called the $\lambda$-twisted convolution and satisfies 
\begin{equation*}
\mathcal{W}_{\lambda}(f^{\lambda}*_{\lambda}g^{\lambda})=\mathcal{W}_{\lambda}(f^{\lambda})\mathcal{W}_{\lambda}(g^{\lambda}).
\end{equation*}

\subsection{Conformally invariant fractional sub-Laplacian}
For $0\leq s<\frac{Q}{2}$, the conformally invariant fractional sub-Laplacian $\mathcal{L}_{s}$ on $\mathbb{H}^{n}$ (see \cite{RT2016,BFM2013}) is defined as
\begin{equation*}
{\mathcal{L}}_{s}f(\xi)=\frac{1}{(2\pi)^{n+1}}\int_{-\infty}^{+\infty}
\Big(\sum_{k=0}^{\infty}(2|\lambda|)^{s}
\frac{\Gamma(\frac{2k+n}{2}+\frac{1+s}{2})}{\Gamma(\frac{2k+n}{2}+\frac{1-s}{2})}f^{\lambda}*_{\lambda}\varphi_{k}^{\lambda}(z)\Big)\exp[-i\lambda t]|\lambda|^{n}d\lambda.
\end{equation*}
Then,
\begin{equation}\label{eq-Ls-four}
\widehat{{\mathcal{L}}_{s}f}(\lambda)=\sum_{k=0}^{+\infty}(2|\lambda|)^{s}
\frac{\Gamma(\frac{2k+n}{2}+\frac{1+s}{2})}{\Gamma(\frac{2k+n}{2}+\frac{1-s}{2})}\hat{f}(\lambda)P_{k}(\lambda),
\end{equation}
which means that $\mathcal{L}_{s}$ corresponds to the spectral multiplier
\begin{equation*}
(2|\lambda|)^{s}\frac{\Gamma(\frac{2k+n}{2}+\frac{1+s}{2})}{\Gamma(\frac{2k+n}{2}+\frac{1-s}{2})},\quad k\in\mathbb{N}.
\end{equation*}
In particular, $\mathcal{L}_{1}=-\Delta_{H}$, $\mathcal{L}_{0}f(\xi)=f(\xi)$ and $\hat{f}(\lambda)=\displaystyle\sum_{k=0}^{+\infty}\hat{f}(\lambda)P_{k}(\lambda)$.

Based on the pointwise integral representation \eqref{NON-HOM-SFR} of the fractional sub-Laplacian $\mathcal{L}_{s}$ on $\mathbb{H}^{n}$, we have the following limit property.

\begin{lemma}\label{3LEM-LIM-S1}
If $u\in C_{0}^{\infty}(\mathbb{H}^{n})$, then 
\begin{equation*}
\lim_{s\rightarrow 0^{+}}\mathcal{L}_{s}u(\xi)=u(\xi),\quad\forall\xi\in\mathbb{H}^{n}.
\end{equation*}
\end{lemma}

\begin{proof} 
Let $0<s<\frac{\beta}{2}$ with a given $\beta\in(0,1)$, and $R>0$ sufficiently large such that $\mathrm{supp}(u)\subset B_{H}(\xi,R)$. It holds
\begin{align}\label{ML-BR-BRC}
\mathcal{L}_{s}u(\xi)=&C_{Q,s}\int_{B_{H}(\xi,R)}\frac{u(\xi)-u(\eta)}{|\eta^{-1}\circ\xi|^{Q+2s}}d\eta+C_{Q,s}\int_{B_{H}(\xi,R)^{C}}\frac{u(\xi)-u(\eta)}{|\eta^{-1}\circ\xi|^{Q+2s}}d\eta\nonumber\\
:=&\mathrm{I}_{11}+\mathrm{I}_{12}.
\end{align}
Taking the limit $s\rightarrow 0^{+}$ for $\mathrm{I}_{11}$,
\begin{align}\label{EXT-BR-IDFS}
\lim_{s\rightarrow 0^{+}}|\mathrm{I}_{11}|\leq&\lim_{s\rightarrow 0^{+}}C_{Q,s}[u]_{\Gamma^{0,\beta}(\mathbb{H}^{n})}\int_{B_{H}(\xi,R)}|\eta^{-1}\circ\xi|^{\beta-Q-2s}d\eta\nonumber\\
=&\lim_{s\rightarrow 0^{+}}\frac{C_{Q,s}[u]_{\Gamma^{0,\beta}(\mathbb{H}^{n})}|\partial B_{H}(1)|R^{\beta-2s}}{\beta-2s}\nonumber\\
=&\lim_{s\rightarrow 0^{+}}\frac{C_{Q,s}}{s(\beta-2s)}[u]_{\Gamma^{0,\beta}(\mathbb{H}^{n})}|\partial B_{H}(1)|R^{\beta-2s}s\nonumber\\
=&\lim_{s\rightarrow 0^{+}}\frac{2^{n+1+3s}\Gamma^{2}(\frac{n+s+1}{2})}{(\beta-2s)\pi^{n+1}\Gamma(1-s)}[u]_{\Gamma^{0,\beta}(\mathbb{H}^{n})}|\partial B_{H}(1)|R^{\beta-2s}s=0,
\end{align}
where $[u]_{\Gamma^{0,\beta}(\mathbb{H}^{n})}=\sup_{\xi,\eta\in\mathbb{H}^{n}}\frac{|u(\xi)-u(\eta)|}{|\eta^{-1}\circ\xi|^{\beta}}$ is the seminorm of H\"older continuous function of order $\beta$ with respect to the norm $|\cdot|$.
On the other hand, as $s\to 0^{+}$, 
\begin{align}\label{EXT-BRC-IDFS}
\mathrm{I}_{12}=&C_{Q,s}\int_{B_{H}(\xi,R)^{C}}\frac{u(\xi)}{|\eta^{-1}\circ\xi|^{Q+2s}}d\eta=\frac{C_{Q,s}|\partial B_{H}(1)|}{2sR^{2s}}u(\xi)\nonumber\\
\to&\frac{2^{n+1}\Gamma^{2}(\frac{n+1}{2})}{2\pi^{n+1}}|\partial B_{H}(1)|u(\xi)=u(\xi).
\end{align}
Substituting \eqref{EXT-BR-IDFS} and \eqref{EXT-BRC-IDFS} into \eqref{ML-BR-BRC} yields the desired result.
\end{proof}

\subsection{Intertwining operator on the CR sphere \texorpdfstring{$\mathbb{S}^{2n+1}$}{S\^{2n+1}}}\label{subsec-operator-A2s} 
Most of this subsection is taken from the well-written introduction in \cite{BFM2013}. The readers can find more details in Section $1$ of \cite{BFM2013}.

Denote the complex sphere as
\begin{equation*}
\mathbb{S}^{2n+1}=\Big\{\zeta=(\zeta_{1},\zeta_{2},\cdots,\zeta_{n+1})\in\mathbb{C}^{n+1}:\sum_{j=1}^{n+1}|\zeta_{j}|^{2}=1\Big\}.
\end{equation*}
The complexified tangent bundle $\mathbb{C}T\mathbb{S}^{2n+1}$ is generated by the vectors $T_{j},\overline{T}_{j},j=1,2,\cdots,n+1$ and $\mathcal{T}$, where
\begin{equation*}
T_{j}=\frac{\partial}{\partial\zeta_{j}}-\overline{\zeta_{j}}\sum_{k=1}^{n+1} \zeta_{k}\frac{\partial}{\partial\zeta_{k}},\quad\mathcal{T}=\frac{i}{2} \sum_{k=1}^{n+1}\Big(\zeta_{k}\frac{\partial}{\partial\zeta_{k}}-\overline{\zeta_{k}}\frac{\partial}{\partial\overline{\zeta_{k}}}\Big).
\end{equation*}

It is known that $L^{2}(\mathbb{S}^{2n+1})$ can be decomposed into its $U(n+1)$-irreducible components
\begin{equation}\label{eq-sphe-decom}
L^{2}(\mathbb{S}^{2n+1})=\bigoplus_{j,k\geq 0}\mathcal{H}_{j,k},
\end{equation}
where $\mathcal{H}_{j,k}$ is the space of restrictions to $\mathbb{S}^{2n+1}$ of harmonic polynomials $p(z,\bar{z})$ on $\mathbb{C}^{n+1}$ which are homogeneous of degree $j$ in $z$ and degree $k$ in $\bar{z}$. Consequently, every $F\in L^{2}(\mathbb{S}^{2n+1})$ admits a unique orthogonal expansion
\begin{equation*}
F=\sum_{j,k\geq 0}F_{j,k},\quad F_{j,k}\in\mathcal{H}_{j,k},
\end{equation*}
where the series converges in $L^{2}(\mathbb{S}^{2n+1})$. Moreover, the orthogonality of the subspaces $\mathcal{H}_{j,k}$ yields the Parseval identity
\begin{equation*}
\|F\|_{L^{2}(\mathbb{S}^{2n+1})}^{2}=\sum_{j,k\geq 0}\|F_{j,k}\|_{L^{2}(\mathbb{S}^{2n+1})}^{2}.
\end{equation*}

For $0<s<\frac{Q}{2}$, the general {\it intertwining operator} $\mathcal{A}_{2s}$ of order $2s$ is defined with respect to the spherical harmonics as
\begin{equation*}
\mathcal{A}_{2s}Y=a_{j,k}(2s)Y,\quad Y\in\mathcal{H}_{j,k},\quad j,k=0,1,2,\cdots,
\end{equation*}
where
\begin{equation}\label{eq-ajk-spectrum}
a_{j,k}(2s)=\frac{\Gamma(\frac{Q+2s}{4}+j)
\Gamma(\frac{Q+2s}{4}+k)}{\Gamma(\frac{Q-2s}{4}+j)\Gamma(\frac{Q-2s}{4}+k)}.
\end{equation}
In particular, $\mathcal{A}_{2}$ is the conformal sub-Laplacian as follows
\begin{equation*}
\mathcal{D}=\mathcal{L}+\frac{n^{2}}{4}=\mathcal{L}+(\lambda_{0}(2))^{2},
\end{equation*}
where $\lambda_{0}(2)=\frac{n}{2}$ and 
\begin{equation*}
\mathcal{L}=-\frac{1}{2}\sum_{j=1}^{n+1}(T_{j}\overline{T}_{j}+\overline{T}_{j} T_{j}).
\end{equation*}

Cayley transform $\mathcal{C}:\mathbb{H}^{n}\to\mathbb{S}^{2n+1}\setminus (0,0,\cdots,0,-1)$ is defined as
\begin{equation*}
\mathcal{C}(z,t)=\Big(\frac{z}{1+\frac{1}{4}|z|^{2}+it},\frac{1-\frac{1}{4}|z|^{2}-it}{1+\frac{1}{4}|z|^{2}+it}\Big),
\end{equation*}
and its Jacobian is
\begin{equation*}
J_{\mathcal{C}}(z,t)=2\Big(\big(1+\frac{1}{4}|z|^{2}\big)^{2}+t^{2}\Big)^{-\frac{Q}{2}}.
\end{equation*}
Thus,
\begin{equation*}
\int_{\mathbb{S}^{2n+1}}F(\zeta)d\zeta=\int_{\mathbb{H}^{n}}(F\circ\mathcal{C})(z,t)J_{\mathcal{C}}(z,t)dzdt.
\end{equation*}
The intertwining relation between $\mathcal{A}_{2s}$ and $\mathcal{L}_{s}$ is
\begin{equation}\label{eq-conformal-s}
\mathcal{L}_{s}\big((2^{Q-1}J_{\mathcal{C}})^{\frac{Q-2s}{2Q}} (F\circ\mathcal{C})\big)=(2^{Q-1}J_{\mathcal{C}})^{\frac{Q+2s}{2Q}} (\mathcal{A}_{2s}F)\circ\mathcal{C}.
\end{equation}

\section{The logarithmic sub-Laplacian}\label{sec-log-sub-Laplacian}
In this section, we show the definition of logarithmic sub-Laplacian on $\mathbb{H}^{n}$ and complete the proof of Theorem \ref{thm-log-subla} by four properties: integral representation, continuity, $L^{p}$ convergence and Fourier representation.

\subsection{Pointwise integral representation of \texorpdfstring{$\mathcal{L}_{\log}^{H}$}{L\_{log}\^{H}}}\label{sssec-point-integ}
\begin{proposition}\label{3pro-point-integ}
For any $u\in C_{0}^{\infty}(\mathbb{H}^{n})$, it holds
\begin{align}\label{eq-point-integ-repres}
&\frac{d}{ds}\Big|_{s=0}\mathcal{L}_{s}u(\xi)
=C_{Q}\int_{\mathbb{H}^{n}}\frac{u(\xi)1_{B_{H}(\xi,1)}(\eta)-u(\eta)}{|\eta^{-1}\circ\xi|^{Q}}d\eta+\Psi_{Q}u(\xi)\nonumber\\
=&C_{Q}\Big(\int_{B_{H}(\xi,1)}\frac{u(\xi)-u(\eta)}{|\eta^{-1}\circ\xi|^{Q}}d\eta-\int_{B_{H}(\xi,1)^{C}}\frac{u(\eta)}{|\eta^{-1}\circ\xi|^{Q}}d\eta\Big)+\Psi_{Q}u(\xi),
\end{align}
where
\begin{equation*}
C_{Q}=\frac{2^{n+1}\Gamma^{2}(\frac{n+1}{2})}{\pi^{n+1}},\quad\Psi_{Q}=3\ln(2)+\psi\big(\frac{n+1}{2}\big)-\gamma.
\end{equation*}
\end{proposition}

\begin{lemma}\label{3LEM-BALL-DEF}
For any $u\in C_{0}^{\infty}(\mathbb{H}^{n})$ and any $\xi\in\mathbb{H}^{n}$, choose $R$ sufficiently large such that $R\geq 4$, $|\xi|\leq\frac{R}{2}$ and $\mathrm{supp}(u)\subset B_{H}(\frac{R}{4})$. Then,
\begin{equation}\label{DDS-LSU-BALL}
\frac{d}{ds}\Big|_{s=0}\mathcal{L}_{s}u(\xi)=C_{Q}\int_{B_{H}(\xi,R)}\frac{u(\xi)-u(\eta)}{|\eta^{-1}\circ\xi|^{Q}}d\eta+(\Psi_{Q}-2\ln R)u(\xi).
\end{equation}
\end{lemma}

\begin{proof}
As in the proof of Lemma \ref{3LEM-LIM-S1}, let $0<s<\frac{\beta}{2}$. Replacing $\eta^{-1}\circ\xi$ with $\eta$ in \eqref{NON-HOM-SFR} leads to
\begin{align*}
\mathcal{L}_{s}u(\xi)=&C_{Q,s}\int_{\mathbb{H}^{n}}\frac{u(\xi)-u(\xi\circ\eta^{-1})}{|\eta|^{Q+2s}}d\eta=C_{Q,s}\int_{\mathbb{H}^{n}}\frac{u(\xi)-u(\xi\circ\eta)}{|\eta|^{Q+2s}}d\eta\\
:=&L_{1}(s,\xi)+L_{2}(s)u(\xi),
\end{align*}
with
\begin{equation*}
L_{1}(s,\xi)=C_{Q,s}\Big(\int_{B_{H}(R)}\frac{u(\xi)-u(\xi\circ\eta)}{|\eta|^{Q+2s}}d\eta-\int_{B_{H}(R)^{C}}\frac{u(\xi\circ\eta)}{|\eta|^{Q+2s}}d\eta\Big),
\end{equation*}
and
\begin{equation*}
L_{2}(s)=C_{Q,s}\int_{B_{H}(R)^{C}}\frac{1}{|\eta|^{Q+2s}}d\eta=\frac{C_{Q,s}|\partial B_{H}(1)|}{2sR^{2s}}.
\end{equation*}
Then
\begin{equation*}
\lim_{s\rightarrow 0^{+}}\frac{\mathcal{L}_{s}u(\xi)-u(\xi)}{s}=\lim_{s\rightarrow 0^{+}}\Big(\frac{L_{1}(s,\xi)}{s}+\frac{L_{2}(s)-1}{s}u(\xi)\Big).
\end{equation*}

Letting $\xi\circ\eta\in\mathrm{supp}(u)\subset B_{H}(\frac{R}{4})$ for $|\xi|\leq\frac{R}{2}$ it holds
\begin{equation*}
|\eta|=|\xi^{-1}\circ\xi\circ\eta|\leq|\xi^{-1}|+|\xi\circ\eta|\leq R.
\end{equation*}
Thus, the second integral in $L_{1}(s,\xi)$ vanishes and 
\begin{align}\label{ARS-DNS-UXI}
\lim_{s\rightarrow 0^{+}}\frac{L_{1}(s,\xi)}{s}=&\lim_{s\rightarrow 0^{+}}\frac{C_{Q,s}}{s}\int_{B_{H}(R)}\frac{u(\xi)-u(\xi\circ\eta)}{|\eta|^{Q+2s}}d\eta\nonumber\\
=&C_{Q}\int_{B_{H}(R)}\frac{u(\xi)-u(\xi\circ\eta)}{|\eta|^{Q}}d\eta:=\tilde{L_{1}}(\xi).
\end{align}
Moreover, the convergence is uniform for any $\xi\in B_{H}(\frac{R}{2})$ due to $u\in\Gamma_{c}^{\beta}(\mathbb{H}^{n})$. Noting that
\begin{equation*}
\displaystyle\lim_{s\rightarrow 0^{+}}L_{2}(s)=\frac{1}{2}C_{Q}|\partial B_{H}(1)|=1,
\end{equation*}
we have
\begin{align}\label{SR0-BRS-1S}
\lim_{s\rightarrow 0^{+}}\frac{L_{2}(s)-1}{s}=&\frac{1}{2}|\partial B_{H}(1)|\frac{d}{ds}\big(\frac{C_{Q,s}}{sR^{2s}}\big)\Big|_{s=0}\nonumber\\
=&\frac{1}{2}|\partial B_{H}(1)|C_{Q}\Big[3\ln(2)+\frac{\Gamma'(\frac{n+1}{2})}{\Gamma(\frac{n+1}{2})}+\Gamma'(1)-2\ln{R}\Big]\nonumber\\
=&\Psi_{Q}-2\ln{R}:=\tilde{L_{2}}.
\end{align}
Combining \eqref{ARS-DNS-UXI} and \eqref{SR0-BRS-1S}, we have
\begin{equation*}
\lim_{s\rightarrow 0^{+}}\frac{\mathcal{L}_{s}u(\xi)-u(\xi)}{s}=C_{Q}\int_{B_{H}(R)}\frac{u(\xi)-u(\xi\circ\eta)}{|\eta|^{Q}}d\eta+(\Psi_{Q}-2\ln R)u(\xi).
\end{equation*}
The result follows by the change of variables.
\end{proof}

\textbf{Proof of Proposition \ref{3pro-point-integ}}. Noting that 
\begin{equation*}
2\ln{R}=C_{Q}|\partial B_{H}(1)|\int_{1}^{R}\frac{d\rho}{\rho}=C_{Q}\int_{B_{H}(R)\setminus B_{H}(1)}\frac{d\eta}{|\eta|^{Q}},
\end{equation*}
and $|\xi\circ\eta|\geq|\eta|-|\xi^{-1}|\geq\frac{R}{4}$ for $|\eta|>R$, we have
\begin{align*}
&\tilde{L_{1}}(\xi)+\tilde{L_{2}}u(\xi)\\
=&C_{Q}\Big(\int_{B_{H}(R)}\frac{u(\xi)-u(\xi\circ\eta)}{|\eta|^{Q}}d\eta-u(\xi)\int_{B_{H}(R)\backslash B_{H}(1)}\frac{1}{|\eta|^{Q}}d\eta\Big)+\Psi_{Q}u(\xi)\\
=&C_{Q}\Big(\int_{B_{H}(1)}\frac{u(\xi)-u(\xi\circ\eta)}{|\eta|^{Q}}d\eta-\int_{B_{H}(R)\backslash B_{H}(1)}\frac{u(\xi\circ\eta)}{|\eta|^{Q}}d\eta\Big)+\Psi_{Q}u(\xi)\\
=&C_{Q}\Big(\int_{B_{H}(1)}\frac{u(\xi)-u(\xi\circ\eta)}{|\eta|^{Q}}d\eta-\int_{B_{H}(1)^{C}}\frac{u(\xi\circ\eta)}{|\eta|^{Q}}d\eta\Big)+\Psi_{Q}u(\xi)\\
=&C_{Q}\int_{B_{H}(R)}\frac{u(\xi)1_{B_{H}(1)}(\eta)-u(\xi\circ\eta)}{|\eta|^{Q}}d\eta+\Psi_{Q}u(\xi).
\end{align*}
Thus, we get \eqref{eq-point-integ-repres} by replacing $\xi\circ\eta$ with $\eta$.\qed

Next, we rewrite Proposition \ref{3pro-point-integ} as the following more general form.
\begin{proposition}[]\label{pro-equiv-def}
For any bounded open subset $\Omega\subset\mathbb{H}^{n}$ such that $\xi\in\Omega$,
\begin{align}\label{3-eq1uiv-eq}
\mathcal{L}_{\log}^{H}u(\xi)=&C_{Q}\Big(\int_{\Omega}\frac{u(\xi)-u(\eta)}{|\eta^{-1}\circ\xi|^{Q}}d\eta-\int_{\mathbb{H}^{n}\setminus\Omega}\frac{u(\eta)}{|\eta^{-1}\circ\xi|^{Q}}d\eta\Big)\nonumber\\
&+[\Phi_{\Omega}(\xi)+\Psi_{Q}]u(\xi),\quad\forall u\in C_{0}^{\infty}(\mathbb{H}^{n}),
\end{align}
where
\begin{equation*}
\Phi_{\Omega}(\xi):=C_{Q}\Big(\int_{B_{H}(\xi,1)\backslash\Omega}\frac{1}{|\eta^{-1}\circ\xi|^{Q}}d\eta-\int_{\Omega\backslash B_{H}(\xi,1)}\frac{1}{|\eta^{-1}\circ\xi|^{Q}}d\eta\Big).
\end{equation*}
Take $R>0$ determined by $|\Omega|=|B_{H}(R)|$ and then $\Phi_{\Omega}(\xi)$ satisfies
\begin{equation}\label{PHI-OMEGA-XILOG}
\Phi_{\Omega}(\xi)\geq-2\ln{R},\quad\forall\xi\in\Omega.
\end{equation}
Moreover, the equality in \eqref{PHI-OMEGA-XILOG} holds if and only if $\Omega=B_{H}(\xi,R)$.
\end{proposition}

\begin{proof}
A direct calculation gives
\begin{align*}
&\int_{B_{H}(\xi,1)}\frac{u(\xi)-u(\eta)}{|\eta^{-1}\circ\xi|^{Q}}d\eta-\int_{B_{H}(\xi,1)^{C}}\frac{u(\eta)}{|\eta^{-1}\circ\xi|^{Q}}d\eta\\
=&\int_{\Omega}\frac{u(\xi)-u(\eta)}{|\eta^{-1}\circ\xi|^{Q}}d\eta-\int_{\mathbb{H}^{n}\setminus\Omega}\frac{u(\eta)}{|\eta^{-1}\circ\xi|^{Q}}d\eta\\
&+\Big(\int_{B_{H}(\xi,1)\backslash\Omega}\frac{1}{|\eta^{-1}\circ\xi|^{Q}}d\eta-\int_{\Omega\backslash B_{H}(\xi,1)}\frac{1}{|\eta^{-1}\circ\xi|^{Q}}d\eta\Big)u(\xi).
\end{align*}
Thus, the representation \eqref{eq-point-integ-repres} can be rewritten in the form of \eqref{3-eq1uiv-eq}.

Without loss of generality, for the inequality \eqref{PHI-OMEGA-XILOG}, we will only consider the case $\xi=0$. In fact, the general case follows by the group left translation. 
 
Since $|\Omega\setminus B_{H}(R)|=|B_{H}(R)\setminus\Omega|$, we have
\begin{equation*}
\int_{\Omega\setminus B_{H}(R)}\frac{d\eta}{|\eta|^{Q}}\leq\int_{B_{H}(R)\setminus\Omega}\frac{d\eta}{|\eta|^{Q}},
\end{equation*} 
and equality holds if and only if $\Omega=B_{H}(R)$.

For $R\geq 1$, noting that $B_{H}(R)\setminus\Omega=(B_{H}(R)\setminus(\Omega\cup B_{H}(1)))\cup(B_{H}(1)\setminus\Omega)$, it holds
\begin{align*}
&\int_{B_{H}(1)\setminus\Omega}\frac{d\eta}{|\eta|^{Q}}-\int_{\Omega\setminus B_{H}(1)}\frac{d\eta}{|\eta|^{Q}}\\
=&\int_{B_{H}(1)\setminus\Omega}\frac{d\eta}{|\eta|^{Q}}-\int_{(\Omega\cap B_{H}(R))\setminus B_{H}(1)}\frac{d\eta}{|\eta|^{Q}}-\int_{\Omega\setminus B_{H}(R)}\frac{d\eta}{|\eta|^{Q}}\\
\geq&\int_{B_{H}(1)\setminus\Omega}\frac{d\eta}{|\eta|^{Q}}-\int_{(\Omega\cap B_{H}(R))\setminus B_{H}(1)}\frac{d\eta}{|\eta|^{Q}}-\int_{B_{H}(R)\setminus \Omega}\frac{d\eta}{|\eta|^{Q}}\\
=&-\int_{(\Omega\cap B_{H}(R))\setminus B_{H}(1)}\frac{d\eta}{|\eta|^{Q}}-\int_{(B_{H}(R)\setminus(\Omega\cup B_{H}(1)))}\frac{d\eta}{|\eta|^{Q}}\\
=&-\int_{B_{H}(R)\setminus B_{H}(1)}\frac{d\eta}{|\eta|^{Q}}=-|\partial B_{H}(1)|\ln{R}.
\end{align*}
For $R<1$, we have
\begin{align*}
&\int_{B_{H}(1)\setminus\Omega}\frac{d\eta}{|\eta|^{Q}}-\int_{\Omega\setminus B_{H}(1)}\frac{d\eta}{|\eta|^{Q}}\\
=&\int_{B_{H}(1)\setminus(B_{H}(R)\cup\Omega)}\frac{d\eta}{|\eta|^{Q}}+\int_{B_{H}(R)\setminus\Omega}\frac{d\eta}{|\eta|^{Q}}-\int_{\Omega\setminus B_{H}(1)}\frac{d\eta}{|\eta|^{Q}}\\
\geq&\int_{B_{H}(1)\setminus(B_{H}(R)\cup\Omega)}\frac{d\eta}{|\eta|^{Q}}+\int_{\Omega\setminus B_{H}(R)}\frac{d\eta}{|\eta|^{Q}}-\int_{\Omega\setminus B_{H}(1)}\frac{d\eta}{|\eta|^{Q}}\\
=&\int_{B_{H}(1)\setminus(B_{H}(R)\cup\Omega)}\frac{d\eta}{|\eta|^{Q}}+\int_{(B_{H}(1)\cap\Omega)\setminus B_{H}(R)}\frac{d\eta}{|\eta|^{Q}}\\
=&\int_{B_{H}(1)\setminus B_{H}(R)}\frac{d\eta}{|\eta|^{Q}}=-|\partial B_{H}(1)|\ln{R}.
\end{align*}
Using the definition of $\Phi_{\Omega}(\xi)$, we obtain
\begin{equation*}
\Phi_{\Omega}(0)\geq-C_{Q}|\partial B_{H}(1)|\ln{R}=-2\ln{R},
\end{equation*}
and the equality holds if and only if $\Omega=B_{H}(R)$. 
\end{proof}

\begin{remark}
If $\Omega=B_{H}(\xi,R)$, then $\Phi_{\Omega}(\xi)=-2\ln R$ and
\begin{align*}
\mathcal{L}_{\log}^{H}u(\xi)=&C_{Q}\Big(\int_{B_{H}(\xi,R)}\frac{u(\xi)-u(\eta)}{|\eta^{-1}\circ\xi|^{Q}}d\eta-\int_{B_{H}(\xi,R)^{C}}\frac{u(\eta)}{|\eta^{-1}\circ\xi|^{Q}}d\eta\Big)\\
&+(\Psi_{Q}-2\ln R)u(\xi)
\end{align*}
holds for any $u\in C_{0}^{\infty}(\mathbb{H}^{n})$. Moreover, we recover \eqref{DDS-LSU-BALL} again under the condition $\mathrm{supp}(u)\subset B_{H}(\xi,R)$.
\end{remark}

\begin{remark}\label{1REM-PSIQ-EUMA} 
$(1).$ Since $\psi(t+1)=\frac{1}{t}+\psi(t)$ and $\psi(\frac{1}{2})=-\gamma-2\ln(2)$, we obtain
\begin{equation*}
\Psi_{Q}=
\begin{cases}
\ln(2)-2\gamma+\displaystyle\sum_{k=1}^{n/2}\frac{2}{2k-1},&n\in 2\mathbb{N},\\
3\ln(2)-2\gamma+\displaystyle\sum_{k=1}^{(n-1)/2}\frac{1}{k},&n\in 2\mathbb{N}+1, n\geq 3,\\
3\ln(2)-2\gamma,&n=1,
\end{cases}
\end{equation*}
where the Euler-Mascheroni constant $\gamma\approx 0.577216$. Moreover, it holds $\Psi_{Q}>0$ due to 
\begin{equation*}
\psi^{\prime}(t)=\frac{\Gamma^{\prime\prime}(t)\Gamma(t)-\big(\Gamma^{\prime}(t)\big)^{2}}{\Gamma^{2}(t)}>0\quad \text{ for }t>0
\end{equation*}
and $3\ln(2)+\psi(1)-\gamma>0$.

$(2).$ If $R\leq\sqrt{8\exp\big[\psi(\frac{n+1}{2})-\gamma\big]}$, then $\Phi_{\Omega}+\Psi_{Q}\geq 0$ for any $\xi\in\Omega$.
\end{remark}

\subsection{The continuity of \texorpdfstring{$\mathcal{L}_{\log}^{H}$}{L\_{log}\^{H}}}\label{ssec-continuity}
If $u\in C_{0}^{\infty}(\mathbb{H}^{n})$, it is easy to prove that $u\in L_{0}^{1}(\mathbb{H}^{n})$ and $u$ is uniformly Dini continuous. So, we will discuss the definition of $\mathcal{L}_{\log}^{H}$ on a larger class of functions and get the following results.

\begin{proposition}[]\label{3pro-dini}
Let $u\in L_{0}^{1}(\mathbb{H}^{n})$. The following results hold.

$(1).$ If $u$ is Dini continuous at $\xi\in\mathbb{H}^{n}$, then 
$\mathcal{L}_{\log}^{H}u(\xi)$ is well-defined by \eqref{eq-point-integ-repres};

$(2).$ If $u$ is uniformly Dini continuous in some open subset $\Omega\subset \mathbb{H}^{n}$, then $\mathcal{L}_{\log}^{H}u$ is continuous in $\Omega$.
\end{proposition}

For the proof, we need the following lemma.

\begin{lemma}[]\label{3LEM-LEB-ESGT}
Let $u\in L_{0}^{1}(\mathbb{H}^{n})$, and let $v:\mathbb{H}^{n}\to\mathbb{R}$ be measurable. Suppose that
\begin{equation*}
|v(\xi)|\leq\frac{C}{1+|\xi|^{Q}},\quad\xi\in\mathbb{H}^{n},
\end{equation*}
for some constant $C>0$. Then the convolution
\begin{equation*}
(v*u)(\xi)=\int_{\mathbb{H}^{n}}v(\xi\circ\eta^{-1})u(\eta)d\eta
\end{equation*}
is well-defined and continuous. Moreover, for every compact set $K\subset\mathbb{H}^{n}$, there exists a constant $C_{K}>0$, depending only on $C$, $Q$, and $K$, such that
\begin{equation*}
\sup_{\xi\in K}|(v*u)(\xi)|\leq C_{K}\|u\|_{L_{0}^{1}(\mathbb{H}^{n})}.
\end{equation*}
\end{lemma}
\begin{proof}
Fix a compact set $K\subset\mathbb{H}^{n}$, and choose $R>0$ such that $|\xi|\leq R$ for all $\xi\in K$. By the triangle inequality and $\eta=(\xi\circ\eta^{-1})^{-1}\circ\xi$, we have
\begin{equation*}
|\eta|\leq |\xi\circ\eta^{-1}|+R.
\end{equation*}
Consequently, there exists a constant $A_{K}>0$ such that
\begin{equation*}
1+|\eta|^{Q}\leq A_{K}\big(1+|\xi\circ\eta^{-1}|^{Q}\big),\quad\xi\in K,\quad \eta\in\mathbb{H}^{n}.
\end{equation*}
It follows that
\begin{align*}
\int_{\mathbb{H}^{n}}|v(\xi\circ\eta^{-1})u(\eta)|d\eta\leq& C\int_{\mathbb{H}^{n}}\frac{|u(\eta)|}{1+|\xi\circ\eta^{-1}|^{Q}}d\eta\\
\leq&CA_{K}\int_{\mathbb{H}^{n}}\frac{|u(\eta)|}{1+|\eta|^{Q}}d\eta\\
=&C_{K}\|u\|_{L_{0}^{1}(\mathbb{H}^{n})}.
\end{align*}
This proves absolute convergence at every point and the asserted bound on compact sets.

We next prove continuity when $u\in C_{c}(\mathbb{H}^{n})$. Fix $\xi_{0}\in\mathbb{H}^{n}$, and let $K$ be a compact neighborhood of $\xi_{0}$. Set $S=\mathrm{supp}(u)$ and $J=K\circ S^{-1}$. The set $J$ is compact. Since the Heisenberg group is unimodular, the change of variables $\zeta=\xi\circ\eta^{-1}$ gives
\begin{equation*}
(v*u)(\xi)=\int_{J}v(\zeta)u(\zeta^{-1}\circ\xi)d\zeta,\quad\xi\in K.
\end{equation*}
For every fixed $\zeta$, continuity of $u$ implies
\begin{equation*}
u(\zeta^{-1}\circ\xi)\rightarrow u(\zeta^{-1}\circ\xi_{0})\quad\text{ as }\xi\to\xi_{0}.
\end{equation*}
Moreover,
\begin{equation*}
|v(\zeta)u(\zeta^{-1}\circ\xi)|\leq C\|u\|_{L^{\infty}}\mathbf{1}_{J}(\zeta),
\end{equation*}
and the right-hand side is integrable. The dominated convergence theorem therefore yields $(v*u)(\xi)\to(v*u)(\xi_{0})$. Thus $v*u$ is continuous.

Finally, let $u\in L_{0}^{1}(\mathbb{H}^{n})$. By the density of $C_{c}(\mathbb{H}^{n})$ in $L_{0}^{1}(\mathbb{H}^{n})$, choose $u_{j}\in C_{c}(\mathbb{H}^{n})$ such that
\begin{equation*}
\|u_{j}-u\|_{L_{0}^{1}(\mathbb{H}^{n})}\rightarrow 0.
\end{equation*}
For every compact set $K$, the preceding estimate gives
\begin{equation*}
\sup_{\xi\in K}|(v*u_{j})(\xi)-(v*u)(\xi)|\leq C_{K}\|u_{j}-u\|_{L_{0}^{1}(\mathbb{H}^{n})}\rightarrow 0.
\end{equation*}
Hence $v*u$ is a locally uniform limit of continuous functions and is therefore continuous on $\mathbb{H}^{n}$.
\end{proof}

\textbf{Proof of Proposition \ref{3pro-dini}.} It is easy to see that
\begin{align*}
&\Big|\int_{B_{H}(\xi,1)}\frac{u(\xi)-u(\eta)}{|\eta^{-1}\circ\xi|^{Q}}d\eta-\int_{B_{H}(\xi,1)^{C}}\frac{u(\eta)}{|\eta^{-1}\circ\xi|^{Q}}d\eta\Big|\\
\leq&|\partial B_{H}(1)|\int_{0}^{1}\frac{\omega_{u,\Omega,\xi}(r)}{r}dr+C\int_{\mathbb{H}^{n}}\frac{|u(\eta)|}{(1+|\eta|)^{Q}}d\eta<+\infty,
\end{align*}
where the positive constant $C$ depends on $\xi$. Together with \eqref{eq-point-integ-repres} we show that $\mathcal{L}_{\log}^{H}u(\xi)$ is well-defined.

Next, we show that if $u$ is uniformly Dini continuous in the open subset $\Omega\subset\mathbb{H}^{n}$, then $\mathcal{L}_{\log}^{H}u$ is continuous in $\Omega$. Define
\begin{equation}\label{LLOG-G1-G2}
\mathcal{L}_{\log}^{H}u=C_{Q}\mathcal{J}_{1}+\mathcal{J}_{2},
\end{equation}
where $\mathcal{J}_{1},\mathcal{J}_{2}:\mathbb{H}^{n}\rightarrow\mathbb{R}$, and
\begin{gather*}
\mathcal{J}_{1}(\xi)=\int_{B_{H}(\xi,1)}\frac{u(\xi)-u(\eta)}{|\eta^{-1}\circ\xi|^{Q}}d\eta,\\
\mathcal{J}_{2}(\xi)=-C_{Q}\int_{B_{H}(\xi,1)^{C}}\frac{u(\eta)}{|\eta^{-1}\circ\xi|^{Q}}d\eta+\Psi_{Q}u(\xi).
\end{gather*}
By Lemma \ref{3LEM-LEB-ESGT}, it is easy to verify that $\mathcal{J}_{2}(\xi)$ is continuous in $\Omega$.

Fix $\xi_{0}\in\Omega$, define $R:=\min\big\{1,\frac{d(\xi_{0})}{8}\big\}$ with $d(\xi_{0})=\mathrm{dist}(\xi_{0},\partial\Omega)$ and choose $\varepsilon<R$ sufficiently small. For any $\xi\in\Omega$ satisfying $|\xi_{0}^{-1}\circ\xi|<\varepsilon$, it holds 
\begin{align*}
&|\mathcal{J}_{1}(\xi)-\mathcal{J}_{1}(\xi_{0})|\\
=&\Big|\int_{B_{H}(1)}\frac{u(\xi\circ\eta)-u(\xi)-[u(\xi_{0}\circ\eta)-u(\xi_{0})]}{|\eta|^{Q}}d\eta\Big|\\
\leq&\int_{B_{H}(\varepsilon)}\frac{|u(\xi\circ\eta)-u(\xi)|+|u(\xi_{0}\circ\eta)-u(\xi_{0})|}{|\eta|^{Q}}d\eta\\
&+\int_{B_{H}(1)\backslash B_{H}(\varepsilon)}\frac{|u(\xi_{0})-u(\xi)|}{|\eta|^{Q}}d\eta+\Big|\int_{B_{H}(1)\backslash B_{H}(\varepsilon)}\frac{u(\xi\circ\eta)-u(\xi_{0}\circ\eta)}{|\eta|^{Q}}d\eta\Big|\\
\leq&2\int_{B_{H}(\varepsilon)}\frac{\omega_{u,\Omega}(|\eta|)}{|\eta|^{Q}}d\eta+\int_{B_{H}(1)\backslash B_{H}(\varepsilon)}\frac{\omega_{u,\Omega}(|\xi_{0}^{-1}\circ\xi|)}{|\eta|^{Q}}d\eta\\
&+\Big|\int_{B_{H}(1)\backslash B_{H}(\varepsilon)}\frac{u(\xi\circ\eta)-u(\xi_{0}\circ\eta)}{|\eta|^{Q}}d\eta\Big|:=\mathrm{I}_{21}+\mathrm{I}_{22}+\mathrm{I}_{23},
\end{align*}
where
\begin{align*}
\mathrm{I}_{21}=&2\int_{B_{H}(\varepsilon)}\frac{\omega_{u,\Omega}(|\eta|)}{|\eta|^{Q}}d\eta=2|\partial B_{H}(1)|\int_{0}^{\varepsilon}\frac{\omega_{u,\Omega}(r)}{r}dr\rightarrow 0,\quad\text{ as }\varepsilon\rightarrow 0,\\
\mathrm{I}_{22}=&\int_{B_{H}(1)\backslash B_{H}(\varepsilon)}\frac{\omega_{u,\Omega}(|\xi_{0}^{-1}\circ\xi|)}{|\eta|^{Q}}d\eta\leq\omega_{u,\Omega}(\varepsilon)\ln\big(\frac{1}{\varepsilon}\big)|\partial B_{H}(1)|\\
\leq&2|\partial B_{H}(1)|\int_{\varepsilon}^{\sqrt{\varepsilon}}\frac{\omega_{u,\Omega}(r)}{r}dr\rightarrow 0,\quad\text{ as }\varepsilon\rightarrow 0,
\end{align*}
and, for a given $\varepsilon$, it follows from Lemma \ref{3LEM-LEB-ESGT} that
\begin{equation*}
\mathrm{I}_{23}=\Big|\int_{B_{H}(1)\backslash B_{H}(\varepsilon)}\frac{u(\xi\circ\eta)-u(\xi_{0}\circ\eta)}{|\eta|^{Q}}d\eta\Big|\rightarrow 0,\quad\text{ as }\xi\rightarrow\xi_{0}.
\end{equation*}
So,
\begin{equation*}
\lim_{\xi\rightarrow\xi_{0}}\sup|\mathcal{J}_{1}(\xi)-\mathcal{J}_{1}(\xi_{0})|\leq\mathrm{I}_{21}+\mathrm{I}_{22}.
\end{equation*}
Because of the arbitrariness of $\varepsilon$, it holds 
\begin{equation*}
\lim_{\xi\rightarrow\xi_{0}}|\mathcal{J}_{1}(\xi)-\mathcal{J}_{1}(\xi_{0})|=0.
\end{equation*}
Hence, $\mathcal{J}_{1}$ is continuous in $\Omega$ due to the arbitrariness of $\xi_{0}\in\Omega$. Substituting the above into \eqref{LLOG-G1-G2}, we complete the proof.\qed

\subsection{Convergence in \texorpdfstring{$L^{p}$}{L\^p}}\label{sssec-convergence}
\begin{proposition}\label{pro-lp-conv}
For any $u\in C_{0}^{\infty}(\mathbb{H}^{n})$ and $1<p\leq\infty$, there hold $\mathcal{L}_{\log}^{H}u\in L^{p}(\mathbb{H}^{n})$ and
\begin{equation*}
\lim_{s\rightarrow 0^{+}}\frac{\mathcal{L}_{s}u-u}{s}=\mathcal{L}_{\log}^{H}u,\quad\text{ in }L^{p}(\mathbb{H}^{n}).
\end{equation*}
\end{proposition}

\begin{proof}
Choosing $R\geq 4$ such that $\mathrm{supp}(u)\subset B_{H}(\frac{R}{4})$, we have
\begin{align}\label{FR-MLS-UU}
&\Big\|\frac{\mathcal{L}_{s}u-u}{s}-\mathcal{L}_{\log}^{H}u\Big\|_{L^{p}(\mathbb{H}^{n})}\nonumber\\
\leq&\Big\|\frac{L_{1}(s,\xi)}{s}-\tilde{L_{1}}(\xi)\Big\|_{L^{p}(B_{H}(\frac{R}{2}))}+\Big\|\frac{L_{2}(s)u-u}{s}-\tilde{L_{2}}u\Big\|_{L^{p}(\mathbb{H}^{n})}\nonumber\\
&+\Big\|\frac{L_{1}(s,\xi)}{s}\Big\|_{L^{p}(B_{H}(\frac{R}{2})^{C})}+\big\|\tilde{L_{1}}(\xi)\big\|_{L^{p}(B_{H}(\frac{R}{2})^{C})}\nonumber\\
:=&\mathrm{I}_{31}+\mathrm{I}_{32}+\mathrm{I}_{33}+\mathrm{I}_{34}.
\end{align}

By the uniform convergence in \eqref{ARS-DNS-UXI} and \eqref{SR0-BRS-1S}, for given $R>0$, it holds
\begin{equation}\label{MI-MII-0S}
\mathrm{I}_{31}\rightarrow 0\quad\text{and}\quad\mathrm{I}_{32}\rightarrow 0,\quad\text{ as }s\rightarrow 0^{+}.
\end{equation}

If $|\xi|\geq\frac{R}{2}$, then $u(\xi)=0$ and
\begin{equation*}
|L_{1}(s,\xi)|\leq C_{Q,s}\int_{\mathbb{H}^{n}}\frac{|u(\xi\circ\eta)|}{|\eta|^{Q+2s}}d\eta=C_{Q,s}\int_{\{\xi\circ\eta\in\mathrm{supp}(u)\}}\frac{|u(\xi\circ\eta)|}{|\eta|^{Q+2s}}d\eta.
\end{equation*}
For any $\eta$ satisfying $\xi\circ\eta\in\mathrm{supp}(u)\subset B_{H}(\frac{R}{4})$, we have $|\xi\circ\eta|\leq\frac{|\xi|}{2}$, and by \eqref{TRIA-INEQ} it yields
\begin{equation*}
|\eta|=|\xi^{-1}\circ\xi\circ\eta|\geq|\xi^{-1}|-|\xi\circ\eta|\geq\frac{|\xi|}{2}\geq\frac{R}{4}\geq 1.
\end{equation*}
Consequently,
\begin{equation*}
|L_{1}(s,\xi)|\leq\frac{2^{Q}C_{Q,s}}{|\xi|^{Q}}\int_{\{\xi\circ\eta\in\mathrm{supp}(u)\}}|u(\xi\circ\eta)|d\eta
\leq\frac{2^{Q}C_{Q,s}\|u\|_{L^{1}(\mathbb{H}^{n})}}{|\xi|^{Q}}.
\end{equation*}
For any $1<p<\infty$, it holds
\begin{equation*}
\|L_{1}(s,\cdot)\|_{L^{p}\big(B_{H}(\frac{R}{2})^{C}\big)}\leq 2^{Q}C_{Q,s}\|u\|_{L^{1}(\mathbb{H}^{n})}\big(\frac{R}{2}\big)^{\frac{Q}{p}-Q}\Big(\frac{|\partial B_{H}(1)|}{Q(p-1)}\Big)^{\frac{1}{p}},
\end{equation*}
and
\begin{equation*}
\|L_{1}(s,\cdot)\|_{L^{\infty}(B_{H}(\frac{R}{2})^{C})}\leq\frac{4^{Q}C_{Q,s}\|u\|_{L^{1}(\mathbb{H}^{n})}}{R^{Q}}.
\end{equation*}
Noting that
\begin{equation*}\label{eq-lim-CQs-CQ}
\lim_{s\rightarrow 0^{+}}\frac{C_{Q,s}}{s}=C_{Q},
\end{equation*}
we have
\begin{equation}\label{ARS-SMP-RNP}
\mathrm{I}_{33}\leq M_{1}R^{\frac{Q}{p}-Q},\quad\forall 1<p\leq\infty,
\end{equation}
where the positive constant $M_{1}=M_{1}(n,p,\|u\|_{L^{1}(\mathbb{H}^{n})},|\partial B_{H}(1)|)$ is independent of $R$ and $s$.

Similar to the above discussion for $\mathrm{I}_{33}$, there exists a positive constant $M_{2}=M_{2}(n,p,\|u\|_{L^{1}(\mathbb{H}^{n})},|\partial B_{H}(1)|)$ such that
\begin{equation}\label{MAIV-LM2-RQP}
\mathrm{I}_{34}\leq M_{2}R^{\frac{Q}{p}-Q},\quad\forall 1<p\leq\infty.
\end{equation}
Substituting \eqref{MI-MII-0S}, \eqref{ARS-SMP-RNP} and \eqref{MAIV-LM2-RQP} into \eqref{FR-MLS-UU}, we complete the proof.
\end{proof}

\begin{proposition}\label{pro-fourier}
For any $u\in C_{0}^{\infty}(\mathbb{H}^{n})$, it holds
\begin{equation*}
\widehat{\mathcal{L}_{\log}^{H}u}=\sum_{k=0}^{\infty}E_{k}^{\lambda}\hat{u}(\lambda)P_{k}(\lambda),
\end{equation*}
where 
\begin{equation*}
E_{k}^{\lambda}=\ln(|\lambda|(2k+n))-\ln\big(\frac{2k+n}{2}\big)+\psi\Big(k+\frac{n+1}{2}\Big).
\end{equation*}
\end{proposition}

\begin{proof}
By Proposition \ref{pro-lp-conv}, it holds
\begin{equation*}
\lim_{s\to 0^{+}}\int_{\mathbb{H}^{n}}\Big|\frac{\mathcal{L}_{s}u-u}s-\mathcal{L}_{\log}^{H}u\Big|^{2}d\xi=0,
\end{equation*}
which is equivalent to
\begin{equation*}
\lim_{s\to 0^{+}}\frac{1}{(2\pi)^{n+1}}\int_{-\infty}^{+\infty}\Big\| \frac{\widehat{\mathcal{L}_{s}u}-\hat{u}}{s}-\widehat{\mathcal{L}_{\log}^{H}u}\Big\|_{\mathrm{HS}}^{2}|\lambda|^{n}d\lambda=0,
\end{equation*}
where we have used \eqref{eq-fxi-2dxi}. So, as $s\to 0^{+}$, it is sufficient to show
\begin{equation}\label{eq-Lsu-us}
\Big\|\frac{\widehat{\mathcal{L}_{s}u}-\hat{u}}{s}-\sum_{k=0}^{\infty}E_{k}^{\lambda}\hat{u}(\lambda)P_{k}(\lambda)\Big\|_{\mathrm{HS}}^{2}\to 0.
\end{equation}

It follows from \eqref{eq-Ls-four} that
\begin{equation*}
\frac{\widehat{\mathcal{L}_{s}u}-\hat{u}}{s}=\sum_{k=0}^{\infty}\frac{1}{s}\Big[(2|\lambda|)^{s}\frac{\Gamma(\frac{2k+n}{2}+\frac{1+s}{2})}{\Gamma(\frac{2k+n}{2}+\frac{1-s}{2})}-1\Big]\hat{u}P_{k}(\lambda),
\end{equation*}
and
\begin{align*}
&\lim_{s\to 0^{+}}\frac{1}{s}\Big[(2|\lambda|)^{s}\frac{\Gamma(\frac{2k+n}{2}+\frac{1+s}{2})}{\Gamma(\frac{2k+n}{2}+\frac{1-s}{2})}-1\Big]\\
=&\frac{d}{ds}\Big[(2|\lambda|)^{s}\frac{\Gamma(\frac{2k+n}{2}+\frac{1+s}{2})}{\Gamma(\frac{2k+n}{2}+\frac{1-s}{2})}\Big]\Big|_{s=0}\\
=&\ln(|\lambda|(2k+n))-\ln\big(\frac{2k+n}{2}\big)+\psi\Big(k+\frac{n+1}{2}\Big):=E_{k}^{\lambda},
\end{align*}
we obtain \eqref{eq-Lsu-us}.
\end{proof}

\subsection{A variational framework}\label{subsec-variat}
If $u\in C_{0}^{\infty}(\mathbb{H}^{n})$, then $u$ is uniformly Dini continuous on $\mathbb{H}^{n}$ and $u\in L_{0}^{1}(\mathbb{H}^{n})$, which implies from Proposition \ref{3pro-dini} that $\mathcal{L}_{\log}^{H}u\in C(\mathbb{H}^{n}) \subset\mathcal{D}'(\mathbb{H}^{n})$. So, for any $u,v\in C_{0}^{\infty}(\Omega)$, we have
\begin{align}\label{quadratic-form-Hlog}
\langle\mathcal{L}_{\log}^{H}u,v\rangle=&\frac{C_{Q}}{2}\iint_{\substack{\mathbb{H}^{n}\times\mathbb{H}^{n}\\
|\eta^{-1}\circ\xi|\leq 1}}\frac{(u(\xi)-u(\eta))(v(\xi)-v(\eta))}{|\eta^{-1}\circ\xi|^{Q}}d\eta d\xi \nonumber\\
&-C_{Q}\iint_{\substack{\mathbb{H}^{n}\times\mathbb{H}^{n}\\|\eta^{-1}\circ\xi|\geq 1}}\frac{v(\xi)u(\eta)}{|\eta^{-1}\circ\xi|^{Q}}d\eta d\xi+\Psi_{Q}\int_{\mathbb{H}^{n}}v(\xi)u(\xi)d\xi.
\end{align}
Recall
\begin{equation*}
\mathscr{Q}(u,v)= \frac{C_{Q}}{2}\iint_{\substack{\mathbb{H}^{n}\times\mathbb{H}^{n}\\ |\eta^{-1}\circ\xi|\leq 1}}\frac{(u(\xi)-u(\eta))(v(\xi)-v(\eta))}{|\eta^{-1}\circ\xi|^{Q}}d\eta d\xi.
\end{equation*}
Obviously, $\mathscr{Q}(|u|,|u|)\leq \mathscr{Q}(u,u)$. 
By the logarithmic Hardy inequality \eqref{eq-log-hardy-ineq},
\begin{align}\label{eq-cross-term}
&C_{Q}\iint_{\substack{\mathbb{H}^{n}\times\mathbb{H}^{n}\\|\eta^{-1}\circ\xi|\geq 1}}\frac{|u(\xi)||u(\eta)|}{|\eta^{-1}\circ\xi|^{Q}}d\eta d\xi\nonumber\\
=&\mathscr{Q}(|u|,|u|)-\langle\mathcal{L}_{\log}^{H}|u|,|u|\rangle +\Psi_{Q}\int_{\mathbb{H}^{n}}|u(\xi)|^{2}d\xi\nonumber\\
\leq&\mathscr{Q}(u,u)+\int_{\mathbb{H}^{n}}|u(\xi)|^{2}\ln\Big(\big(1+\frac{1}{4}|z|^{2}\big)^{2}+t^{2}\Big)d\xi\nonumber\\
&-\Big(\ln(4)+2\psi\big(\frac{n+1}{2}\big)\Big)\int_{\mathbb{H}^{n}}|u(\xi)|^{2}d\xi+\Psi_{Q}\int_{\mathbb{H}^{n}}|u(\xi)|^{2}d\xi\nonumber\\
\leq&K_{1}\big(\mathscr{Q}(u,u)+\int_{\mathbb{H}^{n}} |u(\xi)|^{2}\ln\Big(e+\big(1+\frac{1}{4}|z|^{2}\big)^{2}+t^{2}\Big)d\xi\big),
\end{align}
where $K_{1}=\Psi_{Q}+\ln(4)+2\psi(\frac{n+1}{2})+1$.

Introduce the inner product
\begin{equation*} 
\mathscr{Q}_{H}(u,v):=\mathscr{Q}(u,v)+\int_{\mathbb{H}^{n}} u(\xi)v(\xi)\ln\Big(e+\big(1+\frac{1}{4}|z|^{2}\big)^{2}+t^{2}\Big)d\xi,
\end{equation*}
which induces the norm
\begin{equation*}
\|u\|_{\log}=\big(\mathscr{Q}(u,u)+\int_{\mathbb{H}^{n}}|u(\xi)|^{2}\ln\Big(e+\big(1+\frac{1}{4}|z|^{2}\big)^{2}+t^{2}\Big)d\xi\big)^{\frac{1}{2}}.
\end{equation*}
Define
\begin{equation*}
H_{\log}(\mathbb{H}^{n})=\{u\in L^{2}(\mathbb{H}^{n}): \|u\|_{\log}<+\infty\}.
\end{equation*}
Using standard approximation arguments, we can prove that 
\begin{equation*}
H_{\log}(\mathbb{H}^{n})=\overline{C_{0}^{\infty}(\mathbb{H}^{n})}^{\|\cdot\|_{\log}},
\end{equation*}
which presents the proof to Appendix \ref{sec-density-sphere} for self-containment.

Combining \eqref{quadratic-form-Hlog} and \eqref{eq-cross-term}, there exists a constant $C>0$ such that
\begin{equation*}
\big|\langle\mathcal{L}_{\log}^{H}u,v\rangle\big|\leq C\|u\|_{\log}\|v\|_{\log}.
\end{equation*}
So, $\mathcal{L}_{\log}^{H}$ is well defined in $H_{\log}(\mathbb{H}^{n})$. Furthermore, we claim that $\varphi_{s}\in H_{\log}(\mathbb{H}^{n})$ holds for sufficiently small $s$. The detailed proof will be presented in Lemma \ref{lem-varphi-s-Hlog} for conciseness.

\section{The logarithmic Sobolev inequality}\label{sec-log-Sobolev-Hn}
In this section, we differentiate the fractional Sobolev inequality \eqref{eq-HLS-Ls-1} at the endpoint $s=0$ to obtain the following logarithmic Sobolev inequality. Then, we prove sharpness and discuss its extremal functions.

\begin{proposition}[Logarithmic Sobolev inequality]\label{Pro-Log-Sobo-ineq}
For any $f\in H_{\log}(\mathbb{H}^{n})$, it holds
\begin{equation}\label{eq-Log-Sobolev-ineq}
\langle\mathcal{L}_{\log}^{H}f,f\rangle\geq\frac{1}{n+1}\int_{\mathbb{H}^{n}}|f|^{2}\ln\Big(\frac{|f|^{2}}{\|f\|_{L^{2}(\mathbb{H}^{n})}^{2}}\Big)d\xi+B_{n}\|f\|_{L^{2}(\mathbb{H}^{n})}^{2}, 
\end{equation}
where
\begin{equation*}\label{eq-Bn-def}
B_{n}=2\psi\big(\frac{n+1}{2}\big)+\frac{1}{n+1}\ln\omega_{2n+1}+(\ln(2))\frac{2n+1}{n+1}.
\end{equation*}
\end{proposition}

\begin{proof}
Since $C_{0}^{\infty}(\mathbb{H}^{n})$ is dense in $H_{\log}(\mathbb{H}^{n})$, it is sufficient to prove that \eqref{eq-Log-Sobolev-ineq} holds for any $f\in C_{0}^{\infty}(\mathbb{H}^{n})$.

For any $f\in C_{0}^{\infty}(\mathbb{H}^{n})$ and $s\in(0,1)$, define
\begin{equation*}
F(s,f)=\langle\mathcal{L}_{s}f,f\rangle-\mathcal{S}_{s,n}\Big(\int_{\mathbb{H}^{n}}|f(\xi)|^{\frac{2(n+1)}{n+1-s}}d\xi\Big)^{\frac{n+1-s}{n+1}}.
\end{equation*}
From \eqref{eq-HLS-Ls-1} we know $F(s,f)\geq 0$, and from Lemma \ref{3LEM-LIM-S1} we have
\begin{equation*}
\lim_{s\to 0^{+}}F(s,f)=\int_{\mathbb{H}^{n}}|f|^{2}d\xi-\int_{\mathbb{H}^{n}}|f|^{2}d\xi=0\triangleq F(0,f).
\end{equation*}
So,
\begin{equation}\label{eq-Lim-Fsf}
0\leq\lim_{s\to 0^{+}}\frac{F(s,f)-F(0,f)}{s}\triangleq\mathrm{I}_{41}-\mathrm{I}_{42}-\mathrm{I}_{43},
\end{equation}
where
\begin{align*}
&\mathrm{I}_{41}=\lim_{s\to 0^{+}}\int_{\mathbb{H}^{n}}\frac{\mathcal{L}_{s}f-f}{s}\cdot fd\xi,\\
&\mathrm{I}_{42}=\lim_{s\to 0^{+}}\frac{\mathcal{S}_{s,n}-1}{s}\Big(\int_{\mathbb{H}^{n}}|f(\xi)|^{\frac{2(n+1)}{n+1-s}}d\xi\Big)^{\frac{n+1-s}{n+1}},\\
&\mathrm{I}_{43}=\lim_{s\to 0^{+}}\mathcal{S}_{s,n}\frac{1}{s}\Big[\Big(\int_{\mathbb{H}^{n}}|f(\xi)|^{\frac{2(n+1)}{n+1-s}}d\xi\Big)^{\frac{n+1-s}{n+1}}-\int_{\mathbb{H}^{n}}|f|^{2} d\xi\Big]. 
\end{align*}

By Proposition \ref{pro-lp-conv} and the H\"older inequality, it yields
\begin{equation}\label{eq-Fsf-lim-I41}
\mathrm{I}_{41}=\int_{\mathbb{H}^{n}}f\mathcal{L}_{\log}^{H}fd\xi.
\end{equation}
Since
\begin{equation}\label{eq-Bn}
\frac{d}{ds}\Big|_{s=0}\mathcal{S}_{s,n}=2\psi\big(\frac{n+1}{2}\big)+\frac{1}{n+1}\ln\omega_{2n+1}+(\ln(2))\frac{2n+1}{n+1}:=B_{n},
\end{equation}
and $f\in C_{0}^{\infty}(\mathbb{H}^{n})$, we have
\begin{equation}\label{eq-Fsf-lim-I42}
\mathrm{I}_{42}=B_{n}\int_{\mathbb{H}^{n}}|f|^{2}d\xi
\end{equation}
and
\begin{equation}\label{eq-Fsf-lim-I43}
\mathrm{I}_{43}=\frac{2}{n+1}\int_{\mathbb{H}^{n}}|f(\xi)|^{2}\ln(|f(\xi)|)d\xi-\frac{1}{n+1}\int_{\mathbb{H}^{n}}|f(\xi)|^{2}d\xi\ln\Big(\int_{\mathbb{H}^{n}}|f(\xi)|^{2}d\xi\Big).
\end{equation}
Substituting \eqref{eq-Fsf-lim-I41}, \eqref{eq-Bn}, \eqref{eq-Fsf-lim-I42} and \eqref{eq-Fsf-lim-I43} into \eqref{eq-Lim-Fsf}, we complete the proof.
\end{proof}

\begin{remark}
For the term 
\begin{equation*}
\int_{\mathbb{H}^{n}}|f|^{2}\ln\Big(\frac{|f|^{2}}{\|f\|_{L^{2}(\mathbb{H}^{n})}^{2}}\Big)d\xi=\int_{\mathbb{H}^{n}}|f|^{2}\ln(|f|^{2})d\xi-\int_{\mathbb{H}^{n}}|f|^{2}d\xi\cdot\ln(\|f\|_{L^{2}(\mathbb{H}^{n})}^{2}), 
\end{equation*}
we give some explanations. If $f(\xi_{0})=0$ for some $\xi_{0}\in\mathbb{H}^{n}$, take $|f|^{2} \ln(|f|^{2})\big|_{\xi=\xi_{0}}=0$ in the sense $\displaystyle\lim_{x\to 0} x^{2}\ln(x^{2})=0$. Similarly, we let
\begin{equation*}
\int_{\mathbb{H}^{n}}|f|^{2}d\xi\cdot\ln(\|f\|_{L^{2}(\mathbb{H}^{n})}^{2})=0
\end{equation*}
if $\|f\|_{L^{2}(\mathbb{H}^{n})}^{2}=0$.
\end{remark}

\subsection{Sharp logarithmic Sobolev inequality}
\begin{theorem}\label{thm-extremal-log-sobo}
The functions $\varphi_{\lambda,\eta}(\xi)$ with $\lambda>0$ and $\eta\in\mathbb{H}^{n}$ form a family of extremal functions of \eqref{eq-Log-Sobolev-ineq}. In other words, $\varphi_{\lambda,\eta}(\xi)$ satisfy the following identity
\begin{equation}\label{eq-extremal-log-sobolev}
\langle\mathcal{L}_{\log}^{H}f,f\rangle=\frac{1}{n+1}\int_{\mathbb{H}^{n}}|f|^{2}\ln\Big(\frac{|f|^{2}}{\|f\|_{L^{2}(\mathbb{H}^{n})}^{2}}\Big)d\xi+B_{n}\|f\|_{L^{2}(\mathbb{H}^{n})}^{2}.
\end{equation}
Moreover, $\frac{1}{n+1}$ and $B_{n}$ are best constants.
\end{theorem}

The proof of Theorem \ref{thm-extremal-log-sobo} is completed by the following two propositions.

\begin{proposition}\label{pro-sharp-log-sobo}
Under the transformation $f(\xi)\mapsto\lambda^{\frac{Q}{2}}f(\delta_{\lambda}(\eta^{-1}\circ\xi))$, inequality \eqref{eq-Log-Sobolev-ineq} is invariant.
\end{proposition}

\begin{proof} 
As in the proof of Proposition \ref{Pro-Log-Sobo-ineq}, it is sufficient to discuss for $f\in C_{0}^{\infty}(\mathbb{H}^{n})$. For any $\lambda>0$ and $\eta\in\mathbb{H}^{n}$, define
\begin{equation}\label{eq-trans-fun}
f_{\lambda,\eta}(\xi):=\lambda^{\frac{Q}{2}}f\big(\delta_{\lambda}(\eta^{-1}\circ\xi)\big),\quad\xi\in\mathbb{H}^{n}.
\end{equation}
For simplicity, we write $f_{\lambda,\eta}(\xi)$ as $f_{\lambda}(\xi)$ when $\eta=0$. Let $\zeta=\delta_{\lambda}(\eta^{-1}\circ\xi)$. Then
\begin{equation}\label{eq-L2-inva}
\|f_{\lambda,\eta}\|_{L^{2}(\mathbb{H}^{n})}^{2}
=\int_{\mathbb{H}^{n}}\lambda^{Q}\big|f\big(\delta_{\lambda}(\eta^{-1}\circ\xi)\big)\big|^{2}d\xi
=\int_{\mathbb{H}^{n}}|f(\zeta)|^{2}d\zeta=\|f\|_{L^{2}(\mathbb{H}^{n})}^{2}
\end{equation}
and
\begin{align}\label{eq-entr-final-trans}
&\frac{1}{n+1}\int_{\mathbb{H}^{n}}|f_{\lambda,\eta}(\xi)|^{2}
\ln\Big(\frac{|f_{\lambda,\eta}(\xi)|^{2}}{\|f_{\lambda,\eta}\|_{L^{2}(\mathbb{H}^{n})}^{2}}\Big)d\xi\nonumber\\
=&\frac{1}{n+1}\int_{\mathbb{H}^{n}}\lambda^{Q}\big|f\big(\delta_{\lambda}(\eta^{-1}\circ\xi)\big)\big|^{2}
\ln\Big(\frac{\lambda^{Q}\big|f\big(\delta_{\lambda}(\eta^{-1}\circ\xi)\big)\big|^{2}}{\|f\|_{L^{2}(\mathbb{H}^{n})}^{2}}\Big)d\xi
\nonumber\\
=&\frac{1}{n+1}\int_{\mathbb{H}^{n}}|f(\zeta)|^{2}
\ln\Big(\frac{\lambda^{Q}|f(\zeta)|^{2}}{\|f\|_{L^{2}(\mathbb{H}^{n})}^{2}}\Big)d\zeta\nonumber\\
=&\frac{1}{n+1}\int_{\mathbb{H}^{n}}|f(\zeta)|^{2}
\ln\Big(\frac{|f(\zeta)|^{2}}{\|f\|_{L^{2}(\mathbb{H}^{n})}^{2}}\Big)d\zeta+2\ln(\lambda)\|f\|_{L^{2}(\mathbb{H}^{n})}^{2}.
\end{align}

For the left-hand side of \eqref{eq-Log-Sobolev-ineq}, we first \textbf{claim} that, for $0<s<1$,
\begin{equation}\label{eq-frac-scal}
\mathcal{L}_{s}f_{\lambda,\eta}(\xi)=\lambda^{\frac{Q}{2}+2s}\big(\mathcal{L}_{s}f\big)
\big(\delta_{\lambda}(\eta^{-1}\circ\xi)\big).
\end{equation}
Indeed, by the singular integral representation of $\mathcal{L}_{s}$ and \eqref{eq-trans-fun}, we have
\begin{align}\label{eq-Ls-flambda-first}
\mathcal{L}_{s}f_{\lambda,\eta}(\xi)
=&C_{Q,s}\int_{\mathbb{H}^{n}}\frac{f_{\lambda,\eta}(\xi)-f_{\lambda,\eta}(\xi_{1})}{|\xi_{1}^{-1}\circ\xi|^{Q+2s}}d\xi_{1}\nonumber\\
=&C_{Q,s}\lambda^{\frac{Q}{2}}\int_{\mathbb{H}^{n}}\frac{f\big(\delta_{\lambda}(\eta^{-1}\circ\xi)\big)
-f\big(\delta_{\lambda}(\eta^{-1}\circ\xi_{1})\big)}{|\xi_{1}^{-1}\circ\xi|^{Q+2s}}d\xi_{1}.
\end{align}
Set $\zeta_{1}=\delta_{\lambda}(\eta^{-1}\circ\xi_{1})$. Since $\delta_{\lambda}$ is a group automorphism, one has
\begin{align*}
\zeta_{1}^{-1}\circ\zeta
=&\big[\delta_{\lambda}(\eta^{-1}\circ\xi_{1})\big]^{-1}\circ\delta_{\lambda}(\eta^{-1}\circ\xi)=\delta_{\lambda}\big((\eta^{-1}\circ\xi_{1})^{-1}\circ(\eta^{-1}\circ\xi)\big)\\
=&\delta_{\lambda}\big((\xi_{1}^{-1}\circ\eta)\circ(\eta^{-1}\circ\xi)\big)=\delta_{\lambda}\big(\xi_{1}^{-1}\circ\xi\big).
\end{align*}
By the homogeneity of the norm, $|\delta_{\lambda}(\xi)|=\lambda|\xi|$ for $\xi\in\mathbb{H}^{n}$, and therefore
\begin{equation*}
|\zeta_{1}^{-1}\circ\zeta|=\lambda|\xi_{1}^{-1}\circ\xi|.
\end{equation*}
Substituting into \eqref{eq-Ls-flambda-first}, we obtain
\begin{align*}
\mathcal{L}_{s}f_{\lambda,\eta}(\xi)
=&C_{Q,s}\lambda^{\frac{Q}{2}}\int_{\mathbb{H}^{n}}\big[f(\zeta)-f(\zeta_{1})\big]\lambda^{Q+2s}\frac{1}{|\zeta_{1}^{-1}\circ\zeta|^{Q+2s}}\lambda^{-Q}d\zeta_{1}\\
=&\lambda^{\frac{Q}{2}+2s}C_{Q,s}\int_{\mathbb{H}^{n}}\frac{f(\zeta)-f(\zeta_{1})}{|\zeta_{1}^{-1}\circ\zeta|^{Q+2s}}d\zeta_{1}\\
=&\lambda^{\frac{Q}{2}+2s}(\mathcal{L}_{s}f)(\zeta)\\
=&\lambda^{\frac{Q}{2}+2s}(\mathcal{L}_{s}f)(\delta_{\lambda}(\eta^{-1}\circ\xi)).
\end{align*}
This proves \eqref{eq-frac-scal}.

Differentiating \eqref{eq-frac-scal} at $s=0$, and using
$\mathcal{L}_{0}f=f$, we obtain
\begin{align}\label{eq-log-Laplacian-scaling}
\mathcal{L}_{\log}^{H}f_{\lambda,\eta}(\xi)
=&\frac{d}{ds}\Big|_{s=0}\mathcal{L}_{s}f_{\lambda,\eta}(\xi)\nonumber\\
=&\frac{d}{ds}\Big|_{s=0}\big[\lambda^{\frac{Q}{2}+2s}(\mathcal{L}_{s}f)\big(\delta_{\lambda}(\eta^{-1}\circ\xi)\big)\big]\nonumber\\
=&\lambda^{\frac{Q}{2}}\big[\big(\mathcal{L}_{\log}^{H}f\big)\big(\delta_{\lambda}(\eta^{-1}\circ\xi)\big)+2\ln(\lambda) f\big(\delta_{\lambda}(\eta^{-1}\circ\xi)\big)\big].
\end{align}
It follows from \eqref{eq-log-Laplacian-scaling} and the change of variables $\zeta=\delta_{\lambda}(\eta^{-1}\circ\xi)$ that
\begin{align}\label{eq-ene-trans}
\langle\mathcal{L}_{\log}^{H}f_{\lambda,\eta},f_{\lambda,\eta}\rangle
=&\int_{\mathbb{H}^{n}}\mathcal{L}_{\log}^{H}f_{\lambda,\eta}(\xi)\overline{f_{\lambda,\eta}(\xi)}d\xi\nonumber\\
=&\int_{\mathbb{H}^{n}}\big[\mathcal{L}_{\log}^{H}f(\zeta)+2\ln(\lambda) f(\zeta)\big]\overline{f(\zeta)}d\zeta\nonumber\\
=&\langle\mathcal{L}_{\log}^{H}f,f\rangle+2\ln(\lambda) \|f\|_{L^{2}(\mathbb{H}^{n})}^{2}.
\end{align}

Combining \eqref{eq-L2-inva}, \eqref{eq-entr-final-trans} and \eqref{eq-ene-trans}, we get
\begin{equation*}
\langle\mathcal{L}_{\log}^{H}f_{\lambda,\eta},f_{\lambda,\eta}\rangle
\geq\frac{1}{n+1}\int_{\mathbb{H}^{n}}|f_{\lambda,\eta}|^{2}
\ln\Big(\frac{|f_{\lambda,\eta}|^{2}}{\|f_{\lambda,\eta}\|_{L^{2}(\mathbb{H}^{n})}^{2}}\Big)d\xi+B_{n}\|f_{\lambda,\eta}\|_{L^{2}(\mathbb{H}^{n})}^{2}.
\end{equation*}
Hence, \eqref{eq-Log-Sobolev-ineq} is invariant under the transformation \eqref{eq-trans-fun}.
\end{proof}

\begin{proposition}\label{pro-sharp-log-sobo-extre}
$\varphi_{0}(\xi)$ is an extremal function of \eqref{eq-Log-Sobolev-ineq}.
\end{proposition}

To prove Proposition \ref{pro-sharp-log-sobo-extre}, we will first compute the following limit 
\begin{align}\label{eq-left-right}
&\lim_{s\to 0^{+}}\frac{\langle\mathcal{L}_{s}\varphi_{s},\varphi_{s}\rangle-\langle\varphi_{0},\varphi_{0}\rangle}{s}\nonumber\\
=&\lim_{s\to 0^{+}}\frac{\mathcal{S}_{s,n}\Big(\int_{\mathbb{H}^{n}} |\varphi_{s}(\xi)|^{\frac{2(n+1)}{n+1-s}}d\xi\Big)^{\frac{n+1-s}{n+1}}-\int_{\mathbb{H}^{n}}\varphi_{0}^{2}d\xi}{s}
\end{align}
and verify
\begin{equation}\label{eq-extremal-log-sobo-ineq}
\langle\mathcal{L}_{\log}^{H}\varphi_{0},\varphi_{0}\rangle=\frac{1}{n+1}\int_{\mathbb{H}^{n}}|\varphi_{0}|^{2}\ln\Big(\frac{|\varphi_{0}|^{2}}{\|\varphi_{0}\|_{L^{2}(\mathbb{H}^{n})}^{2}}\Big)d\xi+B_{n}\|\varphi_{0}\|_{L^{2}(\mathbb{H}^{n})}^{2},
\end{equation} 
where
\begin{equation*}
\langle\mathcal{L}_{s}\varphi_{s},\varphi_{s}\rangle=\mathcal{S}_{s,n}\Big(\int_{\mathbb{H}^{n}}|\varphi_{s}(\xi)|^{\frac{2(n+1)}{n+1-s}}d\xi\Big)^{\frac{n+1-s}{n+1}}
\end{equation*}
with $\mathcal{S}_{s,n}=2^{\frac{2n+1}{n+1}s}\frac{\Gamma^{2}(\frac{n+1+s}{2})}{\Gamma^{2}(\frac{n+1-s}{2})}\omega_{2n+1}^{\frac{s}{n+1}}$ (see \eqref{eq-HLS-Ls-1}), and $\varphi_{s}(z,t)$ is given in \eqref{eq-extremal-HLS}.

For the right-hand side of \eqref{eq-left-right}, as $s\to 0^{+}$,
\begin{align}\label{eq-varphi-Bn}
&\frac{1}{s}\Big[\mathcal{S}_{s,n}\Big(\int_{\mathbb{H}^{n}} |\varphi_{s}(\xi)|^{\frac{2(n+1)}{n+1-s}}d\xi\Big)^{\frac{n+1-s}{n+1}}-\int_{\mathbb{H}^{n}}\varphi_{0}^{2}d\xi\Big]\nonumber\\
=&\frac{1}{s}\Big[\mathcal{S}_{s,n}\Big(\int_{\mathbb{H}^{n}}\varphi_{0}^{2}(\xi) d\xi\Big)^{\frac{n+1-s}{n+1}}-\int_{\mathbb{H}^{n}}\varphi_{0}^{2}d\xi\Big]\nonumber\\
\to& B_{n}\|\varphi_{0}\|_{L^{2}(\mathbb{H}^{n})}^{2}-\frac{1}{n+1}\int_{\mathbb{H}^{n}} |\varphi_{0}(\xi)|^{2}d\xi\cdot\ln\big(\|\varphi_{0}\|_{L^{2}(\mathbb{H}^{n})}^{2}\big).
\end{align}
Since 
\begin{equation*}
\varphi_{s}(\xi)-\varphi_{0}(\xi)=\int_{0}^{1}\frac{\partial}{\partial\tau}\varphi_{s\tau}(\xi)d\tau 
=-\frac{s}{Q}\int_{0}^{1}\varphi_{s\tau}(\xi)\ln[\varphi_{0}^{2}(\xi)]d\tau:=s\dot{\varphi}_{s}(\xi) 
\end{equation*}
with
\begin{equation*}
\dot{\varphi}_{s}(\xi)=-\frac{1}{Q}\int_{0}^{1}\varphi_{s\tau}(\xi)\ln[\varphi_{0}^{2}(\xi)]d\tau,
\end{equation*}
we have
\begin{align}\label{eq-logsob-vars-var0}
&\frac{\langle\mathcal{L}_{s}\varphi_{s},\varphi_{s}\rangle-\langle\varphi_{0},\varphi_{0}\rangle}{s}\nonumber\\
=&\frac{\langle\mathcal{L}_{s}(\varphi_{0}+s\dot{\varphi}_{s}),\varphi_{0}+s\dot{\varphi}_{s}\rangle-\langle\varphi_{0},\varphi_{0}\rangle}{s}\nonumber\\
=&\Big\langle\frac{\mathcal{L}_{s}\varphi_{0}-\varphi_{0}}{s},\varphi_{0}\Big\rangle+\langle\mathcal{L}_{s}\dot{\varphi_{s}},\varphi_{0}\rangle+\langle\mathcal{L}_{s}\varphi_{0},\dot{\varphi_{s}}\rangle+s\langle\mathcal{L}_{s}\dot{\varphi}_{s},\dot{\varphi}_{s}\rangle\nonumber\\
=&\Big\langle\frac{\mathcal{L}_{s}\varphi_{0}-\varphi_{0}}{s},\varphi_{0}\Big\rangle+2\langle \mathcal{L}_{s}\varphi_{0},\dot{\varphi_{s}}\rangle+s\langle\mathcal{L}_{s}\dot{\varphi}_{s},\dot{\varphi}_{s}\rangle.
\end{align}
Noting that the functions of $\varphi_{0}(\xi)$ and $\dot{\varphi}_{s}(\xi)$ are not compactly supported, we cannot apply the result of Theorem \ref{thm-log-subla} and will discuss the left-hand side of \eqref{eq-left-right} through proving the following results
\begin{align*}
(i)\quad &\frac{\mathcal{L}_{s}\varphi_{0}-\varphi_{0}}{s}\to\mathcal{L}_{\log}^{H}\varphi_{0}, \quad\text{strongly in }L^{2}(\mathbb{H}^{n});\\
(ii)\quad &\mathcal{L}_{s}\varphi_{0}\to\varphi_{0},\quad\text{strongly in }L^{2}(\mathbb{H}^{n});\\
(iii)\quad &\dot{\varphi_{s}}\to-\frac{1}{Q}\varphi_{0}(\xi)\ln[\varphi_{0}^{2}(\xi)],\quad\text{strongly in }L^{2}(\mathbb{H}^{n});\\
(iv)\quad &\langle\mathcal{L}_{s}\dot{\varphi}_{s},\dot{\varphi}_{s}\rangle~\text{ is uniformly bounded with respect to }s.
\end{align*}
We will finish the proof of Proposition \ref{pro-sharp-log-sobo-extre} through the following three lemmas. 

\begin{lemma}\label{lem-sharp-logsobo1}
$\frac{\mathcal{L}_{s}\varphi_{0}-\varphi_{0}}{s}\to\mathcal{L}_{\log}^{H}\varphi_{0}$ and $\mathcal{L}_{s}\varphi_{0}\to\varphi_{0}$ strongly in $L^{2}(\mathbb{H}^{n})$.
\end{lemma}

\begin{proof}
Obviously, the latter follows from the former. So, we need only prove
\begin{equation*}
\frac{\mathcal{L}_{s}\varphi_{0}-\varphi_{0}}{s}\to\mathcal{L}_{\log}^{H}\varphi_{0}\quad\text{strongly in }L^{2}(\mathbb{H}^{n}).
\end{equation*}

For $s\geq 0$, define
\begin{equation*}
J_{s}u(\xi)=\int_{B_{H}(\xi,1)}\frac{u(\xi)-u(\eta)}{|\eta^{-1}\circ\xi|^{Q+2s}}d\eta,\quad K_{s}u(\xi)=\int_{\mathbb{H}^{n}\setminus B_{H}(\xi,1)}\frac{u(\eta)}{|\eta^{-1}\circ\xi|^{Q+2s}}d\eta.
\end{equation*}
Write
\begin{equation*}
\frac{\mathcal{L}_{s}\varphi_{0}-\varphi_{0}}{s}=a_{s}\big(J_{s}\varphi_{0}-K_{s}\varphi_{0}\big)+b_{s}\varphi_{0},
\end{equation*}
where
\begin{equation*}
a_{s}:=\frac{C_{Q,s}}s,\quad b_{s}:=\frac{1}{s}\Big(C_{Q,s}\int_{\mathbb{H}^{n}\setminus B_{H}(\xi,1)}\frac{d\eta}{|\eta^{-1}\circ\xi|^{Q+2s}}-1\Big).
\end{equation*}
Recalling
\begin{equation*}
\mathcal{L}_{\log}^{H}\varphi_{0}=C_{Q}(J_{0}\varphi_{0}-K_{0}\varphi_{0})+\Psi_{Q}\varphi_{0},
\end{equation*}
we have
\begin{align*}
&\Big\|\frac{\mathcal{L}_{s}\varphi_{0}-\varphi_{0}}{s}-\mathcal{L}_{\log}^{H}\varphi_{0}\Big\|_{L^{2}(\mathbb{H}^{n})}\\
\leq&|b_{s}-\Psi_{Q}|\big\|\varphi_{0}\big\|_{L^{2}(\mathbb{H}^{n})}+|a_{s}-C_{Q}|\big\|J_{s}\varphi_{0}\big\|_{L^{2}(\mathbb{H}^{n})}+a_{s}\big\|J_{s}\varphi_{0}-J_{0}\varphi_{0}\big\|_{L^{2}(\mathbb{H}^{n})}\\
&+|a_{s}-C_{Q}|\big\|K_{s}\varphi_{0}\big\|_{L^{2}(\mathbb{H}^{n})}+a_{s}\big\|K_{s}\varphi_{0}-K_{0}\varphi_{0}\big\|_{L^{2}(\mathbb{H}^{n})}.
\end{align*}
We will discuss by the following cases.
 
(1). By \eqref{SR0-BRS-1S}, it holds that $\displaystyle\lim_{s\to 0^{+}}b_{s}=\Psi_{Q}$ and 
\begin{equation*}
\lim_{s\to 0^{+}}|b_{s}-\Psi_{Q}|\big\|\varphi_{0}\big\|_{L^{2}(\mathbb{H}^{n})}=0.
\end{equation*}

(2). Since $\displaystyle\lim_{s\to 0^{+}}a_{s}=C_{Q}$ and
\begin{align*}
\big\|J_{s}\varphi_{0}\big\|_{L^{2}(\mathbb{H}^{n})}=&\Big(\int_{\mathbb{H}^{n}}\Big|\int_{B_{H}(\xi,1)}\frac{\varphi_{0}(\xi)-\varphi_{0}(\eta)}{|\eta^{-1}\circ\xi|^{Q+2s}}d\eta\Big|^{2} d\xi\Big)^{\frac{1}{2}}\\
=&\Big(\int_{\mathbb{H}^{n}}\Big|\int_{|\zeta|<1}\frac{\varphi_{0}(\xi)-\varphi_{0}(\xi\circ\zeta^{-1})}{|\zeta|^{Q+2s}}d\zeta\Big|^{2} d\xi\Big)^{\frac{1}{2}}\\
\leq&\int_{|\zeta|<1}\Big(\int_{\mathbb{H}^{n}}\Big|\frac{\varphi_{0}(\xi)-\varphi_{0}(\xi\circ\zeta^{-1})}{|\zeta|^{Q+2s}}\Big|^{2}d\xi\Big)^{\frac{1}{2}}d\zeta\\
\leq&C\|\nabla_{H}\varphi_{0}\|_{L^{2}(\mathbb{H}^{n})}\int_{|\zeta|<1}\frac{|\zeta|}{|\zeta|^{Q+2s}}d\zeta\\
=&C\|\nabla_{H}\varphi_{0}\|_{L^{2}(\mathbb{H}^{n})}\cdot|\partial B_{H}(1)|\frac{1}{1-2s}
\end{align*}
is uniformly bounded for $0<s<\frac{1}{4}$, we arrive at
\begin{equation*}
\lim_{s\to 0^{+}}|a_{s}-C_{Q}|\big\|J_{s}\varphi_{0}\big\|_{L^{2}(\mathbb{H}^{n})}=0.
\end{equation*}

(3). By Minkowski inequality, we have
\begin{align*}
\|J_{s}\varphi_{0}-J_{0}\varphi_{0}\|_{L^{2}(\mathbb{H}^{n})}\leq&\int_{|\zeta|<1}\frac{\|\varphi_{0}(\xi)-\varphi_{0}(\xi\circ\zeta^{-1})\|_{L^{2}(\mathbb{H}^{n})}}{|\zeta|^{Q}}\big||\zeta|^{-2s}-1\big|d\zeta\\
\leq&\int_{|\zeta|<1}\frac{C\|\nabla_{H}\varphi_{0}\|_{L^{2}(\mathbb{H}^{n})}\cdot|\zeta|}{|\zeta|^{Q}}\big||\zeta|^{-2s}-1\big|d\zeta\\
=&C\|\nabla_{H}\varphi_{0}\|_{L^{2}(\mathbb{H}^{n})}\cdot|\partial B_{H}(1)|\int_{0}^{1}\big|r^{-2s}-1\big|dr\\
\rightarrow& 0,\quad\text{ as }s\to 0^{+},
\end{align*}
which implies
\begin{equation*}
\lim_{s\to 0^{+}}a_{s}\big\|J_{s}\varphi_{0}-J_{0}\varphi_{0}\big\|_{L^{2}(\mathbb{H}^{n})}=0.
\end{equation*}

(4). \textbf{Claim}: there exists some constant $C>0$ such that
\begin{equation}\label{eq-K0-detailed-decay}
K_{0}\varphi_{0}(\xi)\leq C(1+|\xi|)^{-Q}\ln(e+|\xi|),\quad\xi\in\mathbb{H}^{n}.
\end{equation}
In fact, when $|\xi|\leq 2$, 
\begin{align*}
K_{0}\varphi_{0}(\xi)=&\int_{\substack{|\eta^{-1}\circ\xi|\geq 1\\
|\eta|\leq 4}}\frac{\varphi_{0}(\eta)}{|\eta^{-1}\circ\xi|^{Q}}d\eta+\int_{\substack{|\eta^{-1}\circ\xi|\geq 1\\
|\eta|\geq 4}}\frac{\varphi_{0}(\eta)}{|\eta^{-1}\circ\xi|^{Q}}d\eta\\
\leq&C_{1}+\int_{|\eta|\geq 4}\frac{\varphi_{0}(\eta)}{(|\eta|/2)^{Q}}d\eta<+\infty,
\end{align*}
which implies that \eqref{eq-K0-detailed-decay} holds for $|\xi|\leq 2$. When $|\xi|\geq 2$, write
\begin{equation*}
K_{0}\varphi_{0}(\xi)=K_{0}^{(1)}\varphi_{0}(\xi)+K_{0}^{(2)}\varphi_{0}(\xi)+K_{0}^{(3)}\varphi_{0}(\xi),
\end{equation*}
where
\begin{equation*}
K_{0}^{(j)}\varphi_{0}(\xi)=\int_{E_{j}}\frac{\varphi_{0}(\eta)}{|\eta^{-1}\circ\xi|^{Q}}d\eta,\quad j=1,2,3
\end{equation*}
with 
\begin{align*}
E_{1}=&\Big\{\eta\in\mathbb{H}^{n}:|\eta|\leq\frac{|\xi|}{2}, |\eta^{-1}\circ\xi|\geq 1\Big\},\\
E_{2}=&\Big\{\eta\in\mathbb{H}^{n}:\frac{|\xi|}{2}<|\eta|<2|\xi|, |\eta^{-1}\circ\xi|\geq 1\Big\},\\
E_{3}=&\big\{\eta\in\mathbb{H}^{n}:|\eta|\geq 2|\xi|,|\eta^{-1}\circ\xi|\geq 1\big\}.
\end{align*}
On $E_{1}$, 
\begin{equation*}
|\eta^{-1}\circ\xi|\geq|\xi|-|\eta|\geq\frac{|\xi|}{2}
\end{equation*}
and
\begin{align}\label{eq-K01-final}
K_{0}^{(1)}\varphi_{0}(\xi)\leq&C|\xi|^{-Q}\int_{|\eta|\leq\frac{|\xi|}{2}}(1+|\eta|)^{-Q}d\eta\nonumber\\
\leq&C\Big(\frac{1+|\xi|}{2}\Big)^{-Q}\int_{0}^{|\xi|}(1+r)^{-Q}r^{Q-1}dr\nonumber\\
\leq&C(1+|\xi|)^{-Q}\int_{0}^{|\xi|}(1+r)^{-1}dr\nonumber\\
\leq&C(1+|\xi|)^{-Q}\ln(e+|\xi|).
\end{align}
On $E_{2}$, one has $|\eta|\geq\frac{1+|\xi|}{4}$ and
\begin{equation*}
|\eta^{-1}\circ\xi|\leq|\eta|+|\xi|\leq 3|\xi|.
\end{equation*} 
Hence, 
\begin{equation*}
\varphi_{0}(\eta)\leq C|\eta|^{-Q}\leq C(1+|\xi|)^{-Q}
\end{equation*}
and
\begin{align}\label{eq-K02-final}
K_{0}^{(2)}\varphi_{0}(\xi)\leq&C(1+|\xi|)^{-Q}\int_{\substack{1\leq|\eta^{-1}\circ\xi|\leq 3|\xi|}}|\eta^{-1}\circ\xi|^{-Q}d\eta\nonumber\\
=&C(1+|\xi|)^{-Q}\cdot|\partial B_{H}(1)|\int_{1}^{3|\xi|}\frac{dr}{r}\nonumber\\
\leq&C(1+|\xi|)^{-Q}\ln(e+|\xi|).
\end{align}
On $E_{3}$,
\begin{equation*}
|\eta^{-1}\circ\xi|\geq|\eta|-|\xi|\geq\frac{|\eta|}{2}>\frac{1+|\eta|}{4}
\end{equation*}
and
\begin{equation}\label{eq-K03-final}
K_{0}^{(3)}\varphi_{0}(\xi)\leq C\int_{|\eta|\geq|\xi|}(1+|\eta|)^{-2Q}d\eta\leq C\int_{|\xi|}^{\infty}(1+r)^{-Q-1}dr\leq C(1+|\xi|)^{-Q}.
\end{equation}
Combining \eqref{eq-K01-final}, \eqref{eq-K02-final} and \eqref{eq-K03-final}, we deduce that \eqref{eq-K0-detailed-decay} holds for $|\xi|\geq 2$. 

By \eqref{eq-K0-detailed-decay}, we have $K_{0}\varphi_{0}\in L^{2}(\mathbb{H}^{n})$ and then
\begin{equation*}
\lim_{s\to 0^{+}}|a_{s}-C_{Q}|\big\|K_{s}\varphi_{0}\big\|_{L^{2}(\mathbb{H}^{n})}=0.
\end{equation*}

(5). Noting that 
\begin{equation*}
0\leq\frac{\varphi_{0}(\eta)}{|\eta^{-1}\circ\xi|^{Q+2s}}\leq\frac{\varphi_{0}(\eta)}{|\eta^{-1}\circ\xi|^{Q}}
\end{equation*}
for $|\eta^{-1}\circ\xi|\geq 1$, we get from the dominated convergence theorem that
\begin{equation*}
\lim_{s\to 0^{+}}K_{s}\varphi_{0}(\xi)=K_{0}\varphi_{0}(\xi)\quad\text{pointwise on }\mathbb{H}^{n}.
\end{equation*}
Moreover, since $0\leq K_{s}\varphi_{0}\leq K_{0}\varphi_{0}$ and $K_{0}\varphi_{0}\in L^{2}(\mathbb{H}^{n})$, we have
\begin{equation*}
\lim_{s\to 0^{+}}a_{s}\big\|K_{s}\varphi_{0}-K_{0}\varphi_{0}\big\|_{L^{2}(\mathbb{H}^{n})}=0.
\end{equation*}

Combining (1)-(5), we complete the proof.
\end{proof}

\begin{lemma}\label{lem-sharp-logsobo2}
$\dot{\varphi_{s}}\to-\frac{1}{Q}\varphi_{0}(\xi)\ln[\varphi_{0}^{2}(\xi)]$ strongly in $ L^{2}(\mathbb{H}^{n})$.
\end{lemma}

\begin{proof}
Since $\varphi_{s\tau}(\xi)\ln[\varphi_{0}^{2}(\xi)]$ is continuous, for each $\xi\in\mathbb{H}^{n}$, we have
\begin{equation*}
\lim_{s\to 0^{+}}\int_{0}^{1}\varphi_{s\tau}(\xi)\ln[\varphi_{0}^{2}(\xi)]d\tau 
=\int_{0}^{1}\lim_{s\to 0^{+}}\varphi_{s\tau}(\xi)\ln[\varphi_{0}^{2}(\xi)]d\tau
\end{equation*}
and
\begin{equation*}
\lim_{s\to 0^{+}}\dot{\varphi_{s}}(\xi)=-\frac{1}{Q}\varphi_{0}(\xi)\ln[\varphi_{0}^{2}(\xi)]\quad\text{pointwise in }\mathbb{H}^{n}.
\end{equation*}

Denote by $W_{1}(\xi):=\big(1+\frac{1}{4}|z|^{2}\big)^{2}+t^{2}$ and choose $s$ satisfying $0<s<s_{0}<\min\big\{\frac{1}{2},\frac{Q}{8}\big\}$. It follows
\begin{align*}
0\leq\dot{\varphi}_{s}=&-\frac{1}{Q}\int_{0}^{1}W_{1}(\xi)^{\frac{2s\tau-Q}{4}}\ln[W_{1}(\xi)^{-\frac{Q}{2}}]d\tau\\
=&\frac{1}{2}\int_{0}^{1}W_{1}(\xi)^{\frac{2s\tau-Q}{4}}\ln\big[W_{1}(\xi)\big]d\tau\leq\frac{1}{2}W_{1}(\xi)^{\frac{2s_{0}-Q}{4}}\ln\big[W_{1}(\xi)\big],
\end{align*}
which implies
\begin{equation*}
|\dot\varphi_{s}|^{2}\leq\frac{1}{4}W_{1}(\xi)^{-\frac{3Q}{8}}\big[W_{1}(\xi)^{s_{0}-\frac{Q}{8}}(\ln W_{1}(\xi))^{2}\big]\in L^{1}(\mathbb{H}^{n}).
\end{equation*}
Therefore, by the dominated convergence theorem, we have
\begin{equation*}
\lim_{s\to 0^{+}}\Big\|\dot{\varphi_{s}}-\Big(-\frac{1}{Q}\varphi_{0}(\xi)\ln[\varphi_{0}^{2}(\xi)]\Big)\Big\|_{L^{2}(\mathbb{H}^{n})}=0. 
\end{equation*}
\end{proof}

\begin{lemma}\label{lem-sharp-logsobo3}
$\langle\mathcal{L}_{s}\dot{\varphi}_{s},\dot{\varphi}_{s}\rangle$ is uniformly bounded with respect to $s\in (0,s_{0})$ for some $0<s_{0}<1$.
\end{lemma}

\begin{proof}
By the proof of Lemma \ref{lem-sharp-logsobo2}, we know that $\dot{\varphi}_{s}$ is uniformly bounded in $L^{2}(\mathbb{H}^{n})$ when $0<s<s_{0}<\min\big\{\frac{1}{2},\frac{Q}{8}\big\}$. Moreover, if we can prove $\nabla_{H}\dot{\varphi}_{s}$ is uniformly bounded in $L^{2}(\mathbb{H}^{n})$ with respect to $s\in (0,s_{0})$, then, by \eqref{eq-lim-CQs-CQ}, 
\begin{align*}
\langle\mathcal{L}_{s}\dot{\varphi}_{s},\dot{\varphi}_{s}\rangle=&\frac{C_{Q,s}}{2}\int_{\mathbb{H}^{n}}\int_{\mathbb{H}^{n}}\frac{|\dot{\varphi}_{s}(\xi)-\dot{\varphi}_{s}(\eta)|^{2}}{|\eta^{-1}\circ\xi|^{Q+2s}}d\eta d\xi\\
=&\frac{C_{Q,s}}{2}\int_{\mathbb{H}^{n}}\int_{\mathbb{H}^{n}}\frac{|\dot{\varphi}_{s}(\xi)-\dot{\varphi}_{s}(\xi\circ\zeta)|^{2}}{|\zeta|^{Q+2s}}d\zeta d\xi\\
=&\frac{C_{Q,s}}{2}\int_{|\zeta|<1}\int_{\mathbb{H}^{n}}\frac{|\dot{\varphi}_{s}(\xi)-\dot{\varphi}_{s}(\xi\circ\zeta)|^{2}}{|\zeta|^{Q+2s}}d\xi d\zeta\\
&+\frac{C_{Q,s}}{2}\int_{|\zeta|\geq 1}\int_{\mathbb{H}^{n}}\frac{|\dot{\varphi}_{s}(\xi)-\dot{\varphi}_{s}(\xi\circ\zeta)|^{2}}{|\zeta|^{Q+2s}}d\xi d\zeta\\
\leq&C\|\nabla_{H}\dot{\varphi}_{s}\|^{2}_{L^{2}(\mathbb{H}^{n})}\int_{|\zeta|<1}\frac{|\zeta|^{2}}{|\zeta|^{Q+2s}}d\zeta
+2C_{Q,s}\|\dot{\varphi}_{s}\|^{2}_{L^{2}(\mathbb{H}^{n})}\int_{|\zeta|\geq 1}\frac{d\zeta}{|\zeta|^{Q+2s}}\\
\leq&C\Big(\|\nabla_{H}\dot{\varphi}_{s}\|^{2}_{L^{2}(\mathbb{H}^{n})}\cdot\frac{1}{2-2s}+\|\dot{\varphi}_{s}\|^{2}_{L^{2}(\mathbb{H}^{n})}\cdot\frac{C_{Q,s}}{2s}\Big)
\end{align*}
is uniformly bounded for $s\in (0,s_{0})$. So, the remaining part of the proof is devoted to proving
\begin{equation*}
\nabla_{H}\dot{\varphi}_{s}\text{ is uniformly bounded in }L^{2}(\mathbb{H}^{n})\text{ with respect to }s\in(0,s_{0}).
\end{equation*} 

Noting that $\ln(\varphi_{0}^{2}) \nabla_{H}\varphi_{s\tau}+\varphi_{s\tau}\nabla_{H}\ln(\varphi_{0}^{2})$ is continuous, we have
\begin{align*}
\nabla_{H}\dot\varphi_{s}(\xi)=&-\frac{1}{Q}\int_{0}^{1}\big[\ln(\varphi_{0}^{2}) \nabla_{H}\varphi_{s\tau}+\varphi_{s\tau}\nabla_{H}\ln(\varphi_{0}^{2})
\big]d\tau\\
=&\frac{1}{2}\int_{0}^{1}W_{1}(\xi)^{\frac{2s\tau-Q}{4}-1}\Big[\frac{2s\tau-Q}{4}\ln W_{1}(\xi)+1\Big]\nabla_{H}W_{1}(\xi)d\tau,
\end{align*}
and
\begin{align*}
|\nabla_{H}\dot\varphi_{s}(\xi)|\leq&\frac{1}{2}|\nabla_{H}W_{1}(\xi)|\int_{0}^{1}W_{1}(\xi)^{\frac{2s_{0}-Q}{4}-1}\Big[\Big|\frac{2s\tau-Q}{4}\Big|\ln W_{1}(\xi)+1\Big]d\tau\\
\leq&\frac{1}{2}|\nabla_{H}W_{1}(\xi)|W_{1}(\xi)^{\frac{2s_{0}-Q}{4}-1}\Big[\frac{Q}{4}\ln W_{1}(\xi)+1\Big]\\
\leq&CW_{1}(\xi)^{\frac{3}{4}}\cdot W_{1}(\xi)^{\frac{2s_{0}-Q}{4}-1}\Big[\frac{Q}{4}\ln W_{1}(\xi)+1\Big]\\
=&CW_{1}(\xi)^{\frac{2s_{0}-Q-1}4}\Big[\frac{Q}{4}\ln W_{1}(\xi)+1\Big].
\end{align*}
By the condition $s_{0}<\frac{Q}{8}$, it yields 
\begin{equation*}
\lim_{|\xi|\to\infty}W_{1}(\xi)^{\frac{s_{0}}{2}-\frac{Q+4}{16}}\Big[\frac{Q}{4}\ln W_{1}(\xi)+1\Big]=0
\end{equation*}
and
\begin{equation*}
\int_{\mathbb{H}^{n}}|\nabla_{H}\dot\varphi_{s}(\xi)|^{2}d\xi\leq C\int_{\mathbb{H}^{n}}W_{1}(\xi)^{-\frac{3Q}{8}}d\xi<+\infty.
\end{equation*}
\end{proof}

\textbf{Proof of Proposition \ref{pro-sharp-log-sobo-extre}.}
Substituting Lemma \ref{lem-sharp-logsobo1}, Lemma \ref{lem-sharp-logsobo2} and Lemma \ref{lem-sharp-logsobo3} into \eqref{eq-logsob-vars-var0} and letting $s\to 0^{+}$, we get
\begin{equation}\label{eq-vars-var0-n1}
\lim_{s\to 0^{+}}\frac{\langle\mathcal{L}_{s}\varphi_{s},\varphi_{s}\rangle-\langle\varphi_{0},\varphi_{0}\rangle}{s}=\langle \mathcal{L}_{\log}^{H}\varphi_{0},\varphi_{0}\rangle-\frac{1}{n+1}\int_{\mathbb{H}^{n}}\varphi_{0}^{2}(\xi)\ln\big[\varphi_{0}^{2}(\xi)\big]d\xi.
\end{equation}
Combining \eqref{eq-left-right}, \eqref{eq-varphi-Bn} and \eqref{eq-vars-var0-n1}, we get \eqref{eq-extremal-log-sobo-ineq} and complete the proof of Proposition \ref{pro-sharp-log-sobo-extre}.\qed

\textbf{Proof of Theorem \ref{thm-extremal-log-sobo}.} Combining Proposition \ref{pro-sharp-log-sobo} and \ref{pro-sharp-log-sobo-extre}, we obtain that the functions $\varphi_{\lambda,\eta}(\xi)$ form a family of extremal functions of \eqref{eq-Log-Sobolev-ineq}. Substituting $\varphi_{0}$ into \eqref{eq-extremal-log-sobolev} shows that $\frac{1}{n+1}$ and $B_{n}$ are optimal.\qed

\subsection{Euler-Lagrange equation}
For any $f\in H_{\log}(\mathbb{H}^{n})$, define the functional
\begin{align*}
\mathcal{J}(f):=&\langle\mathcal{L}_{\log}^{H}f,f\rangle-\frac{1}{n+1}\int_{\mathbb{H}^{n}}|f|^{2}\ln\big(|f|^{2}\big)d\xi\\
&+\Big(\frac{1}{n+1}\ln\big(\|f\|_{L^{2}(\mathbb{H}^{n})}^{2}\big)-B_{n}\Big)\|f\|_{L^{2}(\mathbb{H}^{n})}^{2}. 
\end{align*}
It follows from Theorem \ref{thm-extremal-log-sobo} that
\begin{equation}\label{eq-extrem-problem-Hn}
\mathcal{K}=\inf\{\mathcal{J}(f):f\in H_{\log}(\mathbb{H}^{n})\}=0
\end{equation}
and $\mathcal{K}=\mathcal{J}(\varphi_{0})$.

Taking the first variation, the Euler-Lagrange equation of \eqref{eq-Log-Sobolev-ineq} can be written as
\begin{equation}\label{eq-euler-lagr-logsob}
\mathcal{L}_{\log}^{H}u=\frac{1}{n+1}u\ln\big(|u|^{2}\big)-\Big(\frac{1}{n+1}\ln\big(\|u\|_{L^{2}(\mathbb{H}^{n})}^{2}\big)-B_{n}\Big)u,\quad u\in H_{\log}(\mathbb{H}^{n}).
\end{equation}
Because the logarithmic Sobolev inequality \eqref{eq-Log-Sobolev-ineq} is invariant under the transform $f\mapsto cf$ for any constant $c$, we impose the normalization
\begin{equation}\label{eq-constraint-logsobo}
\int_{\mathbb{H}^{n}}|u|^{2}d\xi=\exp[(n+1)B_{n}]=2^{Q-1}\omega_{2n+1}\exp\Big[2(n+1)\psi\big(\frac{n+1}{2}\big)\Big]
\end{equation}
and reduce \eqref{eq-euler-lagr-logsob} to
\begin{equation}\label{eq-EL-logsobo-n1}
\mathcal{L}_{\log}^{H}u=\frac{1}{n+1}u\ln(|u|^{2}).
\end{equation}

\begin{remark}
Theorem \ref{thm-extremal-log-sobo} implies that
\begin{equation*}
U_{\lambda,\eta}(\xi)=\beta_{n}\varphi_{\lambda,\eta}(\xi)
\end{equation*}
are solutions of \eqref{eq-EL-logsobo-n1}, where $\lambda>0$, $\eta\in\mathbb{H}^{n}$ and
\begin{equation*}
\beta_{n}=\Big(\frac{\exp[(n+1)B_{n}]}{\int_{\mathbb{H}^{n}}\varphi_{0}^{2}d\xi}\Big)^{\frac{1}{2}}= 2^{n+1}\exp\Big((n+1)\psi\big(\frac{n+1}{2}\big)\Big).
\end{equation*}
We \textbf{conjecture} that, in $H_{\log}(\mathbb{H}^{n})$, the functions $U_{\lambda,\eta}(\xi)$ are all the solutions to the equation \eqref{eq-EL-logsobo-n1} under the constraint \eqref{eq-constraint-logsobo}. Since the method of moving planes (spheres) is no longer available on the Heisenberg group, it is necessary to explore new techniques to solve this problem. We will address this question in future work.
\end{remark}

Next, we will prove that the coefficient $\frac{1}{n+1}$ in the Euler-Lagrange equation \eqref{eq-euler-lagr-logsob} and \eqref{eq-EL-logsobo-n1} is critical in the following sense.

\begin{proposition}[]\label{prop-pohozaev-log-rigidity}
Let $u\in H_{\log}(\mathbb{H}^{n})$, satisfying $Eu\in L^{2}(\mathbb{H}^{n})$, be a solution of
\begin{equation}\label{eq-gene-log-equ}
\mathcal{L}_{\log}^{H}u=au\ln(|u|^{2})+bu\quad\text{ in }\mathbb{H}^{n},
\end{equation}
where $a,b\in\mathbb{R}$, and $E$ is defined in \eqref{SVF-E}. Then
\begin{equation}\label{eq-poho-log}
\Big(1-\frac{aQ}{2}\Big)\|u\|_{L^{2}(\mathbb{H}^{n})}^{2}=0.
\end{equation}
Thus, if $a\neq\frac{1}{n+1}$, there are no nontrivial solutions.
\end{proposition}

To this end, we need the following lemma.
\begin{lemma}\label{lem-Pohozaev-1}
For any $u\in C_{0}^{\infty}(\mathbb{H}^{n})$, it holds
\begin{equation}\label{eq-Pohozaev-identity}
\Big\langle\mathcal{L}_{\log}^{H} u,Eu+\frac{Q}{2}u\Big\rangle=\|u\|_{L^{2}(\mathbb{H}^{n})}^{2}.
\end{equation}
\end{lemma}

\begin{proof}
For the $L^{2}$-preserving dilations
\begin{equation*}
u_{\lambda}(\xi)=\lambda^{\frac{Q}{2}}u(\delta_{\lambda}\xi),
\end{equation*}
we therefore have
\begin{equation}\label{eq-normalized-dilation}
\frac{d}{d\lambda}\Big|_{\lambda=1}u_{\lambda}(\xi)=\frac{d}{d\lambda}\Big|_{\lambda=1}
u(\delta_{\lambda}\xi)+\frac{Q}{2}u=Eu+\frac{Q}{2}u.
\end{equation}

Since $\mathcal{L}_{\log}^{H}$ is self-adjoint, we get from the definition of operator $E$, the definition of $\mathcal{L}_{\log}^{H}$ and \eqref{eq-normalized-dilation} that
\begin{equation}\label{eq-Pohozaev-test}
\Big\langle\mathcal{L}_{\log}^{H}u,Eu+\frac{Q}{2}u\Big\rangle=\frac{1}{2}\frac{d}{d\lambda}\Big|_{\lambda=1}\langle\mathcal{L}_{\log}^{H} u_{\lambda},u_{\lambda}\rangle=\frac{1}{2}\frac{d}{d\lambda}\Big|_{\lambda=1}\frac{d}{ds}\Big|_{s=0}\langle\mathcal{L}_{s}u_{\lambda},u_{\lambda}\rangle.
\end{equation}
By \eqref{NON-HOM-SFR}, one has $\langle\mathcal{L}_{s}u_{\lambda},u_{\lambda}\rangle=\lambda^{2s}\langle\mathcal{L}_{s}u,u\rangle$ and
\begin{equation*}
\langle\mathcal{L}_{\log}^{H}u_{\lambda},u_{\lambda}\rangle=\frac{d}{ds}\Big|_{s=0}\langle\mathcal{L}_{s}u_{\lambda},u_{\lambda}\rangle=\langle\mathcal{L}_{\log}^{H}u,u\rangle+2\ln(\lambda) \|u\|_{L^{2}(\mathbb{H}^{n})}^{2},
\end{equation*}
which implies \eqref{eq-Pohozaev-identity} from \eqref{eq-Pohozaev-test}.
\end{proof}

\textbf{Proof of Proposition \ref{prop-pohozaev-log-rigidity}}. 
Test the equation \eqref{eq-gene-log-equ} against $Eu+\frac{Q}{2}u$ and obtain
\begin{equation}\label{eq-test-LU}
\Big\langle\mathcal{L}_{\log}^{H}u,Eu+\frac{Q}{2}u\Big\rangle=a\Big\langle u\ln(|u|^{2}),Eu+\frac{Q}{2}u\Big\rangle+b\Big\langle u,Eu+\frac{Q}{2}u\Big\rangle.
\end{equation}
By the density argument and Lemma \ref{lem-Pohozaev-1}, the left hand side equals
\begin{equation}\label{eq-Llog-uEu}
\Big\langle\mathcal{L}_{\log}^{H}u,Eu+\frac{Q}{2}u\Big\rangle=\|u\|_{L^{2}(\mathbb{H}^{n})}^{2}.
\end{equation}
Next, we compute the right-hand side of \eqref{eq-test-LU}.

First, the fact $\|u_{\lambda}\|_{L^{2}(\mathbb{H}^{n})}=\|u\|_{L^{2}(\mathbb{H}^{n})}$ leads to
\begin{equation}\label{eq-u-Eu}
\Big\langle u,Eu+\frac{Q}{2}u\Big\rangle=\frac{1}{2}\frac{d}{d\lambda}\Big|_{\lambda=1}\int_{\mathbb{H}^{n}}|u_{\lambda}|^{2}d\xi=0.
\end{equation}
Next, since
\begin{align*}
\int_{\mathbb{H}^{n}}|u_{\lambda}(\xi)|^{2}\ln|u_{\lambda}(\xi)|^{2}d\xi=&\int_{\mathbb{H}^{n}}\lambda^{Q}|u(\delta_{\lambda}(\xi))|^{2}\big[Q\ln(\lambda)+\ln|u(\delta_{\lambda}(\xi))|^{2}\big]d\xi\\
=&\int_{\mathbb{H}^{n}}|u(\eta)|^{2}\big[Q\ln(\lambda)+\ln|u(\eta)|^{2}\big]d\eta,
\end{align*}
we differentiate both sides of the above at $\lambda=1$ and obtain
\begin{equation}\label{eq-uEu-lnu}
\int_{\mathbb{H}^{n}}2u\Big(Eu+\frac{Q}{2}u \Big)\big[\ln(|u|^{2})+1\big]d\xi=Q\int_{\mathbb{H}^{n}}|u|^{2}d\xi.
\end{equation}
Combining \eqref{eq-u-Eu} and \eqref{eq-uEu-lnu}, we obtain
\begin{equation*}
\Big\langle u\ln(|u|^{2}),Eu+\frac{Q}{2}u\Big\rangle=\frac{Q}{2}\|u\|_{L^{2}(\mathbb{H}^{n})}^{2}.
\end{equation*}
Substituting this identity, \eqref{eq-Llog-uEu}, and \eqref{eq-u-Eu} into \eqref{eq-test-LU}, we obtain \eqref{eq-poho-log}. Since $Q=2n+2$, any nontrivial solution must satisfy $a=\frac{2}{Q}=\frac{1}{n+1}$, which completes the proof.\qed

\section{Logarithmic Sobolev inequality on \texorpdfstring{$\mathbb{S}^{2n+1}$}{ S\^{2n+1}}}\label{sec-log-sobolev-s2n1}
For every $F\in L^{2}(\mathbb{S}^{2n+1})$, it is easy to prove that $\displaystyle\lim_{s\to 0^{+}}\mathcal{A}_{2s}F=F$. As in Section \ref{sec-log-sub-Laplacian}, we will introduce the CR conformal logarithmic sub-Laplacian operator on $\mathbb{S}^{2n+1}$ and study the relation between the logarithmic operator on $\mathbb{H}^{n}$ and $\mathbb{S}^{2n+1}$. In fact, a similar discussion on $\mathbb{R}^{n}$ and $\mathbb{S}^{n}$ was presented in \cite{FS2025}. Then, through classifying the extremal functions of the logarithmic Sobolev inequality on $\mathbb{S}^{2n+1}$ by the techniques presented in \cite{FL2012}, we will give the classification of the extremal functions of logarithmic Sobolev inequality \eqref{eq-Log-Sobolev-ineq}. This is carried out in the following three subsections.

\subsection{The logarithmic sub-Laplacian on \texorpdfstring{$\mathbb{S}^{2n+1}$}{S\^{2n+1}}}\label{subsec-log-opt-sphere}
Using the definition of $a_{j,k}(2s)$ given in \eqref{eq-ajk-spectrum}, we have
\begin{equation}\label{eq-ajk-prime}
\frac{d}{ds}a_{j,k}(2s)\Big|_{s=0}=\psi\Big(\frac{n+1}{2}+j\Big)+\psi\Big(\frac{n+1}{2}+k\Big):=a_{j,k}^{\prime}.
\end{equation}
The logarithmic sub-Laplacian operator $\mathcal{A}_{\log}:=\frac{d}{ds}\big|_{s=0}\mathcal{A}_{2s}$ with respect to the decomposition \eqref{eq-sphe-decom} is defined as
\begin{equation}\label{def-Alog}
\mathcal{A}_{\log}Y=a_{j,k}^{\prime}Y,\quad j,k=0,1,2,\cdots.
\end{equation}

For $-1<\beta<\frac{n+1}{2}$, define the integral operator
\begin{equation*}
T_{\beta} F(\zeta)=\int_{\mathbb{S}^{2n+1}}\frac{F(\zeta')}{|1-\zeta\cdot\overline{\zeta'}|^{2\beta}}d\zeta',\quad \forall F\in L^{2}(\mathbb{S}^{2n+1}).
\end{equation*}
Frank and Lieb \cite{FL2012} proved that the operator $T_{\beta}$ is diagonal with respect to decomposition \eqref{eq-sphe-decom} and the eigenvalue of $T_{\beta}$ on the subspace $\mathcal{H}_{j,k}$ is 
\begin{equation}\label{eq-eigenvalue-of-Tbeta}
E_{j,k}(\beta)=\frac{2\pi^{n+1}\Gamma(n+1-2\beta)}{\Gamma^{2}(\beta)}\frac{\Gamma(j+\beta)}{\Gamma(j+n+1-\beta)}\frac{\Gamma(k+\beta)}{\Gamma(k+n+1-\beta)}.
\end{equation}

Then, we have the following integral representation.

\begin{proposition}\label{pro-sphere-log-quadratic-form}
For any $F\in C^{\infty}(\mathbb{S}^{2n+1})$,
\begin{equation}\label{eq-Alog-integral}
\mathcal{A}_{\log}F(\zeta)=2\psi\big(\frac{n+1}{2}\big)F(\zeta)+\frac{\Gamma^{2}(\frac{n+1}{2})}{2\pi^{n+1}}\int_{\mathbb{S}^{2n+1}}\frac{F(\zeta)-F(\zeta')}{|1-\zeta\cdot\overline{\zeta'}|^{\frac{Q}{2}}}d\zeta'.
\end{equation}
Moreover,
\begin{align*}
&\langle\mathcal{A}_{\log}F,F\rangle\\
=&\frac{\Gamma^{2}(\frac{n+1}{2})}{4\pi^{n+1}}\iint_{\mathbb{S}^{2n+1}\times\mathbb{S}^{2n+1}} \frac{|F(\zeta)-F(\zeta')|^{2}}{|1-\zeta\cdot\overline{\zeta'}|^{\frac{Q}{2}}}d\zeta d\zeta'+2\psi\big(\frac{n+1}{2}\big)\|F\|_{L^{2}(\mathbb{S}^{2n+1})}^{2}.
\end{align*}
\end{proposition}

\begin{proof}
By the decomposition \eqref{eq-sphe-decom}, it is sufficient to prove that \eqref{eq-Alog-integral} holds on every subspace $\mathcal{H}_{j,k}$.

For every $F\in\mathcal{H}_{j,k}$ and $-1<\beta<\frac{n+1}{2}$, it follows from \eqref{eq-eigenvalue-of-Tbeta} that
\begin{equation}\label{Alog-1}
\int_{\mathbb{S}^{2n+1}}\frac{F(\zeta)-F(\zeta')}{|1-\zeta\cdot\overline{\zeta'}|^{2\beta}}d\zeta'=\big(E_{0,0}(\beta)-E_{j,k}(\beta) \big)F(\zeta).
\end{equation}
By the dominated convergence theorem, we have
\begin{equation}\label{Alog-2}
\int_{\mathbb{S}^{2n+1}}\frac{F(\zeta)-F(\zeta')}{|1-\zeta\cdot\overline{\zeta'}|^{2\beta}}d\zeta'\to \int_{\mathbb{S}^{2n+1}}\frac{F(\zeta)-F(\zeta')}{|1-\zeta\cdot\overline{\zeta'}|^{\frac{Q}{2}}}d\zeta',\quad\text{ as }\beta\to\frac{n+1}{2}.
\end{equation}
On the other hand, since
\begin{equation*}
\frac{\Gamma^{2}(\beta)}{\Gamma^{2}(n+1-\beta)}-\frac{\Gamma(j+\beta)}{\Gamma(j+n+1-\beta)}\frac{\Gamma(k+\beta)}{\Gamma(k+n+1-\beta)}\to 0, \quad\text{ as }\beta\to \frac{n+1}{2},
\end{equation*}
and
\begin{align*}
&\lim_{\beta\to\frac{n+1}{2}}\frac{1}{n+1-2\beta}\Big[\frac{\Gamma^{2}(\beta)}{\Gamma^{2}(n+1-\beta)}-\frac{\Gamma(j+\beta)}{\Gamma(j+n+1-\beta)}\frac{\Gamma(k+\beta)}{\Gamma(k+n+1-\beta)}\Big]\\
=&-\frac{1}{2}\lim_{\beta\to\frac{n+1}{2}}\frac{d}{d\beta}\Big[\frac{\Gamma^{2}(\beta)}{\Gamma^{2}(n+1-\beta)}-\frac{\Gamma(j+\beta)}{\Gamma(j+n+1-\beta)}\frac{\Gamma(k+\beta)}{\Gamma(k+n+1-\beta)}\Big]\\
=&a_{j,k}^{\prime}-2\psi\big(\frac{n+1}{2}\big),
\end{align*}
and
\begin{align}\label{Alog-3}
&E_{0,0}(\beta)-E_{j,k}(\beta)\nonumber\\
=&\frac{2\pi^{n+1}\Gamma(n+1-2\beta)}{\Gamma^{2}(\beta)}\Big[\frac{\Gamma^{2}(\beta)}{\Gamma^{2}(n+1-\beta)}-\frac{\Gamma(j+\beta)}{\Gamma(j+n+1-\beta)}\frac{\Gamma(k+\beta)}{\Gamma(k+n+1-\beta)}\Big]\nonumber\\
=&\frac{2\pi^{n+1}\Gamma(n+1-2\beta+1)}{\Gamma^{2}(\beta)}\cdot\frac{\big[\frac{\Gamma^{2}(\beta)}{\Gamma^{2}(n+1-\beta)}-\frac{\Gamma(j+\beta)}{\Gamma(j+n+1-\beta)}\frac{\Gamma(k+\beta)}{\Gamma(k+n+1-\beta)}\big]}{n+1-2\beta}\nonumber\\
\to&\frac{2\pi^{n+1}}{\Gamma^{2}(\frac{n+1}{2})}\big[a_{j,k}^{\prime}-2\psi\big(\frac{n+1}{2}\big)\big],\quad\text{ as }\beta\to\frac{n+1}{2}.
\end{align}
Substituting \eqref{Alog-2} and \eqref{Alog-3} into \eqref{Alog-1}, we conclude that \eqref{eq-Alog-integral} holds.
\end{proof}

Define 
\begin{equation*}
H_{\log}(\mathbb{S}^{2n+1}):=\{F\in L^{2}(\mathbb{S}^{2n+1}):\|F\|_{S,\log}<+\infty\}
\end{equation*}
endowed with the norm
\begin{equation*}
\|F\|_{S,\log}:=\Big(\|F\|_{L^{2}(\mathbb{S}^{2n+1})}^{2}+\frac{\Gamma^{2}(\frac{n+1}{2})}{4\pi^{n+1}}\iint\limits_{\mathbb{S}^{2n+1}\times\mathbb{S}^{2n+1}}
\frac{|F(\zeta)-F(\zeta')|^{2}}{|1-\zeta\cdot\overline{\zeta'}|^{\frac{Q}{2}}} d\zeta d\zeta'\Big)^{\frac{1}{2}},
\end{equation*}
which is induced by the inner product
\begin{equation*}
\mathscr{Q}_{S}(F,G):=\langle F,G\rangle+\frac{\Gamma^{2}(\frac{n+1}{2})}{4\pi^{n+1}}\iint\limits_{\mathbb{S}^{2n+1}\times\mathbb{S}^{2n+1}}\frac{\big(F(\zeta)-F(\zeta')\big) \big(G(\zeta)-G(\zeta')\big)}{|1-\zeta\cdot\overline{\zeta'}|^{\frac{Q}{2}}} d\zeta d\zeta'.
\end{equation*}
Obviously, $C^{\infty}(\mathbb{S}^{2n+1})\subseteq H_{\log}(\mathbb{S}^{2n+1})$. Since $C^{\infty}(\mathbb{S}^{2n+1})$ is dense in $L^{2}(\mathbb{S}^{2n+1})$, one has $H_{\log}(\mathbb{S}^{2n+1})$ is the closure of $C^{\infty}(\mathbb{S}^{2n+1})$ with respect to the norm $\|\cdot\|_{S,\log}$. Furthermore, we will prove that $C_{0}^{\infty}(\mathbb{S}^{2n+1}\setminus\mathscr{S})$ is also dense in $H_{\log}(\mathbb{S}^{2n+1})$ in Appendix \ref{sec-density-sphere} (see Proposition \ref{pro-dense-sphere}).

\subsection{Classification of the extremal functions for the logarithmic Sobolev inequality on \texorpdfstring{$\mathbb{S}^{2n+1}$}{ S\^{2n+1}} }

By Corollary 2.5 of \cite{FL2012}, we can rewrite the sharp logarithmic Sobolev inequality \eqref{log-Sobolev-1} as follows.
\begin{proposition}\label{pro-LSI-Sphere}
For any function $F\in H_{\log}(\mathbb{S}^{2n+1})$, one has
\begin{align}\label{eq-LSI-sphere}
&\langle\mathcal{A}_{\log}F,F\rangle-2\psi\big(\frac{n+1}{2}\big)\|F\|_{L^{2}(\mathbb{S}^{2n+1})}^{2}\nonumber\\
\geq&\frac{1}{n+1}\int_{\mathbb{S}^{2n+1}}|F|^{2}\ln\Big(\frac{\omega_{2n+1}|F|^{2}}{\|F\|_{L^{2}(\mathbb{S}^{2n+1})}^{2}}\Big)d\zeta\geq 0,
\end{align}
where the last inequality holds by Jensen inequality and convexity of $x\mapsto x\ln x$. Moreover, equality \eqref{eq-LSI-sphere} holds if
\begin{equation}\label{eq-extremal-of-LSI-Sphere}
F(\zeta)=c|1-\overline{\zeta'}\cdot\zeta|^{-\frac{Q}{2}}
\end{equation}
are a family of extremal functions, where $c\in\mathbb{R}$ and $\zeta'\in \mathbb{C}^{n+1}$ with $|\zeta'|<1$.
\end{proposition}

For any $F\in H_{\log}(\mathbb{S}^{2n+1})$, define the functional
\begin{align*}
\mathcal{J}_{S}(F):=&\langle\mathcal{A}_{\log}F,F\rangle-\frac{1}{n+1}\int_{\mathbb{S}^{2n+1}} |F|^{2}\ln(|F|^{2})d\zeta\\
&+\Big(\frac{1}{n+1}\ln\|F\|_{L^{2}(\mathbb{S}^{2n+1})}^{2}- B_{n,S}\Big)\|F\|_{L^{2}(\mathbb{S}^{2n+1})}^{2}
\end{align*}
and the extremal problem of \eqref{eq-LSI-sphere} as
\begin{equation}\label{eq-extre-problem-sphere}
\mathcal{K}_{S}=\inf\big\{ \mathcal{J}_{S}(F):F\in H_{\log}(\mathbb{S}^{2n+1}) \big\},
\end{equation}
where $B_{n,S}=2\psi(\frac{n+1}{2})+\frac{1}{n+1}\ln\omega_{2n+1}$. 
From Proposition \ref{pro-LSI-Sphere}, one has
\begin{equation*}
\mathcal{K}_{S}=\mathcal{J}_{S}\big(c|1-\overline{\zeta'}\cdot\zeta|^{-\frac{Q}{2}}\big)=0.
\end{equation*}
Moreover, we have the following classification result.
\begin{theorem}\label{thm-classification sphere}
Let $F\in H_{\log}(\mathbb{S}^{2n+1})$ be any real extremal function of \eqref{eq-extre-problem-sphere}. Then $F$ has the form \eqref{eq-extremal-of-LSI-Sphere} with some $c\in\mathbb{R}$ and some $\zeta'\in\mathbb{C}^{n+1}$ satisfying $|\zeta'|<1$.
\end{theorem}

First, we consider a special case as follows.
\begin{proposition}\label{pro-center-extre}
Let $F\in H_{\log}(\mathbb{S}^{2n+1})$ be a positive extremal function of \eqref{eq-extre-problem-sphere}. If
\begin{equation}\label{eq-center-assum}
\int_{\mathbb{S}^{2n+1}} \zeta_{\ell}F^{2}d\zeta=0,\quad\ell=1,\ldots,n+1,
\end{equation}
then $F\equiv C$ for some constant $C\in\mathbb{R}$.
\end{proposition}

\begin{proof}
By the second variation of \eqref{eq-extre-problem-sphere} around $F$, we have
\begin{align*}
&\langle\mathcal{A}_{\log}\varphi,\varphi\rangle\\
\geq&\frac{1}{n+1}\int_{\mathbb{S}^{2n+1}}|\varphi|^{2}\ln\Big(\frac{|F|^{2}}{\|F\|_{L^{2}(\mathbb{S}^{2n+1})}^{2}}\Big)d\zeta
+\Big(\frac{2}{n+1}+B_{n,S}\Big)\int_{\mathbb{S}^{2n+1}}|\varphi|^{2}d\zeta 
\end{align*}
for any $\varphi\in H_{\log}(\mathbb{S}^{2n+1})$ satisfying $\int_{\mathbb{S}^{2n+1}} F\varphi d\zeta=0$.

Noting \eqref{eq-center-assum} and the fact that $F$ is a minimizer of \eqref{eq-extre-problem-sphere}, we choose $\varphi=\zeta_{\ell} F$ or $\varphi=\overline{\zeta}_{\ell}F$, sum over $\ell$ and obtain
\begin{align*}
&\frac{1}{2} \sum_{\ell=1}^{n+1}\big[\langle\mathcal{A}_{\log}(\zeta_{\ell} F),\zeta_{\ell}F\rangle+\langle\mathcal{A}_{\log}(\overline\zeta_{\ell} F),\overline\zeta_{\ell}F\rangle\big]\\
\geq&\frac{1}{n+1}\int_{\mathbb{S}^{2n+1}}|F|^{2}\ln\Big(\frac{|F|^{2}}{\|F\|_{L^{2}(\mathbb{S}^{2n+1})}^{2}}\Big)d\zeta+\Big(\frac{2}{n+1}+B_{n,S}\Big)\int_{\mathbb{S}^{2n+1}}|F|^{2}d\zeta\\
=&\langle\mathcal{A}_{\log}(F),F\rangle+\frac{2}{n+1}\int_{\mathbb{S}^{2n+1}} |F|^{2}d\zeta.
\end{align*}
Combining this with the following Proposition \ref{pro-sharp-multip}, we complete the proof.
\end{proof}

\begin{proposition}\label{pro-sharp-multip}
For every $F\in H_{\log}(\mathbb{S}^{2n+1})$,
\begin{align}\label{eq-upper-multip-full}
&\frac{1}{2}\sum_{\ell=1}^{n+1}\big[\langle\mathcal{A}_{\log}(\zeta_{\ell}F),\zeta_{\ell}F\rangle+\langle\mathcal{A}_{\log}(\overline\zeta_{\ell}F),\overline\zeta_{\ell}F \rangle\big]\nonumber\\
\leq&\langle\mathcal{A}_{\log}F,F\rangle+\frac{2}{n+1}\|F\|_{L^{2}(\mathbb{S}^{2n+1})}^{2}.
\end{align}
Moreover, equality \eqref{eq-upper-multip-full} holds if and only if $F$ is constant almost everywhere.
\end{proposition}

\begin{proof}
Inequality \eqref{eq-upper-multip-full} is equivalent to
\begin{equation*}
\langle \mathcal{A}_{\log,s}F,F\rangle\leq\langle\mathcal{A}_{\log}F,F\rangle+\frac{2}{n+1}\|F\|_{L^{2}(\mathbb{S}^{2n+1})}^{2},
\end{equation*}
where
\begin{equation*}
\mathcal{A}_{\log,s}F:=\frac{1}{2}\sum_{\ell=1}^{n+1}\big(\overline{\zeta}_{\ell}\mathcal{A}_{\log}(\zeta_{\ell}F)+\zeta_{\ell}\mathcal{A}_{\log}(\overline\zeta_{\ell}F)\big)
\end{equation*}
is a symmetric operator. By the definition of $\mathcal{A}_{\log}$, we know that $\mathcal{A}_{\log,s}$ commutes with the natural $U(n+1)$-action on $L^{2}(\mathbb{S}^{2n+1})$. So, Schur's lemma implies that $\mathcal{A}_{\log,s}$ acts as a scalar on every $\mathcal{H}_{j,k}$. It is sufficient to prove that \eqref{eq-upper-multip-full} holds on any subspace $\mathcal{H}_{j,k}$.
 
For $Y\in\mathcal{H}_{j,k}$, let $Y(z,\overline z)$ be the corresponding harmonic bihomogeneous polynomial on $\mathbb{C}^{n+1}$.

We claim that there exist $Y_{\ell,1}\in\mathcal{H}_{j+1,k}$ and $Y_{\ell,2}\in\mathcal{H}_{j,k-1}$ such that 
\begin{equation}\label{Alog-9}
z_{\ell}Y=
\begin{cases} 
Y_{\ell,1}+|z|^{2}Y_{\ell,2}, &\text{ if }k\geq 1,\\
Y_{\ell,1}, &\text{ if }k=0, 
\end{cases}
\end{equation} 
where $\ell=1,\cdots,n+1$. In fact, a direct computation gives $\Delta_{\mathbb{C}^{n+1}}(z_{\ell}Y)=4\partial_{\overline{z}_{\ell}}Y=0$ when $k=0$. So, if $k=0$, take $Y_{\ell,1}=z_{\ell}Y\in\mathcal{H}_{j+1,k}$. When $k\geq 1$, since $\Delta_{\mathbb{C}^{n+1}} (\partial_{\overline{z}_{\ell}}Y)=0$ and
\begin{equation*}
\Delta_{\mathbb{C}^{n+1}}\big(|z|^{2}\partial_{\overline z_{\ell}}Y\big)=4(n+j+k)\partial_{\overline z_{\ell}}Y,
\end{equation*}
we have
\begin{equation*}
\Delta_{\mathbb{C}^{n+1}}\Big(z_{\ell}Y-|z|^{2}\frac{\partial_{\overline z_{\ell}}Y}{n+j+k}\Big)=0.
\end{equation*}
So, if $k\geq 1$, take $Y_{\ell,1}=z_{\ell}Y-|z|^{2}\frac{\partial_{\overline z_{\ell}}Y}{n+j+k}\in\mathcal{H}_{j+1,k}$ and $Y_{\ell,2}=\frac{\partial_{\overline z_{\ell}}Y}{n+j+k}\in\mathcal{H}_{j,k-1}$ such that \eqref{Alog-9} holds.

Similarly, there exist $Y_{\ell,3}\in\mathcal{H}_{j,k+1}$ and $Y_{\ell,4}\in \mathcal{H}_{j-1,k}$ such that
\begin{equation}\label{Alog-10}
\overline{z}_{\ell}Y=
\begin{cases}
Y_{\ell,3}+|z|^{2}Y_{\ell,4},&\text{ if }j\geq 1,\\ 
Y_{\ell,3},&\text{ if }j=0,
\end{cases}
\end{equation}
where $Y_{\ell,3}=\overline z_{\ell}Y-|z|^{2}\frac{\partial_{z_{\ell}}Y}{n+j+k}$ and $Y_{\ell,4}=\frac{\partial_{z_{\ell}}Y}{n+j+k}$ when $j\geq 1$. Restricting to the unit sphere $\mathbb{S}^{2n+1}$, we obtain from \eqref{Alog-9} and \eqref{Alog-10} that
\begin{equation*}
\zeta_{\ell}Y=
\begin{cases}
Y_{\ell,1}+Y_{\ell,2},&\text{ if }k\geq 1,\\
Y_{\ell,1},&\text{ if }k=0,
\end{cases}
\quad\overline\zeta_{\ell}Y=
\begin{cases}
Y_{\ell,3}+Y_{\ell,4},&\text{ if }j\geq 1,\\
Y_{\ell,3},&\text{ if }j=0.
\end{cases}
\end{equation*}

Now, we split the discussion into four cases.
 
(1). Case $j\geq 1$ and $k\geq 1$. Under this condition, we have 
\begin{align*}
&\frac{1}{2}\sum_{\ell=1}^{n+1}\big[\langle\mathcal{A}_{\log}(\zeta_{\ell}Y),\zeta_{\ell}Y\rangle+\langle\mathcal{A}_{\log}(\overline\zeta_{\ell}Y),\overline\zeta_{\ell}Y\rangle\big]\\
=&\frac{1}{2}\sum_{\ell=1}^{n+1}\big[a_{j+1,k}^{\prime}\|Y_{\ell,1}\|_{L^{2}(\mathbb{S}^{2n+1})}^{2}+a_{j,k-1}^{\prime}\|Y_{\ell,2}\|_{L^{2}(\mathbb{S}^{2n+1})}^{2}\\
&+a_{j,k+1}^{\prime}\|Y_{\ell,3}\|_{L^{2}(\mathbb{S}^{2n+1})}^{2}+a_{j-1,k}^{\prime}\|Y_{\ell,4}\|_{L^{2}(\mathbb{S}^{2n+1})}^{2}\big]\\
=&\frac{1}{2}\sum_{\ell=1}^{n+1}\big[a_{j+1,k}^{\prime}\|z_{\ell}Y\|_{L^{2}(\mathbb{S}^{2n+1})}^{2}+(a_{j,k-1}^{\prime}-a_{j+1,k}^{\prime})\|Y_{\ell,2}\|_{L^{2}(\mathbb{S}^{2n+1})}^{2}\\
&+a_{j,k+1}^{\prime}\|\overline{z}_{\ell}Y\|_{L^{2}(\mathbb{S}^{2n+1})}^{2}+(a_{j-1,k}^{\prime}-a_{j,k+1}^{\prime})\|Y_{\ell,4}\|_{L^{2}(\mathbb{S}^{2n+1})}^{2}\big]\\
=&\frac{1}{2}(a_{j+1,k}^{\prime}+a_{j,k+1}^{\prime})\|Y\|_{L^{2}(\mathbb{S}^{2n+1})}^{2}+\frac{a_{j,k-1}^{\prime}-a_{j+1,k}^{\prime}}{2}\sum_{\ell=1}^{n+1}\|Y_{\ell,2}\|_{L^{2}(\mathbb{S}^{2n+1})}^{2}\\
&+\frac{a_{j-1,k}^{\prime}-a_{j,k+1}^{\prime}}{2}\sum_{\ell=1}^{n+1}\|Y_{\ell,4}\|_{L^{2}(\mathbb{S}^{2n+1})}^{2}.
\end{align*}
Using the relation between Fischer norm and spherical $L^{2}$-norm, it yields
\begin{gather*}
\sum_{\ell=1}^{n+1}\big\|\partial_{\overline z_{\ell}}Y\big\|_{L^{2}(\mathbb{S}^{2n+1})}^{2}=k(n+j+k)\|Y\|_{L^{2}(\mathbb{S}^{2n+1})}^{2},\\
\sum_{\ell=1}^{n+1}\big\|\partial_{z_{\ell}}Y\big\|_{L^{2}(\mathbb{S}^{2n+1})}^{2}=j(n+j+k)\|Y\|_{L^{2}(\mathbb{S}^{2n+1})}^{2}.
\end{gather*}
Combining these identities gives 
\begin{align}\label{Alog-11}
&\frac{1}{2}\sum_{\ell=1}^{n+1}\big[\langle\mathcal{A}_{\log}(\zeta_{\ell}Y),\zeta_{\ell}Y\rangle+\langle\mathcal{A}_{\log}(\overline\zeta_{\ell}Y),\overline\zeta_{\ell}Y\rangle\big]\nonumber\\
=&\frac{1}{2}\big(a_{j+1,k}^{\prime}+a_{j,k+1}^{\prime}\big)\|Y\|_{L^{2}(\mathbb{S}^{2n+1})}^{2}\nonumber\\
&+\frac{k}{2(n+j+k)}\big(a_{j,k-1}^{\prime}-a_{j+1,k}^{\prime}\big)\|Y\|_{L^{2}(\mathbb{S}^{2n+1})}^{2}\nonumber\\
&+\frac{j}{2(n+j+k)}\big(a_{j-1,k}^{\prime}-a_{j,k+1}^{\prime}\big)\|Y\|_{L^{2}(\mathbb{S}^{2n+1})}^{2}\nonumber\\
=&\frac{\big[(n+j)a_{j+1,k}^{\prime}+ka_{j,k-1}^{\prime}+(n+k)a_{j,k+1}^{\prime}+ja_{j-1,k}^{\prime}\big]}{2(n+j+k)}\|Y\|_{L^{2}(\mathbb{S}^{2n+1})}^{2}.
\end{align}
Set $a:=\frac{n+1}{2}$. Using the fact
\begin{equation}\label{eq-digamma-recurrence}
\psi(t+1)-\psi(t)=\frac{1}{t},
\end{equation}
we have
\begin{align*}
a'_{j+1,k}-a'_{j,k}=&\frac{1}{a+j},\quad a'_{j,k+1}-a'_{j,k}=\frac{1}{a+k},\\
a'_{j,k-1}-a'_{j,k}=&-\frac{1}{a+k-1},\quad a'_{j-1,k}-a'_{j,k}=-\frac{1}{a+j-1}.
\end{align*}
Consequently, \eqref{Alog-11} can be written as
\begin{align*}
&\frac{1}{2}\sum_{\ell=1}^{n+1}\big[\langle\mathcal{A}_{\log}(\zeta_{\ell}Y),\zeta_{\ell}Y\rangle+\langle\mathcal{A}_{\log}(\overline{\zeta}_{\ell}Y),\overline{\zeta}_{\ell}Y\rangle\big]\\
=&\big(a'_{j,k}+D_{j,k}\big)\|Y\|_{L^{2}(\mathbb{S}^{2n+1})}^{2}\\
=&\langle\mathcal{A}_{\log}Y,Y\rangle+D_{j,k}\|Y\|_{L^{2}(\mathbb{S}^{2n+1})}^{2},
\end{align*}
where
\begin{align*}
D_{j,k}:=&\frac{1}{2(n+j+k)}\Big[\frac{n+j}{a+j}-\frac{k}{a+k-1}+\frac{n+k}{a+k}-\frac{j}{a+j-1}\Big]\\
=&\frac{a-1}{2(n+j+k)}\Big[\frac{1}{a+j}+\frac{1}{a+j-1}+\frac{1}{a+k}+\frac{1}{a+k-1}\Big].
\end{align*}
For $j,k\geq 1$, $a+j-1\geq a$, $a+k-1\geq a$, noting that $n+j+k=2a-1+j+k>2(a-1)$, it holds
\begin{equation*}
D_{j,k}\leq\frac{a-1}{2(n+j+k)}\frac{4}{a}=\frac{2(a-1)}{a(n+j+k)}<\frac{1}{a}=\frac{2}{n+1}.
\end{equation*}
Therefore, for any nonzero $Y\in\mathcal{H}_{j,k}$ with $j,k\geq 1$,
\begin{align}\label{Alog-12}
&\frac{1}{2}\sum_{\ell=1}^{n+1}\big[\langle\mathcal{A}_{\log}(\zeta_{\ell} Y),\zeta_{\ell} Y\rangle+\langle\mathcal{A}_{\log}(\overline{\zeta}_{\ell}Y),\overline{\zeta}_{\ell}Y\rangle\big]\nonumber\\
<&\langle\mathcal{A}_{\log}Y,Y\rangle+\frac{2}{n+1}\|Y\|_{L^{2}(\mathbb{S}^{2n+1})}^{2}.
\end{align}
 
(2). Case $j\geq 1$ and $k=0$. Since 
$\zeta_{\ell}Y\in\mathcal{H}_{j+1,k}$, analogous to \eqref{Alog-11}, it holds 
\begin{align*}
&\frac{1}{2}\sum_{\ell=1}^{n+1}\big[\langle\mathcal{A}_{\log}(\zeta_{\ell} Y),\zeta_{\ell}Y\rangle
+\langle\mathcal{A}_{\log}(\overline{\zeta}_{\ell}Y),\overline{\zeta}_{\ell} Y\rangle\big]\\
=&\frac{1}{2}\Big[a'_{j+1,0}+a'_{j,1}+\frac{j}{n+j}\big(a'_{j-1,0}-a'_{j,1}\big)\Big]\|Y\|_{L^{2}(\mathbb{S}^{2n+1})}^{2}\\
=&\big(a'_{j,0}+D_{j,0}\big)\|Y\|_{L^{2}(\mathbb{S}^{2n+1})}^{2},
\end{align*}
where $D_{j,0}=\frac{2a^{2}+2aj-2a-j}{2a(a+j)(a+j-1)}$. A direct calculation yields
\begin{equation*}
\frac{1}{a}-D_{j,0}=\frac{j(2a+2j-1)}{2a(a+j)(a+j-1)}>0.
\end{equation*}
Hence strict inequality \eqref{Alog-12} holds for any nonzero $Y\in\mathcal{H}_{j,0}$ with $j\geq 1$.

(3). Case $j=0$ and $k\geq 1$. Similar to Case (2), we also prove that strict inequality \eqref{Alog-12} holds for any nonzero $Y\in\mathcal{H}_{0,k}$ with $k\geq 1$.

(4). Case $j=k=0$. In this case $Y$ is constant, and $\zeta_{\ell}Y\in\mathcal{H}_{1,0}$, $\overline{\zeta}_{\ell}Y\in\mathcal{H}_{0,1}$. It follows from \eqref{eq-ajk-prime} and \eqref{eq-digamma-recurrence} that
\begin{equation*}
a'_{1,0}=a'_{0,1}=a'_{0,0}+\frac{1}{a}=a'_{0,0}+\frac{2}{n+1},
\end{equation*}
where $a'_{0,0}=2\psi(\frac{n+1}{2})$. Thus, for any $Y\in\mathcal{H}_{0,0}$, we arrive at
\begin{align*}
\frac{1}{2}\sum_{\ell=1}^{n+1}\big[\langle\mathcal{A}_{\log}(\zeta_{\ell} Y),\zeta_{\ell}Y\rangle+\langle\mathcal{A}_{\log}(\overline{\zeta}_{\ell} Y),\overline{\zeta}_{\ell}Y\rangle\big]
=&\Big(a'_{0,0}+\frac{2}{n+1}\Big)\|Y\|_{L^{2}(\mathbb{S}^{2n+1})}^{2}\\
=&\langle\mathcal{A}_{\log}Y,Y\rangle+\frac{2}{n+1}\|Y\|_{L^{2}(\mathbb{S}^{2n+1})}^{2}.
\end{align*}

Combining the above four cases, we complete the proof of \eqref{eq-upper-multip-full} and prove that the equality holds if and only if $F\in\mathcal{H}_{0,0}$, which implies that $F\equiv C$ is a constant.
\end{proof}

Now, we are ready to finish the proof of Theorem \ref{thm-classification sphere}. 
 
\textbf{Proof of Theorem \ref{thm-classification sphere}.} Without loss of generality, assume that $\|F\|_{L^{2}(\mathbb{S}^{2n+1})}\neq 0$. We complete the proof in three steps.

\textit{Step 1.} We show that every real extremal function $F$ of \eqref{eq-extre-problem-sphere} does not change sign.

By the integral representation \eqref{eq-Alog-integral} and the elementary inequality
\begin{equation*}
\big||F(\zeta)|-|F(\zeta')|\big|\leq|F(\zeta)-F(\zeta')|,
\end{equation*}
we have $\mathcal{J}_{S}(|F|)\leq \mathcal{J}_{S}(F)$. Since $F$ is an extremal function, it holds
\begin{equation*}
\iint_{\mathbb{S}^{2n+1}\times\mathbb{S}^{2n+1}}\frac{|F(\zeta)-F(\zeta')|^{2}}{|1-\zeta\cdot\overline{\zeta'}|^{\frac{Q}{2}}}d\zeta d\zeta'=\iint_{\mathbb{S}^{2n+1}\times\mathbb{S}^{2n+1}}\frac{\big||F(\zeta)|-|F(\zeta')|\big|^{2}}{|1-\zeta\cdot\overline{\zeta'}|^{\frac{Q}{2}}}d\zeta d\zeta',
\end{equation*}
which implies that 
\begin{equation*}
|F(\zeta)-F(\zeta')|=\big||F(\zeta)|-|F(\zeta')|\big|
\end{equation*}
for almost every pair $(\zeta,\zeta')$. Hence, $F$ does not change sign. 

Without loss of generality, we may assume $F\geq 0$.

\textit{Step 2.} We show that $F$ is positive everywhere.

In fact, the minimizer $F$ satisfies the Euler-Lagrange equation
\begin{equation*}
\mathcal{A}_{\log}F=\frac{1}{n+1}F\ln\Big(\frac{|F|^{2}}{\|F\|_{L^{2}(\mathbb{S}^{2n+1})}^{2}}\Big)+B_{n,S}F,
\end{equation*}
which is equivalent to
\begin{equation}\label{Alog-15}
\frac{\Gamma^{2}(\frac{n+1}{2})}{2\pi^{n+1}} \int_{\mathbb{S}^{2n+1}}\frac{F(\zeta)-F(\zeta')}{|1-\zeta\cdot\overline{\zeta'}|^{\frac{Q}{2}}}d\zeta'=\frac{1}{n+1} F\ln\Big(\frac{\omega_{2n+1}|F|^{2}}{\|F\|_{L^{2}(\mathbb{S}^{2n+1})}^{2}}\Big)
\end{equation}

Suppose, for contradiction, that $F(\zeta_0)=0$ for some $\zeta_0\in\mathbb{S}^{2n+1}$. As $\zeta\to \zeta_{0}$, we have
\begin{equation*}
F\ln\Big(\frac{\omega_{2n+1}|F|^{2}}{\|F\|_{L^{2}(\mathbb{S}^{2n+1})}^{2}}\Big)\Big|_{\zeta=\zeta_{0}}=0
\end{equation*}
in the sense that $\lim_{x\to 0^+}x\ln(x^{2})=0$. Substituting it into \eqref{Alog-15} leads to
\begin{equation*}
\int_{\mathbb{S}^{2n+1}}\frac{F(\zeta')}{|1-\zeta\cdot\overline{\zeta'}|^{\frac{Q}{2}}}d\zeta'=0,
\end{equation*}
which implies $F\equiv 0$. This contradicts the hypothesis $\|F\|_{L^{2}(\mathbb{S}^{2n+1})}\neq 0$.

\textit{Step 3.} Complete the proof.

For any nonnegative extremal $F\in L^{2}(\mathbb{S}^{2n+1})$ with $\|F\|_{L^{2}(\mathbb{S}^{2n+1})}\neq 0$, $F$ is a positive function. By the argument in Appendix B of \cite{FL2012}, we deduce that there exists a CR conformal automorphism $\tau\in\mathrm{Aut}_{CR}(\mathbb{S}^{2n+1})$ such that
\begin{equation*}
F_{\tau}(\zeta)=|J_{\tau}(\zeta)|^{\frac{1}{2}}F(\tau(\zeta))
\end{equation*}
satisfies
\begin{equation*}
\int_{\mathbb{S}^{2n+1}} \zeta_{\ell} |F_{\tau}(\zeta)|^{2}d\zeta=0,\quad\ell=1,\ldots,n+1,
\end{equation*}
where $J_{\tau}$ is the Jacobian of $\tau$. 
Moreover, by Proposition \ref{pro-sharp-log-sobo} and the intertwining relation of $\mathcal{A}_{\log}$ and $\mathcal{L}_{\log}^{H}$, we find that the functional $\mathcal{J}_{S}$ is invariant under the CR conformal automorphism $\tau$. So, $F_{\tau}(\zeta)$ is a positive extremal function of \eqref{eq-extre-problem-sphere} and satisfies the condition of Proposition \ref{pro-center-extre}, which implies $F_{\tau}\equiv C$. By the formula about $J_{\tau}$ given in \cite{BFM2013} (see (1.14) of \cite{BFM2013}), we complete the proof.\qed

\subsection{Classification of the extremal functions for the logarithmic Sobolev inequality on \texorpdfstring{$\mathbb{H}^{n}$}{ H\^{n}} } 

First, we will establish the equivalence of $\mathcal{L}_{\log}^{H}$ and $\mathcal{A}_{\log}$ and the equivalence between function spaces $H_{\log}(\mathbb{H}^{n})$ and $H_{\log}(\mathbb{S}^{2n+1})$.

Differentiating both sides of \eqref{eq-conformal-s} at $s=0^+$, one has
\begin{proposition}\label{pro-conformal-log}
Let $F\in C_{0}^{\infty}(\mathbb{S}^{2n+1}\setminus\mathscr{S})$ with $\mathscr{S}=(0,\cdots,0,-1)$, and $f(\xi)=J_{\mathcal{C}}(\xi)^{\frac{1}{2}} F(\mathcal{C}(\xi))$. Then
\begin{equation}\label{eq-conformal-Alog}
J_{\mathcal{C}}^{\frac{1}{2}}(\mathcal{A}_{\log}F)\circ\mathcal{C}
=\mathcal{L}_{\log}^{H}f-\frac{1}{n+1}(\ln J_{\mathcal{C}})f-(\ln(2))\frac{2n+1}{n+1}f.
\end{equation}
\end{proposition}

\begin{proof}
Rewrite \eqref{eq-conformal-s} as
\begin{equation}\label{Alog-4}
\mathcal{L}_{s}\big(J_{\mathcal{C}}^{-\frac{s}{2n+2}}f\big)=2^{\frac{2n+1}{n+1}s}J_{\mathcal{C}}^{\frac{1}{2}+\frac{s}{2n+2}}
(\mathcal{A}_{2s}F)\circ\mathcal{C}.
\end{equation}
The derivative of the right side in \eqref{Alog-4} is
\begin{align}\label{Alog-5}
&\frac{d}{ds}\Big[2^{\frac{2n+1}{n+1}s}J_{\mathcal{C}}^{\frac{1}{2}+\frac{s}{2n+2}}(\mathcal{A}_{2s}F)\circ\mathcal{C}\Big]\Big|_{s=0^+}\nonumber\\
=&(\ln(2))\frac{2n+1}{n+1}f+\frac{1}{2n+2}(\ln J_{\mathcal{C}})f+J_{\mathcal{C}}^{\frac{1}{2}}(\mathcal{A}_{\log}F)\circ\mathcal{C}.
\end{align}

Observe that
\begin{equation*}
\frac{\mathcal{L}_{s}\big(J_{\mathcal{C}}^{-\frac{s}{2n+2}}f\big)-f}s= \frac{\mathcal{L}_{s}-I}{s}\big(J_{\mathcal{C}}^{-\frac{s}{2n+2}}f\big)+ \frac{1}{s}\big[\big(J_{\mathcal{C}}^{-\frac{s}{2n+2}}f\big)-f\big].
\end{equation*}
Letting $s\to 0^{+}$, it holds
\begin{align*}
\Big[\frac{\mathcal{L}_{s}-I}{s}\big(J_{\mathcal{C}}^{-\frac{s}{2n+2}}f\big)\Big]^{\widehat{}}=&\sum_{k=0}^{+\infty}\frac{(2|\lambda|)^{s} \frac{\Gamma(\frac{2k+n+1+s}{2})}{\Gamma(\frac{2k+n+1-s}{2})}-1}{s}\widehat{\big(J_{\mathcal{C}}^{-\frac{s}{2n+2}}f\big)}P_{k}(\lambda)\\
\to&\sum_{k=0}^{+\infty} E_{k}^{\lambda}\hat{f}(\lambda)P_{k}(\lambda) =\widehat{\mathcal{L}_{\log}^{H}f}\quad \text{ in }L^{2}(\mathbb{H}^{n}),
\end{align*}
we arrive at
\begin{equation}\label{Alog-7}
\lim_{s\to 0^{+}}\frac{\mathcal{L}_{s}-I}{s}\big(J_{\mathcal{C}}^{-\frac{s}{2n+2}}f\big)=\mathcal{L}_{\log}^{H}f.
\end{equation}
Moreover, noting that 
\begin{equation*}
\lim_{s\to 0^{+}}\frac{1}{s}\big[\big(J_{\mathcal{C}}^{-\frac{s}{2n+2}}f\big)-f\big]=-\frac{1}{2n+2}(\ln J_{\mathcal{C}})f 
\end{equation*}
and combining \eqref{Alog-5}-\eqref{Alog-7}, we differentiate both sides of \eqref{Alog-4} at $s=0^{+}$ and then get \eqref{eq-conformal-Alog}.
\end{proof}

For any $F\in C_{0}^{\infty}(\mathbb{S}^{2n+1}\setminus\mathscr{S})$, and $f(\xi)=J_{\mathcal{C}}(\xi)^{\frac{1}{2}}F(\mathcal{C}(\xi))$, we have $\|F\|_{L^{2}(\mathbb{S}^{2n+1})}=\|f\|_{L^{2}(\mathbb{H}^{n})}$, and
\begin{align*}
\int_{\mathbb{S}^{2n+1}}|F|^{2}\ln(|F|^{2})d\zeta
=&\int_{\mathbb{H}^{n}}|f|^{2}\ln\big(J_{\mathcal{C}}^{-1}|f|^{2} \big)d\xi\\
=&\int_{\mathbb{H}^{n}}|f|^{2}\ln(|f|^{2})d\xi-\int_{\mathbb{H}^{n}}|f|^{2}\ln (J_{\mathcal{C}})d\xi.
\end{align*}
Using \eqref{eq-conformal-Alog} it yields
\begin{equation*}
\langle\mathcal{A}_{\log}F,F\rangle=\langle\mathcal{L}_{\log}^{H}f,f\rangle-\frac{1}{n+1}\int_{\mathbb{H}^{n}}|f|^{2}\ln(J_{\mathcal{C}})d\xi-(\ln(2))\frac{2n+1}{n+1}\|f\|_{L^{2}(\mathbb{H}^{n})}^{2}.
\end{equation*}
This shows that logarithmic Sobolev inequality \eqref{eq-Log-Sobolev-ineq} is equivalent to logarithmic Sobolev inequality \eqref{eq-LSI-sphere} and 
\begin{equation}\label{equiv-3}
\mathcal{J}(f)=\mathcal{J}_{S}(F).
\end{equation}

Define
\begin{equation*}
\mathcal{D}_{\log}(\mathbb{H}^{n})=\Big\{f=J_{\mathcal{C}}^{\frac{1}{2}}(F\circ\mathcal{C}):F\in H_{\log}(\mathbb{S}^{2n+1})\Big\}.
\end{equation*}
For each $f\in\mathcal{D}_{\log}(\mathbb{H}^{n})$, the corresponding function $F$ is uniquely determined up to equality almost everywhere by the inverse Cayley pullback
\begin{equation*}
F=\big(J_{\mathcal{C}}^{-\frac{1}{2}}f\big)\circ\mathcal{C}^{-1},
\end{equation*}
that is,
\begin{equation*}
F(\zeta)=J_{\mathcal{C}}\big(\mathcal{C}^{-1}(\zeta)\big)^{-\frac{1}{2}}f\big(\mathcal{C}^{-1}(\zeta)\big)\quad\text{for almost every }\zeta\in\mathbb{S}^{2n+1}.
\end{equation*}
We equip $\mathcal{D}_{\log}(\mathbb{H}^{n})$ with the well-defined norm
\begin{equation*}
\|f\|_{D,\log}:=\Big\|\big(J_{\mathcal{C}}^{-\frac{1}{2}}f\big)\circ\mathcal{C}^{-1}\Big\|_{S,\log}=\|F\|_{S,\log}.
\end{equation*}
We have
\begin{proposition}\label{pro-equiv-func-space}
$H_{\log}(\mathbb{H}^{n})\subseteq\mathcal{D}_{\log}(\mathbb{H}^{n})$.
\end{proposition}

\begin{proof}
By the definition of $\mathcal{D}_{\log}(\mathbb{H}^{n})$, we know that $\mathcal{D}_{\log}(\mathbb{H}^{n})$ is equivalent to $H_{\log}(\mathbb{S}^{2n+1})$ under the Cayley transformation. Since $H_{\log}(\mathbb{S}^{2n+1})$ is the closure of $C_{0}^{\infty}(\mathbb{S}^{2n+1}\setminus\mathscr{S})$ under the norm $\|\cdot\|_{S,\log}$ (see Proposition \ref{pro-dense-sphere}), $\mathcal{D}_{\log}(\mathbb{H}^{n})$ is the closure of $C_{0}^{\infty}(\mathbb{H}^{n})$ under the norm $\|\cdot\|_{D,\log}$. 

Since
\begin{align*}
\|F\|_{S,\log}^{2}=&\frac{\Gamma^{2}(\frac{n+1}{2})}{4\pi^{n+1}}\iint_{\mathbb{S}^{2n+1}\times\mathbb{S}^{2n+1}}\frac{|F(\zeta)-F(\zeta')|^{2}}{|1-\zeta\cdot\overline{\zeta'}|^{\frac{Q}{2}}}d\zeta d\zeta'+\|F\|_{L^{2}(\mathbb{S}^{2n+1})}^{2}\\
=&\langle\mathcal{A}_{\log}F,F\rangle+\Big(1-2\psi\big(\frac{n+1}{2}\big)\Big)\|F\|_{L^{2}(\mathbb{S}^{2n+1})}^{2}\\
=&\langle\mathcal{L}_{\log}^{H}f,f\rangle+\int_{\mathbb{H}^{n}}|f|^{2}\ln\Big(\big(1+\frac{1}{4}|z|^{2}\big)^{2}+t^{2}\Big)d\xi\\
&+\Big(1-2\psi\big(\frac{n+1}{2}\big)-\ln(4)\Big)\|f\|_{L^{2}(\mathbb{H}^{n})}^{2}=\|f\|_{D,\log}^{2},
\end{align*}
we have
\begin{align*}
\|f\|_{D,\log}^{2}\leq&\big|\langle\mathcal{L}_{\log}^{H}f,f\rangle\big| 
+K_{2}\int_{\mathbb{H}^{n}}|f|^{2}\ln\Big(e+\big(1+\frac{1}{4}|z|^{2}\big)^{2}+t^{2}\Big)d\xi\\
\leq&(K_{2}+1)\|f\|_{\log}^{2},
\end{align*}
with $K_{2}=2+2\psi(\frac{n+1}{2})+\ln(4)$, which implies that
\begin{equation*}
H_{\log}(\mathbb{H}^{n})=\overline{C_{0}^{\infty} (\mathbb{H}^{n})}^{\|\cdot\|_{\log}}\subseteq\overline{C_{0}^{\infty} (\mathbb{H}^{n})}^{\|\cdot\|_{D,\log}}=\mathcal{D}_{\log}(\mathbb{H}^{n}).
\end{equation*}
\end{proof}

We have the following classification result for the extremal function of logarithmic Sobolev inequality.
\begin{proposition}\label{pro-classification-Hn}
If $f\in H_{\log}(\mathbb{H}^{n})$ is a minimizer of \eqref{eq-extrem-problem-Hn}, then $f$ must be of the form 
\begin{equation}\label{eq-final-logsobo-extre}
f(\xi)=a\varphi_{\lambda,\eta}(\xi),
\end{equation}
for some $a\in\mathbb{R}\setminus\{0\}$, $\lambda>0$ and $\xi, \eta\in\mathbb{H}^{n}$.
\end{proposition}
\begin{proof}
Assume that $f\in H_{\log}(\mathbb{H}^{n})$ is a minimizer of \eqref{eq-extrem-problem-Hn}, it follows from Proposition \ref{pro-equiv-func-space} that $f\in \mathcal{D}_{\log}(\mathbb{H}^{n})$ and 
\begin{equation*}
F(\zeta)=J_{\mathcal{C}}^{-\frac{1}{2}}f(\mathcal{C}^{-1}(\zeta))\in H_{\log}(\mathbb{S}^{2n+1}).
\end{equation*}
Moreover, from \eqref{equiv-3}, we know that $F$ is a minimizer of \eqref{eq-extre-problem-sphere}. Applying the result of Theorem \ref{thm-classification sphere}, we obtain that $f$ must be of the form \eqref{eq-final-logsobo-extre}.
\end{proof}

\section{The logarithmic Hardy inequality}\label{sec-log-hardy-inequality}

We first recall a family of Hardy inequalities for $\mathcal{L}_{s}$ established by Roncal and Thangavelu \cite{RT2016}.

Let $0<s<1$ and $\lambda>0$. For any function $f\in W^{s,2}(\mathbb{H}^{n})$, the following Hardy inequality holds
\begin{equation}\label{eq-hardy-inequal-hn}
\langle\mathcal{L}_{s}f,f\rangle\geq (4\lambda)^{s}\frac{\Gamma^{2}(\frac{n+1+s}{2})}{\Gamma^{2}(\frac{n+1-s}{2})}\int_{\mathbb{H}^{n}}\frac{|f(\xi)|^{2}}{((\lambda+\frac{1}{4}|z|^{2})^{2}+t^{2})^{s}}d\xi.
\end{equation}
Write
\begin{equation}\label{def-Hs-f} 
\mathcal{H}_{s}[f]:=\langle\mathcal{L}_{s}f,f\rangle-(4\lambda)^{s}\frac{\Gamma^{2}(\frac{n+1+s}{2})}{\Gamma^{2}(\frac{n+1-s}{2})}\int_{\mathbb{H}^{n}}\frac{|f(\xi)|^{2}}{((\lambda+\frac{1}{4}|z|^{2})^{2}+t^{2})^{s}}d\xi.
\end{equation}
Roncal and Thangavelu \cite{RT2016} also established that, if $f\in C_{0}^{\infty}(\mathbb{H}^{n})$ and $g(\xi)=\frac{f(\xi)}{u_{-s,\lambda}(\xi)}$, then
\begin{equation}\label{eq-ground-state}
\mathcal{H}_{s}[f]=\frac{C_{Q,s}}{2}\iint_{\mathbb{H}^{n}\times \mathbb{H}^{n}}\frac{|g(\xi)-g(\eta)|^{2}}{|\eta^{-1}\circ\xi|^{Q+2s}}u_{-s,\lambda}(\xi)u_{-s,\lambda}(\eta)d\xi d\eta,
\end{equation}
where 
\begin{equation*}
u_{-s,\lambda}(\xi)=\Big((\lambda+\frac{1}{4}|z|^{2})^{2}+t^{2}\Big)^{\frac{2s-Q}{4}}.
\end{equation*}
These implied that equality of \eqref{eq-hardy-inequal-hn} holds if and only if $f(\xi)=cu_{-s,\lambda}(\xi)$ for some constant $c$.

Differentiating \eqref{eq-hardy-inequal-hn} at $s=0^{+}$, we have
\begin{proposition}[Logarithmic Hardy inequality]\label{pro-hardy}
For every $f\in H_{\log}(\mathbb{H}^{n})$, the following logarithmic Hardy inequality holds
\begin{align}\label{eq-log-hardy-ineq-1}
\langle\mathcal{L}_{\log}^{H}f,f\rangle\geq&\frac{1}{n+1}\int_{\mathbb{H}^{n}} |f(\xi)|^{2}\ln|u_{0,\lambda}(\xi)|^{2}d\xi\nonumber\\
&+\Big(\ln(4\lambda)+2\psi\big(\frac{n+1}{2}\big)\Big)\int_{\mathbb{H}^{n}}|f(\xi)|^{2}d\xi. 
\end{align}
Moreover, $\frac{1}{n+1}$ is sharp, and
\begin{equation*}
f(\xi)={u_{0,\lambda}(\xi)}=\Big(\big(\lambda+\frac{1}{4}|z|^{2}\big)^{2}+t^{2}\Big)^{-\frac{Q}{4}}
\end{equation*}
are a family of extremal functions with $\lambda>0$.
\end{proposition}

\begin{proof}
The proof of inequality \eqref{eq-log-hardy-ineq-1} is similar to that of Proposition \ref{Pro-Log-Sobo-ineq}. We only need to show the constant $\frac{1}{n+1}$ is sharp.

In fact, for $\lambda>0$, by
\begin{equation*}
u_{0,\lambda}(\xi)=\Big(\big(\lambda+\frac{1}{4}|z|^{2}\big)^{2}+t^{2}\Big)^{-\frac{Q}{4}}=\lambda^{-\frac{Q}{4}}(1/\sqrt{\lambda})^{\frac{Q}{2}}\varphi_{0}(\delta_{1/\sqrt{\lambda}}(\xi)),
\end{equation*}
we can check that $u_{0,\lambda}(\xi)$ is an extremal function of logarithmic Sobolev inequality \eqref{eq-Log-Sobolev-ineq} and then satisfies the identity \eqref{eq-extremal-log-sobolev}, i.e.,
\begin{equation*}
\langle\mathcal{L}_{\log}^{H}u_{0,\lambda},u_{0,\lambda}\rangle=\frac{1}{n+1}\int_{\mathbb{H}^{n}}|u_{0,\lambda}|^{2}\ln\Big(\frac{|u_{0,\lambda}|^{2}}{\|u_{0,\lambda}\|_{L^{2}(\mathbb{H}^{n})}^{2}}\Big)d\xi+B_{n}\|u_{0,\lambda}\|_{L^{2}(\mathbb{H}^{n})}^{2}.
\end{equation*}
Because of
\begin{equation*}
\int_{\mathbb{H}^{n}}|u_{0,\lambda}(\xi)|^{2}d\xi=\lambda^{-\frac{Q}{2}}\frac{\omega_{2n+1}}{2}
\end{equation*}
and \eqref{eq-Bn-def}, we have
\begin{align*}
\langle\mathcal{L}_{\log}^{H}u_{0,\lambda},u_{0,\lambda}\rangle=&\frac{1}{n+1}\int_{\mathbb{H}^{n}}|u_{0,\lambda}|^{2}\ln |u_{0,\lambda}|^{2}d\xi\\
&+\Big(\ln(4\lambda)+2\psi\big(\frac{n+1}{2}\big)\Big)\|u_{0,\lambda}\|_{L^{2}(\mathbb{H}^{n})}^{2},
\end{align*}
which shows that $u_{0,\lambda}(\xi)$ is an extremal and the constant $\frac{1}{n+1}$ is sharp.
\end{proof}

Next, by the method of differentiation, we can obtain a ground state representation for $\mathcal{L}_{\log}^{H}$, which characterizes the extremal functions of the logarithmic Hardy inequality \eqref{eq-log-hardy-ineq-1}.

\begin{theorem}[Ground state representation]\label{the-log-ground-state}
For any $f\in C_{0}^{\infty}(\mathbb{H}^{n})$, it holds
\begin{align}\label{eq-log-ground-state-rep}
&\langle\mathcal{L}_{\log}^{H}f,f\rangle+\int_{\mathbb{H}^{n}}|f(\xi)|^{2}\ln\Big(\big(\lambda+\frac{1}{4}|z|^{2}\big)^{2}+t^{2}\Big)d\xi\nonumber\\
&-\Big[\ln(4\lambda)+2\psi\big(\frac{n+1}{2}\big)\Big]\|f\|_{L^{2}(\mathbb{H}^{n})}^{2}\nonumber\\
=&\frac{C_{Q}}{2}\iint_{\mathbb{H}^{n}\times\mathbb{H}^{n}}\frac{|g_{0}(\xi)-g_{0}(\eta)|^{2}}{|\eta^{-1}\circ\xi|^{Q}}u_{0,\lambda}(\xi)u_{0,\lambda}(\eta)d\eta d\xi,
\end{align}
where $g_{0}(\xi)=\frac{f(\xi)}{u_{0,\lambda}(\xi)}$. Moreover, equality in \eqref{eq-log-hardy-ineq-1} holds if and only if $f(\xi)=cu_{0,\lambda}(\xi)$ for some constant $c$.
\end{theorem}

\begin{proof}
Obviously, the left hand side of \eqref{eq-log-ground-state-rep} equals $\displaystyle\lim_{s\to 0^{+}}\frac{1}{s}\mathcal{H}_{s}[f]$, where $\mathcal{H}_{s}[f]$ is defined in \eqref{def-Hs-f}. By \eqref{eq-ground-state}, we will discuss the limit 
\begin{equation*}
\lim_{s\to 0^{+}}\frac{1}{s}\frac{C_{Q,s}}{2}\iint_{\mathbb{H}^{n}\times \mathbb{H}^{n}}\frac{|g_{s}(\xi)-g_{s}(\eta)|^{2}}{|\eta^{-1}\circ\xi|^{Q+2s}} u_{-s,\lambda}(\xi)u_{-s,\lambda}(\eta)d\xi d\eta,
\end{equation*}
where $g_{s}(\xi)=\frac{f(\xi)}{u_{-s,\lambda}(\xi)}$, and get the right hand side of \eqref{eq-log-ground-state-rep}. According to \eqref{eq-lim-CQs-CQ}, we want to show
\begin{align}\label{eq-lim-ground-state}
&\lim_{s\to 0^{+}}\iint_{\mathbb{H}^{n}\times\mathbb{H}^{n}}\frac{|g_{s}(\xi)-g_{s}(\eta)|^{2}}{|\eta^{-1}\circ\xi|^{Q+2s}}u_{-s,\lambda}(\xi)u_{-s,\lambda}(\eta)d\xi d\eta\nonumber\\
=&\iint_{\mathbb{H}^{n}\times\mathbb{H}^{n}}\frac{|g_{0}(\xi)-g_{0}(\eta)|^{2}}{|\eta^{-1}\circ\xi|^{Q}}u_{0,\lambda}(\xi)u_{0,\lambda}(\eta)d\eta d\xi.
\end{align}

In fact, suppose $\mathrm{supp}(f)\subset B_{H}(R)$ for some $R>1$, then
\begin{equation}\label{eq-I-II}
\iint_{\mathbb{H}^{n}\times\mathbb{H}^{n}}\frac{|g_{s}(\xi)-g_{s}(\eta)|^{2}}{|\eta^{-1}\circ\xi|^{Q+2s}}u_{-s,\lambda}(\xi)u_{-s,\lambda}(\eta)d\xi d\eta :=\mathrm{I}_{51}+\mathrm{I}_{52},
\end{equation}
where
\begin{gather*}
\mathrm{I}_{51}=\iint_{B_{H}(R)\times B_{H}(R)}\frac{|g_{s}(\xi)-g_{s}(\eta)|^{2}}{|\eta^{-1}\circ\xi|^{Q+2s}}u_{-s,\lambda}(\xi)u_{-s,\lambda}(\eta)d\xi d\eta,\\
\mathrm{I}_{52}=2\int_{B_{H}(R)^{C}}d\xi\int_{B_{H}(R)}\frac{|g_{s}(\eta)|^{2}}{|\eta^{-1}\circ\xi|^{Q+2s}}u_{-s,\lambda}(\xi)u_{-s,\lambda}(\eta)d\eta.
\end{gather*}

Fix $s_{0}\in(0,1)$. There exists a constant $C=C(R)>0$ such that
\begin{equation*}
|g_{s}(\xi)-g_{s}(\eta)|\leq C|\eta^{-1}\circ\xi|
\end{equation*}
uniformly for $0<s\leq s_{0}$ and $\xi,\eta\in B_{H}(R)$. Hence, 
\begin{equation*}
\mathrm{I}_{51}\leq C\iint_{B_{H}(R)\times B_{H}(R)}\frac{|\eta^{-1}\circ\xi|^{2}}{|\eta^{-1}\circ\xi|^{Q+2s}}u_{-s,\lambda}(\xi)u_{-s,\lambda}(\eta)d\xi d\eta < +\infty.
\end{equation*}
Furthermore, by the dominated convergence theorem, we arrive at
\begin{equation}\label{eq-I51-bound}
\lim_{s\to 0^{+}}\mathrm{I}_{51}=\iint_{B_{H}(R)\times B_{H}(R)}\frac{|g_{0}(\xi)-g_{0}(\eta)|^{2}}{|\eta^{-1}\circ\xi|^{Q}}u_{0,\lambda}(\xi)u_{0,\lambda}(\eta)d\xi d\eta.
\end{equation}

Decompose $\mathrm{I}_{52}=\mathrm{I}_{53}+\mathrm{I}_{54}$, where
\begin{gather*}
\mathrm{I}_{53}=2\int_{R\leq|\xi|\leq 2R} d\xi\int_{B_{H}(R)}\frac{|g_{s}(\eta)|^{2}}{|\eta^{-1}\circ\xi|^{Q+2s}}u_{-s,\lambda}(\xi)u_{-s,\lambda}(\eta)d\eta,\\
\mathrm{I}_{54}=2\int_{|\xi|>2R} d\xi\int_{B_{H}(R)}\frac{|g_{s}(\eta)|^{2}}{|\eta^{-1}\circ\xi|^{Q+2s}}u_{-s,\lambda}(\xi)u_{-s,\lambda}(\eta)d\eta.
\end{gather*}
Noting $g_{s}(\xi)=0$ for $R\leq|\xi|\leq 2R$, we repeat the proof for $\mathrm{I}_{51}$ and get
\begin{equation}\label{eq-I53}
\lim_{s\to 0^{+}}\mathrm{I}_{53}=2\int_{R\leq|\xi|\leq 2R}d\xi\int_{B_{H}(R)}\frac{|g_{0}(\eta)|^{2}}{|\eta^{-1}\circ\xi|^{Q}}u_{0,\lambda}(\xi)u_{0,\lambda}(\eta)d\eta. 
\end{equation}
Since $|\eta^{-1}\circ\xi|\geq|\xi|-|\eta|\geq\frac{|\xi|}{2}$ for any $|\xi|>2R$ and $|\eta|<R$, it holds uniformly for $0<s<s_{0}$ that
\begin{equation*}
\mathrm{I}_{54}\leq C\int_{|\xi|>2R}d\xi\int_{B_{H}(R)}\frac{|g_{s}(\eta)|^{2}}{|\xi|^{Q+2s}}u_{-s,\lambda}(\xi)u_{-s,\lambda}(\eta)d\eta<C_{1}<+\infty.
\end{equation*}
So, we deduce by the dominated convergence theorem that
\begin{equation}\label{eq-domin-conver}
\lim_{s\to 0^{+}}\mathrm{I}_{54}=2\int_{|\xi|>2R}d\xi\int_{B_{H}(R)}\frac{|g_{0}(\eta)|^{2}}{|\eta^{-1}\circ\xi|^{Q}}u_{0,\lambda}(\xi)u_{0,\lambda}(\eta)d\eta.
\end{equation}
Combining \eqref{eq-I-II}, \eqref{eq-I51-bound}, \eqref{eq-I53} and \eqref{eq-domin-conver}, we get \eqref{eq-lim-ground-state} and then obtain \eqref{eq-log-ground-state-rep}.

Moreover, if equality in \eqref{eq-log-hardy-ineq-1} holds, then the left hand side of \eqref{eq-log-ground-state-rep} equals zero. Since the right hand side of \eqref{eq-log-ground-state-rep} is nonnegative, we know that $f=cu_{0,\lambda}$ for some constant $c$. On the other hand, the sufficiency is proved in Proposition \ref{pro-hardy}. We complete the proof.
\end{proof}

\textbf{The proof of Theorem \ref{thm-log-hardy}.} 
Combining Proposition \ref{pro-hardy} and Theorem \ref{the-log-ground-state}, we get the sharp logarithmic Hardy inequality \eqref{eq-log-hardy-ineq} and classify all extremal functions.

When $\lambda=1$, the results of Proposition \ref{pro-hardy} and Theorem \ref{the-log-ground-state} reduce to
\begin{align*}
&\langle\mathcal{L}_{\log}^{H}f,f\rangle+\int_{\mathbb{H}^{n}}|f(\xi)|^{2}\ln\Big(\big(1+\frac{1}{4}|z|^{2}\big)^{2}+t^{2}\Big)d\xi\\
=&\langle\mathcal{L}_{\log}^{H}f,f\rangle-\frac{1}{n+1} \int_{\mathbb{H}^{n}}|f(\xi)|^{2}\ln(\varphi_{0}^{2})d\xi\\
\geq&\Big(\ln(4)+2\psi\big(\frac{n+1}{2}\big)\Big)\int_{\mathbb{H}^{n}}|f(\xi)|^{2}d\xi.
\end{align*}
Moreover, equality holds if and only if $f(\xi)=c\varphi_{0}(\xi)$.

The preceding result confirms that the first eigenvalue of $\mathcal{L}_{\log}^{H} -\frac{1}{n+1}\ln(\varphi_{0}^{2})$ is $\ln(4)+2\psi(\frac{n+1}{2})$ and the corresponding eigenspace is spanned by $\varphi_{0}(\xi)$.
\qed

\section{ Spectrum of \texorpdfstring{$\mathcal{L}_{\log}^{H}-\frac{1}{n+1}\ln(\varphi_{0}^{2})$}{L\_{log}\^{H}-1/(n+1)ln(phi\_{0}\^{2})}}\label{sec-spectrum-spectral}

By the definition \eqref{def-Alog} of $\mathcal{A}_{\log}$ and the intertwining relation between $\mathcal{L}_{\log}^{H}$ and $\mathcal{A}_{\log}$ (see Proposition \ref{pro-conformal-log}), we can get the eigenvalues for the operator $\mathcal{L}_{\log}^{H}-\frac{1}{n+1}\ln(\varphi_{0}^{2})$.

\begin{proposition}\label{pro-eigenvalue-of-Llog}
The eigenvalues of the operator $\mathcal{L}_{\log}^{H}-\frac{1}{n+1}\ln(\varphi_{0}^{2}) $ in $H_{\log}(\mathbb{H}^{n})$ are given by
\begin{equation*}
\mu_{j,k}=\ln(4)+\psi\Big(\frac{n+1}{2}+j\Big)+\psi\Big(\frac{n+1}{2}+k\Big),\quad j,k=0,1,2,\cdots.
\end{equation*}
\end{proposition}

\begin{proof}
By the definition \eqref{def-Alog}, in $H_{\log}(\mathbb{S}^{2n+1})$, we know the following facts.

(1). $a_{j,k}^{\prime},j,k=0,1,2,\cdots$ are all the eigenvalues of $\mathcal{A}_{\log}$;

(2). For any $j,k\in\mathbb{N}$, the corresponding eigenspace is $\mathcal{H}_{j,k}$.

For any $Y\in\mathcal{H}_{j,k}$, let $Y_{H}(\xi)=J_{\mathcal{C}}(\xi)^{\frac{1}{2}}Y(\mathcal{C}(\xi))$. From Proposition \ref{pro-conformal-log}, we have
\begin{align}\label{spectrum-1}
\Big(\mathcal{L}_{\log}^{H}-\frac{1}{n+1}\ln(\varphi_{0}^{2})\Big)Y_{H}(\xi) =&\mathcal{L}_{\log}^{H}Y_{H}-\frac{1}{n+1}\ln(J_{\mathcal{C}})Y_{H}+\frac{\ln(2)}{n+1}Y_{H} \nonumber\\
=&J_{\mathcal{C}}(\xi)^{\frac{1}{2}}(\mathcal{A}_{\log}Y)\circ\mathcal{C}+\ln(4) Y_{H} \nonumber\\
=&\big(a_{j,k}^{\prime}+\ln(4)\big)Y_{H}:= \mu_{j,k} Y_{H}.
\end{align}
This indicates that $a_{j,k}^{\prime}+\ln(4) (j,k\in\mathbb{N})$ are eigenvalues.

Denote by
\begin{equation*}
\widetilde{\mathcal{H}_{j,k}}=\big\{f(\xi)=J_{\mathcal{C}}(\xi)^{\frac{1}{2}}F(\mathcal{C}(\xi)) :F\in \mathcal{H}_{j,k}(\mathbb{S}^{2n+1})\big\} \subset L^{2}(\mathbb{H}^{n}).
\end{equation*}
Since $L^{2}(\mathbb{H}^{n})$ is equivalent to $L^{2}(\mathbb{S}^{2n+1})$ under the transformation 
\begin{equation*}
L^{2}(\mathbb{S}^{2n+1})\ni F(\zeta)\mapsto J_{\mathcal{C}}(\xi)^{\frac{1}{2}} F(\mathcal{C}(\xi))\in L^{2}(\mathbb{H}^{n}),
\end{equation*}
one has
\begin{equation}\label{spectrum-2}
L^{2}(\mathbb{H}^{n})=\bigoplus_{j,k\geq 0}\widetilde{\mathcal{H}_{j,k}}.
\end{equation}
Write 
\begin{equation*}
\{Y_{j,k,l}\in\mathcal{H}_{j,k}:1\leq l\leq\mathrm{dim}(\mathcal{H}_{j,k})\}
\end{equation*}
as an orthonormal basis of $\mathcal{H}_{j,k}$ and let 
\begin{equation*}
Z_{j,k,l}= J_{\mathcal{C}}(\xi)^{\frac{1}{2}} Y_{j,k,l}(\mathcal{C}(\xi)),\quad l=1,2,\cdots,\mathrm{dim}(\mathcal{H}_{j,k}).
\end{equation*}
We can verify that $\{Z_{j,k,l}: 1\leq l \leq \mathrm{dim}(\mathcal{H}_{j,k})\}$ is an orthonormal basis of $\widetilde{\mathcal{H}_{j,k}}$ and 
\begin{equation*}
\{Z_{j,k,l}: j,k\in\mathbb{N}\text{ and }1\leq l\leq\mathrm{dim}(\mathcal{H}_{j,k})\}
\end{equation*}
forms an orthonormal basis for $L^{2}(\mathbb{H}^{n})$.

Combining \eqref{spectrum-1}, \eqref{spectrum-2} and the fact that $Z_{j,k,l}\in H_{\log}(\mathbb{H}^{n})$, we conclude that $\mu_{j,k}, j,k=0,1,2,\cdots$ are all eigenvalues of $H_{\log}(\mathbb{H}^{n})$ and every nonzero element of $\widetilde{\mathcal{H}_{j,k}}$ is an eigenfunction corresponding to $\mu_{j,k}$.
\end{proof}

\begin{proposition}\label{pro-2nd-eigenspace}
The second eigenvalue of the operator $\mathcal{L}_{\log}^{H}-\frac{1}{n+1}\ln(\varphi_{0}^{2}) $ in $H_{\log}(\mathbb{H}^{n})$ is 
\begin{equation*}
\mu_{1,0}=\mu_{0,1}=\ln(4)+2\psi\big(\frac{n+1}{2}\big)+\frac{2}{n+1}
\end{equation*}
and the corresponding eigenspace is spanned by $\{g_{1},g_{2},\cdots,g_{2n+2}\}$ given in \eqref{eq-linear-sol}.
\end{proposition}

\begin{proof}
By the proof of Proposition \ref{pro-eigenvalue-of-Llog}, we know that the second eigenvalue is $\mu_{1,0}=\mu_{0,1}$ and the corresponding eigenspace is $\widetilde{\mathcal{H}_{1,0}}\bigoplus \widetilde{\mathcal{H}_{0,1}}$.

Since $\mathcal{H}_{1,0}$ is spanned by $\{\zeta_{1},\cdots,\zeta_{n+1}\}$ and $\mathcal{H}_{0,1}$ is spanned by $\{\overline\zeta_{1},\cdots,\overline\zeta_{n+1}\}$, it follows that $\widetilde{\mathcal{H}_{1,0}}\bigoplus \widetilde{\mathcal{H}_{0,1}}$ is spanned by
\begin{equation*}
\{J_{\mathcal{C}}(\xi)^{\frac{1}{2}}F(\mathcal{C}(\xi)):F=\mathrm{Re}(\zeta_{j})\text{ or }F=\mathrm{Im} (\zeta_{j}),j=1,2,\cdots,n+1\}.
\end{equation*}

Recall the definition of Cayley transform, its Jacobian $J_{\mathcal{C}}$ and the function $\varphi_{0}$ given in Subsection \ref{subsec-operator-A2s}, we have
\begin{equation*}
\begin{cases}
\mathrm{Re}(\zeta_{j})=\frac{\big(1+\frac{1}{4}|z|^{2}\big)x_{j}+t y_{j}}{\big(1+\frac{1}{4}|z|^{2}\big)^{2}+t^{2}},\quad \mathrm{Im}(\zeta_{j})=\frac{\big(1+\frac{1}{4}|z|^{2}\big)y_{j}-t x_{j}}{\big(1+\frac{1}{4}|z|^{2}\big)^{2}+t^{2}},\quad j=1,2,\cdots,n,\\
\mathrm{Re}(\zeta_{n+1})=\frac{1-\frac{1}{16}|z|^{4}-t^{2}}{\big(1+\frac{1}{4}|z|^{2}\big)^{2}+t^{2}},\quad \mathrm{Im}(\zeta_{n+1})=-\frac{2t}{\big(1+\frac{1}{4}|z|^{2}\big)^{2}+t^{2}}.
\end{cases}
\end{equation*}
Consequently,
\begin{equation*}
\begin{cases}
J_{\mathcal{C}}^{\frac{1}{2}}(\mathrm{Re} (\zeta_{j}))\circ\mathcal{C}
=\sqrt{2} \varphi_{0}\frac{\big(1+\frac{1}{4}|z|^{2}\big)x_{j}+t y_{j}}{\big(1+\frac{1}{4}|z|^{2}\big)^{2}+t^{2}},\quad j=1,\ldots,n,\\
J_{\mathcal{C}}^{\frac{1}{2}}(\mathrm{Im} (\zeta_{j}))\circ\mathcal{C}
=\sqrt{2} \varphi_{0}\frac{\big(1+\frac{1}{4}|z|^{2}\big)y_{j}-t x_{j}}{\big(1+\frac{1}{4}|z|^{2}\big)^{2}+t^{2}},\quad j=1,\ldots,n,\\
J_{\mathcal{C}}^{\frac{1}{2}}(\mathrm{Im} (\zeta_{n+1}))\circ\mathcal{C}
=-2\sqrt{2} \varphi_{0}\frac{t}{\big(1+\frac{1}{4}|z|^{2}\big)^{2}+t^{2}},\\
J_{\mathcal{C}}^{\frac{1}{2}}(\mathrm{Re} (\zeta_{n+1}))\circ\mathcal{C}
=\sqrt{2} \varphi_{0}\frac{1-\frac{1}{16}|z|^{4}-t^{2}}{\big(1+\frac{1}{4}|z|^{2}\big)^{2}+t^{2}}.
\end{cases}
\end{equation*}

On the other hand, differentiating the extremal function family
\begin{equation*}
\varphi_{\lambda,\eta}(\xi)=\lambda^{\frac{Q}{2}}\varphi_{0}\big(\delta_{\lambda}(\eta^{-1}\circ\xi)\big)
\end{equation*}
at $(\lambda,\eta)=(1,0)$ gives
\begin{equation*}
\begin{cases}
g_{j}(z,t)=\frac{Q}{4\sqrt{2}} J_{\mathcal{C}}^{\frac{1}{2}}(\mathrm{Re} (\zeta_{j}))\circ\mathcal{C},\quad j=1,\ldots,n,\\
g_{n+j}(z,t)=\frac{Q}{4\sqrt{2}} J_{\mathcal{C}}^{\frac{1}{2}}(\mathrm{Im} (\zeta_{j}))\circ\mathcal{C},\quad j=1,\ldots,n,\\
g_{2n+1}(z,t)=-\frac{Q}{4\sqrt{2}} J_{\mathcal{C}}^{\frac{1}{2}}(\mathrm{Im} (\zeta_{n+1}))\circ\mathcal{C},\\
g_{2n+2}(z,t)=\frac{Q}{2\sqrt{2}} J_{\mathcal{C}}^{\frac{1}{2}}(\mathrm{Re} (\zeta_{n+1}))\circ\mathcal{C}.
\end{cases}
\end{equation*}
Hence, we obtain
\begin{equation*}
\widetilde{\mathcal{H}_{1,0}}\bigoplus\widetilde{\mathcal{H}_{0,1}}=\mathrm{span}_{\mathbb{R}}\{g_{1},\ldots,g_{2n+2}\},
\end{equation*}
and complete the proof.
\end{proof}

\begin{appendix}
\section{Density results}\label{sec-density-sphere}
In the appendix, we give the density of smooth functions in $H_{\log}(\mathbb{H}^{n})$ and $H_{\log}(\mathbb{S}^{2n+1})$.

\subsection{Density of smooth functions in \texorpdfstring{$H_{\log}(\mathbb{H}^{n})$}{H\_{log}({H}\^{n})}}

We will prove the density of smooth functions which is standard (see e.g. \cite{FS2025}). For completeness, we present the proof here.

\textbf{Proof of Proposition \ref{pro-Hlog-Hn}.}
For the first statement, we only need to prove the completeness of $H_{\log}(\mathbb{H}^{n})$ with respect to the norm $\|\cdot\|_{\log}$.

Let $\{u_{m}\}$ be any Cauchy sequence in $H_{\log}(\mathbb{H}^{n})$, which implies that $\{u_{m}\}$ is a Cauchy sequence in $L^{2}(\mathbb{H}^{n},\omega d\xi)$ and the function sequence
\begin{equation*}
g_{m}(\xi,\eta):=\frac{u_{m}(\xi)-u_{m}(\eta)}{|\eta^{-1}\circ\xi|^{\frac{Q}{2}}}\chi_{B_{H}(1)}(\eta^{-1}\circ\xi)
\end{equation*}
is also a Cauchy sequence in $L^{2}(\mathbb{H}^{n}\times\mathbb{H}^{n})$, where $\chi_{E}$ is the characteristic function of set $E$.

Since $\omega\geq 1$, there exists $u\in L^{2}(\mathbb{H}^{n},\omega d\xi)$ such that $u_{m}\rightarrow u$ in $L^{2}(\mathbb{H}^{n})$ and in $L^{2}(\mathbb{H}^{n},\omega d\xi)$. Moreover, passing to a subsequence if necessary, $u_{m}(\xi)\rightarrow u(\xi)$ for almost every $\xi\in\mathbb{H}^{n}$, which implies that the sequence
\begin{equation*}
g_{m}(\xi,\eta)\to\frac{u(\xi)-u(\eta)}{|\eta^{-1}\circ\xi|^{\frac{Q}{2}}}\chi_{B_{H}(1)}(\eta^{-1}\circ\xi)
\end{equation*}
for almost every $\xi,\eta\in\mathbb{H}^{n}$. 

Noting that $\{g_{m}\}$ is a Cauchy sequence in $L^{2}(\mathbb{H}^{n} \times\mathbb{H}^{n})$ and using Egorov theorem, we deduce that
\begin{equation*}
g_{m}(\xi,\eta)\to \frac{u(\xi)-u(\eta)}{|\eta^{-1}\circ\xi|^{\frac{Q}{2}}}\chi_{B_{H}(1)}(\eta^{-1}\circ\xi)\quad\text{ in }L^{2}(\mathbb{H}^{n} \times\mathbb{H}^{n}).
\end{equation*}
It follows that $\mathscr{Q}(u,u)<\infty$ and $\|u_{m}-u\|_{\log}\rightarrow 0$. Thus $H_{\log}(\mathbb{H}^{n})$ is complete.

We next divide the proof of $H_{\log}(\mathbb{H}^{n})=\overline{C_{0}^{\infty}(\mathbb{H}^{n})}^{\|\cdot\|_{\log}}$ into two steps.

\textbf{Step 1.} Approximation by compactly supported functions. Let $u\in H_{\log}(\mathbb{H}^{n})$. Fix $\phi\in C_{0}^{\infty}(\mathbb{H}^{n})$ satisfying $0\leq\phi\leq 1$, and
\begin{equation*}
\phi=
\begin{cases}
1,& \text{ if }|\xi|\leq 1, \\
0,& \text{ if }|\xi|\geq 2.
\end{cases}
\end{equation*} 
For $R\geq 1$, define $\phi_{R}(\xi)=\phi(\delta_{1/R}\xi)$, $u_{R}=\phi_{R}u$. Then $u_{R}$ has compact support and $u_{R}\rightarrow u$ pointwise almost everywhere.

Noting that $|(1-\phi_{R})u|^{2}\leq |u|^{2}$ and $\omega|u|^{2}\in L^{1}(\mathbb{H}^{n})$, by the dominated convergence theorem we have
\begin{equation}\label{eq-weighted-cutoff-density}
\int_{\mathbb{H}^{n}}\omega|u-u_{R}|^{2} d\xi\rightarrow 0.
\end{equation}
Set $v_{R}=u-u_{R}=(1-\phi_{R})u$ and then
\begin{align*}
\mathscr{Q}(v_{R},v_{R})\leq&C_{Q} \iint_{\substack{\mathbb{H}^{n}\times\mathbb{H}^{n}\\
|\eta^{-1}\circ\xi|\leq 1}}\frac{(1-\phi_{R}(\xi))^{2}|u(\xi)-u(\eta)|^{2}}{|\eta^{-1}\circ\xi|^{Q}}d\eta d\xi\\
&+C_{Q} \iint_{\substack{\mathbb{H}^{n}\times\mathbb{H}^{n}\\ |\eta^{-1}\circ\xi|\leq 1}}\frac{|u(\eta)|^{2}|\phi_{R}(\xi)-\phi_{R}(\eta)|^{2}}{|\eta^{-1}\circ\xi|^{Q}}d\eta d\xi.
\end{align*}
By dominated convergence theorem, $\mathscr{Q}(u,u)<\infty$ implies that
\begin{equation*}
C_{Q} \iint_{\substack{\mathbb{H}^{n}\times\mathbb{H}^{n}\\ |\eta^{-1}\circ\xi|\leq 1}}\frac{(1-\phi_{R}(\xi))^{2}|u(\xi)-u(\eta)|^{2}}{|\eta^{-1}\circ\xi|^{Q}}d\eta d\xi\to 0,\quad \text{ as }R\to+\infty. 
\end{equation*}

Moreover, the cut-off functions may be chosen so that
\begin{equation*}
|\phi_{R}(\xi)-\phi_{R}(\eta)|\leq\frac{C}{R}|\eta^{-1}\circ\xi|.
\end{equation*}
Consequently,
\begin{align*}
&\iint_{|\eta^{-1}\circ\xi|\leq 1}\frac{|u(\eta)|^{2}|\phi_{R}(\xi)-\phi_{R}(\eta)|^{2}}{|\eta^{-1}\circ\xi|^{Q}} d\xi d\eta\\
\leq&\frac{C}{R^{2}}\int_{\mathbb{H}^{n}}|u(\eta)|^{2}\Big(\int_{|\eta^{-1}\circ\xi|\leq 1}|\eta^{-1}\circ\xi|^{2-Q}d\xi\Big)d\eta.
\end{align*}
By left invariance of Haar measure, it yields
\begin{equation*}
\int_{|\eta^{-1}\circ\xi|\leq 1}|\eta^{-1}\circ\xi|^{2-Q}d\xi=\int_{|h|\leq 1}|h|^{2-Q}dh<\infty.
\end{equation*}
Since $\omega\geq 1$, we have $u\in L^{2}(\mathbb{H}^{n})$, and therefore $\frac{C}{R^{2}}\|u\|_{L^{2}(\mathbb{H}^{n})}^{2}\rightarrow 0$. Thus
\begin{equation}\label{eq-Q-cutoff-density}
\mathscr{Q}(u-u_{R},u-u_{R})\rightarrow 0.
\end{equation}
Combining \eqref{eq-weighted-cutoff-density} and \eqref{eq-Q-cutoff-density}, we obtain $\|u_{R}-u\|_{\log}\rightarrow 0$. Hence compactly supported functions are dense in $H_{\log}(\mathbb{H}^{n})$.

\textbf{Step 2.} Approximation by smooth compactly supported functions. Let $u$ now have compact support and belong to $H_{\log}(\mathbb{H}^{n})$. Choose a nonnegative function $\rho\in C_{0}^{\infty}(\mathbb{H}^{n})$ satisfying $\int_{\mathbb{H}^{n}}\rho d\xi=1$ and $\rho_{\varepsilon}(\xi)=\varepsilon^{-Q}\rho(\delta_{1/\varepsilon}(\xi))$. Define the left convolution $u_{\varepsilon}=\rho_{\varepsilon}*u$. Then $u_{\varepsilon}\in C_{0}^{\infty}(\mathbb{H}^{n})$ and $u_{\varepsilon}\rightarrow u$ in $L^{2}(\mathbb{H}^{n})$.

Since $u$ has compact support, for all sufficiently small $\varepsilon$, the functions $u_{\varepsilon}$ are supported in one fixed compact set $K$. The weight $\omega$ is bounded on $K$. Therefore
\begin{equation}\label{eq-weight-mollification}
\int_{\mathbb{H}^{n}}\omega|u_{\varepsilon}-u|^{2}d\xi\rightarrow 0.
\end{equation}

Using the change of variables $\xi=\eta\circ h$ one may write
\begin{equation}\label{eq-Q-translation-representation}
\mathscr{Q}(u,u)=\frac{C_{Q}}{2}\int_{|h|\leq 1}\frac{\|R_{h}u-u\|_{L^{2}(\mathbb{H}^{n})}^{2}}{|h|^{Q}} dh,
\end{equation}
where $(R_{h}u)(\eta)=u(\eta\circ h)$ denotes right translation.

Since left convolution commutes with right translations,
\begin{equation*}
R_{h}u_{\varepsilon}-u_{\varepsilon}=\rho_{\varepsilon}*(R_{h}u-u).
\end{equation*}
Consequently,
\begin{equation*}
R_{h}(u_{\varepsilon}-u)-(u_{\varepsilon}-u)=\rho_{\varepsilon}*(R_{h}u-u)-(R_{h}u-u).
\end{equation*}
For every fixed $h$, we have 
\begin{equation*}
\big\|\rho_{\varepsilon}*(R_{h}u-u)-(R_{h}u-u)\big\|_{L^{2}(\mathbb{H}^{n})}\rightarrow 0.
\end{equation*}
Moreover, since convolution with $\rho_{\varepsilon}$ is an $L^{2}$ contraction,
\begin{equation*}
\big\|\rho_{\varepsilon}*(R_{h}u-u)-(R_{h}u-u)\big\|_{L^{2}(\mathbb{H}^{n})}\leq 2\|R_{h}u-u\|_{L^{2}(\mathbb{H}^{n})}.
\end{equation*}
Therefore
\begin{equation*}
\frac{\big\|R_{h}(u_{\varepsilon}-u)-(u_{\varepsilon}-u)\big\|_{L^{2}(\mathbb{H}^{n})}^{2}}{|h|^{Q}}\leq \frac{4\|R_{h}u-u\|_{L^{2}(\mathbb{H}^{n})}^{2}}{|h|^{Q}}.
\end{equation*}
The right-hand side of \eqref{eq-Q-translation-representation} is integrable on $\{|h|\leq 1\}$. By dominated convergence theorem, it holds
\begin{equation}\label{eq-Q-mollification}
\mathscr{Q}(u_{\varepsilon}-u,u_{\varepsilon}-u)\rightarrow 0.
\end{equation}
Combining \eqref{eq-weight-mollification} and \eqref{eq-Q-mollification}, we conclude that $\|u_{\varepsilon}-u\|_{\log} \rightarrow 0$. Hence, Step 1 and Step 2 show $\overline{C_{0}^{\infty}(\mathbb{H}^{n})}^{\|\cdot\|_{\log}}=H_{\log}(\mathbb{H}^{n})$.\qed

Recall
\begin{equation*}
\varphi_{s}(\xi)=\Big(\big(1+\frac{1}{4}|z|^{2}\big)^{2}+t^{2}\Big)^{\frac{2s-Q}{4}}=W_{1}(\xi)^{\frac{2s-Q}{4}},
\end{equation*}
as defined in \eqref{eq-extremal-HLS}. It is an extremizer of the conformal Sobolev inequality \eqref{eq-HLS-Ls-1}. Next, we prove that $\varphi_{s}\in H_{\log}(\mathbb{H}^{n})$ for all sufficiently small $s\geq 0$.

\begin{lemma}[]\label{lem-varphi-s-Hlog}
The function $\varphi_{s}\in H_{\log}(\mathbb{H}^{n})$ for every $0\leq s<\frac{Q}{4}$.
\end{lemma}

\begin{proof}
Fix $0\leq s<\frac{Q}{4}$. Noting that $W_{1}(\xi)\asymp|\xi|^{4}$ as $|\xi|\to\infty$, and both $\varphi_{s}$ and $\ln(e+W_{1})$ are bounded on bounded sets, by changing to polar coordinates, it yields
\begin{align}\label{eq-varphi-weighted-L2-finite}
\int_{\mathbb{H}^{n}}|\varphi_{s}(\xi)|^{2}\ln(e+W_{1}(\xi))d\xi\leq&C+C\int_{1}^{\infty}r^{4s-2Q}\ln(e+r)r^{Q-1}dr\nonumber\\
=&C+C\int_{1}^{\infty}r^{4s-Q-1}\ln(e+r)dr<\infty,
\end{align}
where the last integral converges because $4s<Q$. In particular, $\varphi_{s}\in L^{2}(\mathbb{H}^{n})$ due to $\ln(e+W_{1})\geq 1$.

Next, a direct calculation gives $|\nabla_{H}W_{1}(\xi)|\leq 2W_{1}(\xi)^{\frac{3}{4}}$, and then
\begin{equation*}
|\nabla_{H}\varphi_{s}(\xi)|=\frac{|2s-Q|}{4}W_{1}(\xi)^{\frac{2s-Q-4}{4}}|\nabla_{H} W_{1}(\xi)|\leq \frac{Q}{2}W_{1}(\xi)^{\frac{2s-Q-1}{4}}.
\end{equation*}
because $4s-Q-3<-1$ for $4s<Q$. Using the same asymptotic comparison and changing to polar coordinates, we obtain
\begin{equation*}
\int_{\mathbb{H}^{n}}|\nabla_{H}\varphi_{s}(\xi)|^{2} d\xi\leq C+C\int_{1}^{\infty} r^{4s-Q-3} dr<\infty,
\end{equation*}

Finally, the horizontal translation estimate implies
\begin{align}\label{eq-appendix-1}
\mathscr{Q}(\varphi_{s},\varphi_{s})
=&\frac{C_Q}{2}\int_{|\eta|<1}\int_{\mathbb{H}^{n}}\frac{|\varphi_{s}(\xi\circ\eta)-\varphi_{s}(\xi)|^{2}}{|\eta|^{Q}} d\xi d\eta \nonumber\\
\leq&C\Big(\int_{|\eta|<1}|\eta|^{2-Q} d\eta\Big)\int_{\mathbb{H}^{n}}|\nabla_{H}\varphi_{s}(\xi)|^{2} d\xi\nonumber\\
\leq&C\int_{\mathbb{H}^{n}}|\nabla_{H}\varphi_{s}(\xi)|^{2} d\xi<\infty.
\end{align}
Combining \eqref{eq-varphi-weighted-L2-finite} and \eqref{eq-appendix-1}, we conclude that $\|\varphi_{s}\|_{\log}<\infty$. Hence $\varphi_{s}\in H_{\log}(\mathbb{H}^{n})$ for every $0\leq s<\frac{Q}{4}$.
\end{proof}

\subsection{Density of smooth functions in \texorpdfstring{$H_{\log}(\mathbb{S}^{2n+1})$}{H\_{log}({S}\^{2n+1})}}
We will show the density of smooth functions in $\mathbb{S}^{2n+1}$ which is slightly different from the case in $\mathbb{H}^{n}$.
\begin{proposition}\label{pro-dense-sphere}
\begin{equation*}
H_{\log}(\mathbb{S}^{2n+1})=\overline{C_{0}^{\infty}(\mathbb{S}^{2n+1}\setminus\mathscr{S})}^{\|\cdot\|_{S,\log}}.
\end{equation*}
\end{proposition}

\begin{proof}
Since $C^{\infty}(\mathbb{S}^{2n+1})$ is dense in $H_{\log}(\mathbb{S}^{2n+1})$ with respect to the norm $\|\cdot\|_{S,\log}$, it is sufficient to prove that any $F\in C^{\infty}(\mathbb{S}^{2n+1})$ can be approximated by a sequence of functions in $C_{0}^{\infty}(\mathbb{S}^{2n+1} \setminus\mathscr{S})$.

Letting
\begin{equation*}
d_{c}(\zeta,\zeta')=\big(2|1-\zeta\cdot\overline{\zeta'}|\big)^{\frac{1}{2}},
\end{equation*}
we have
\begin{equation*}
|1-\zeta\cdot\overline{\zeta'}|^{\frac{Q}{2}}=2^{-\frac{Q}{2}}d_{c}(\zeta,\zeta')^{Q}.
\end{equation*}

The CR sphere is locally Ahlfors $Q$-regular (see \cite[Theorem 1.2]{DM2025}) with respect to $d_{c}$: there exist $r_{0}>0$ and constants $c,C>0$ such that
\begin{equation}\label{eq-Ahlfors-sphere-ext}
cr^{Q}\leq|B_{c}(\zeta,r)|\leq Cr^{Q},\quad 0<r<r_{0}.
\end{equation}
 
Choose $\phi_{\varepsilon}\in C^{\infty}(\mathbb{S}^{2n+1})$ such that $0\leq\phi_{\varepsilon}\leq 1,$ and
\begin{equation*}
\phi_{\varepsilon}=
\begin{cases}
1,\quad&\text{ on }B_{c}(\mathscr{S},\varepsilon),\\
0,\quad&\text{ outside }B_{c}(\mathscr{S},2\varepsilon),
\end{cases}
\end{equation*}
and
\begin{equation}\label{eq-cutoff-Lipschitz-ext}
|\phi_{\varepsilon}(\zeta)-\phi_{\varepsilon}(\zeta')|\leq C\min\Big\{1,\frac{d_{c}(\zeta,\zeta')}{\varepsilon}\Big\}.
\end{equation}

Set $F_{\varepsilon}=(1-\phi_{\varepsilon})F$. Then $F_{\varepsilon}\in C_{0}^{\infty}(\mathbb{S}^{2n+1}\setminus\{\mathscr{S}\})$. We claim
\begin{equation*}
\|F_{\varepsilon}-F\|_{S,\log}=\|\phi_{\varepsilon} F\|_{S,\log}\rightarrow 0.
\end{equation*}
In fact,
\begin{equation}\label{eq-cutoff-L2-ext}
\|\phi_{\varepsilon} F\|_{L^{2}(\mathbb{S}^{2n+1})}^{2}\leq\|F\|_{\infty}^{2}|B_{c}(\mathscr{S},2\varepsilon)|\leq C\varepsilon^{Q}\rightarrow 0,\quad\text{ as }\varepsilon\to 0.
\end{equation}
For the nonlocal term, we have
\begin{align}\label{eq-cutoff-product-ext}
&|\phi_{\varepsilon}(\zeta)F(\zeta)-\phi_{\varepsilon}(\zeta')F(\zeta')|^{2}\nonumber\\
\leq&2\phi_{\varepsilon}(\zeta)^{2}|F(\zeta)-F(\zeta')|^{2}+2|F(\zeta')|^{2}|\phi_{\varepsilon}(\zeta)-\phi_{\varepsilon}(\zeta')|^{2}.
\end{align}
Since $F$ is smooth on the compact sphere, it holds
\begin{equation*}
|F(\zeta)-F(\zeta')|\leq C_{F}d_{c}(\zeta,\zeta').
\end{equation*}
Therefore,
\begin{equation}\label{eq-cutoff-first-ext}
\iint\phi_{\varepsilon}(\zeta)^{2}\frac{|F(\zeta)-F(\zeta')|^{2}}{d_{c}(\zeta,\zeta')^{Q}}d\zeta d\zeta'\leq C\int_{B_{c}(\mathscr{S},2\varepsilon)}\int_{\mathbb{S}^{2n+1}}d_{c}(\zeta,\zeta')^{2-Q} d\zeta'd\zeta.
\end{equation}
It follows from \eqref{eq-Ahlfors-sphere-ext} that
\begin{equation*}
\sup_{\zeta\in\mathbb{S}^{2n+1}}\int_{\mathbb{S}^{2n+1}}d_{c}(\zeta,\zeta')^{2-Q} d\zeta'<\infty.
\end{equation*}
Combining the above with \eqref{eq-cutoff-first-ext} yields
\begin{equation}\label{eq-cutoff-first-vanish}
\iint\phi_{\varepsilon}(\zeta)^{2}\frac{|F(\zeta)-F(\zeta')|^{2}}{d_{c}(\zeta,\zeta')^{Q}}d\zeta d\zeta'\leq C\varepsilon^{Q}\rightarrow 0,\quad \text{ as }\varepsilon\to 0.
\end{equation}

It remains to estimate
\begin{equation*}
I_{\varepsilon}:=\iint\frac{|\phi_{\varepsilon}(\zeta)-\phi_{\varepsilon}(\zeta')|^{2}}{d_{c}(\zeta,\zeta')^{Q}}d\zeta d\zeta'.
\end{equation*}
Since the integrand vanishes whenever both points lie outside $B_{c}(\mathscr{S},2\varepsilon)$, symmetry and \eqref{eq-cutoff-Lipschitz-ext} give
\begin{equation*}
I_{\varepsilon}\leq C\int_{B_{c}(\mathscr{S},2\varepsilon)}\Big[\frac{1}{\varepsilon^{2}}\int_{d_{c}(\zeta,\zeta')<\varepsilon}d_{c}(\zeta,\zeta')^{2-Q} d\zeta'+\int_{d_{c}(\zeta,\zeta')\geq\varepsilon}d_{c}(\zeta,\zeta')^{-Q}d\zeta'\Big]d\zeta.
\end{equation*}
A dyadic-annulus decomposition together with \eqref{eq-Ahlfors-sphere-ext} yields
\begin{equation*}
\frac{1}{\varepsilon^{2}}\int_{d_{c}(\zeta,\zeta')<\varepsilon}d_{c}(\zeta,\zeta')^{2-Q}d\zeta'\leq C
\end{equation*}
and
\begin{equation*}
\int_{d_{c}(\zeta,\zeta')\geq\varepsilon}d_{c}(\zeta,\zeta')^{-Q}d\zeta'\leq C(1+|\ln\varepsilon|).
\end{equation*}
Thus
\begin{equation}\label{eq-Ieps-vanish}
I_{\varepsilon}\leq C\varepsilon^{Q}(1+|\ln\varepsilon|)\rightarrow 0.
\end{equation}

Combining \eqref{eq-cutoff-L2-ext}, \eqref{eq-cutoff-product-ext}, \eqref{eq-cutoff-first-vanish} and \eqref{eq-Ieps-vanish}, we conclude that
\begin{equation*}
\|\phi_{\varepsilon}F\|_{S,\log}\rightarrow 0.
\end{equation*}
Hence $F_{\varepsilon}\rightarrow F$ in $H_{\log}(\mathbb{S}^{2n+1})$. This shows that $C_{0}^{\infty}(\mathbb{S}^{2n+1}\setminus\mathscr{S})$ is dense in $H_{\log}(\mathbb{S}^{2n+1})$. The proof is complete. 
\end{proof}
\end{appendix}

\vskip 0.5cm
\noindent\textbf{Acknowledgements}

\noindent
The project is supported by the National Natural Science Foundation of China (Grant No. 12471109).

\vskip 0.5cm
\noindent\textbf{Statement on the use of AI}

\noindent
We used ChatGPT solely to verify the computational process underlying Proposition 5.5. All other formulas, derivations, calculations, and arguments were completed independently by us without AI assistance. We verified and revised all AI-informed content and take full responsibility for the thesis’s authenticity, originality, accuracy, and academic integrity.




\end{document}